\documentclass[a4paper]{amsart}
\usepackage{amsmath,amssymb,amsthm,mathtools,booktabs,array}
\usepackage{enumitem,needspace}
\usepackage{anysize}
\marginsize{2cm}{2cm}{2cm}{2cm} 
\usepackage{natbib}

\usepackage[hidelinks]{hyperref}
\usepackage{tikz}
\usetikzlibrary{arrows.meta}
\setlist{itemsep=3pt,topsep=5pt}
\usepackage{caption}
\newcommand{\R}{\mathbb R}

\newcommand{\one}{\mathbf 1}
\newcommand{\V}{\mathcal V}
\newcommand{\E}{\mathcal E}

\newcommand{\D}{\mathcal D}

\DeclareMathOperator{\card}{\#}
\DeclareMathOperator{\conv}{conv}
\DeclareMathOperator{\aff}{aff}
\DeclareMathOperator{\lin}{lin} 
\DeclareMathOperator{\rank}{rank}
\DeclareMathOperator{\col}{col}
\DeclareMathOperator{\nsp}{null}
\DeclareMathOperator{\supp}{supp}

\newtheorem{theorem}{Theorem}[section]
\newtheorem{lemma}[theorem]{Lemma}
\newtheorem{proposition}[theorem]{Proposition}
\newtheorem{corollary}[theorem]{Corollary}
\newtheorem{claim}{Claim}[theorem]
\newtheorem{problem}[theorem]{Problem}

\newtheorem{conjecture}[theorem]{Conjecture}

\theoremstyle{definition}
\newtheorem{definition}[theorem]{Definition}
\newtheorem{construction}[theorem]{Construction}

\theoremstyle{remark}
\newtheorem{remark}[theorem]{Remark}
\numberwithin{equation}{section}

\DeclarePairedDelimiter\set{\{}{\}}
\DeclarePairedDelimiter\paren{(}{)}

\usepackage{setspace}
\title{Indecomposable polytopes with decomposable faces}
\author{Guillermo Pineda-Villavicencio}
\address{School of Information Technology, Deakin University, Australia}
\email{\texttt{guillermo.pineda@deakin.edu.au}}
\date{\today}
\begin{document}
\begin{abstract} In 1986, Smilansky constructed a Minkowski indecomposable
$4$-polytope with decomposable facets. For $d\ge3$, he defined
the invariant $\zeta(d)$ as the largest integer $k$ such that
every indecomposable $d$-polytope has an indecomposable proper
$k$-face. He conjectured that $\zeta(d)=2$, but we prove that
$\zeta(d)=1$ for every $d\ge4$.

For an indecomposable $d$-polytope $P$, consider the set of
dimensions $k\in\set{2,\ldots,d-1}$ for which every $k$-face
of $P$ is decomposable. Our first two constructions realise
the sets $\set{2,3}$ and $\set{2,\ldots,d-1}$, respectively,
for every $d\ge4$. The third realises $\set{3,\ldots,d-1}$
for every $d\ge5$. We formulate the admissible-set problem:
which sets can occur in each dimension $d\ge4$? We give a
complete answer in dimension four.
\end{abstract}
\maketitle
\tableofcontents

\section{Introduction}\label{sec:intro}

The \emph{Minkowski sum} of two polytopes $X$ and $Y$ is
$X+Y:=\set{x+y:x\in X,\ y\in Y}$. A polytope $P$ is
\emph{indecomposable} if, whenever $P=X+Y$, both summands are
homothetic to $P$; otherwise, $P$ is \emph{decomposable}.
Here a homothetic copy of $P$ has the form $t+\rho P$ with
$\rho\ge0$. Every simple polytope other than a simplex is
decomposable \cite[Theorem~15]{She63}. A polytope is
\emph{cubical} if each of its facets is combinatorially
equivalent to a cube. Every cubical $3$-polytope is
decomposable \cite[Corollary~6.8]{Smi87}.

Smilansky \cite{Smi86} constructed an indecomposable $4$-polytope
with decomposable facets and extended his construction to every
dimension $d\ge4$. To ask how far this phenomenon extends to
faces of lower dimension, he introduced the invariant
\[
 \zeta(d):=\max\set*{k\in\set{1,\ldots,d-1}:
 \text{every indecomposable $d$-polytope has an indecomposable
 $k$-face}}.
\]
Every edge is indecomposable, so $\zeta(d)\ge1$, while
Smilansky's construction gives $\zeta(d)\le d-2$ for $d\ge4$.
In dimension three, $\zeta(3)=2$
\cite[Corollary~6.8]{Smi87}.

\begin{problem}[Smilansky's problem]\label{prob:smilansky}
Determine $\zeta(d)$ for $d\ge4$. In particular, Smilansky
\cite[Section~3]{Smi86} asked:
\begin{enumerate}[label=\textup{(\roman*)}]
 \item Is every $d$-polytope without triangular faces decomposable?
 \item Is every cubical $d$-polytope decomposable?
 \item Is there an indecomposable $d$-polytope all of whose
 faces of dimensions $\zeta(d)+1,\ldots,d-1$ are decomposable?
\end{enumerate}
\end{problem}

\begin{conjecture}[Smilansky's $\zeta(d)=2$ conjecture]
\label{conj:smilansky}
For every $d\ge3$, we have $\zeta(d)=2$.
\end{conjecture}

Our three constructions give the following theorem.

\begin{theorem}\label{thm:existence}
\begin{enumerate}[label=\textup{(\roman*)}]
 \item For every $d\ge4$, there is an indecomposable $d$-polytope
 $\mathsf{R}_d$ whose $2$-faces and $3$-faces are decomposable.
 Its $2$-faces are quadrilaterals.
 \item For every $d\ge4$, there is an indecomposable $d$-polytope
 $\mathsf{M}_d$ whose proper faces of dimension at least two
 are decomposable. Its $2$-faces are quadrilaterals.
 \item For every $d\ge5$, there is an indecomposable $d$-polytope
 $\mathsf{A}_d$ whose proper faces of dimension at least three
 are decomposable. Its $2$-faces are triangles and quadrilaterals.
\end{enumerate}
\end{theorem}

\subsection{Consequences of our constructions}\label{subsec:consequences}
Theorem~\ref{thm:existence}(ii)
determines $\zeta(d)$ for $d\ge4$.

\begin{corollary}[The value of Smilansky's invariant]\label{cor:zeta}
\[
 \boxed{\quad \zeta(3)=2,\qquad \zeta(d)=1\quad(d\ge4).\quad}
\]
\end{corollary}

Thus $\mathsf{M}_d$ answers Problem~\ref{prob:smilansky}(i)
negatively and \textup{(iii)} affirmatively for every $d\ge4$.
The negative answer to \textup{(i)} was anticipated in
\cite[Section~3.2]{CurOBrPad26}. Folkerts~\cite[Theorem~1]{Fol26}
constructed a rational indecomposable cubical $4$-polytope with
$f$-vector $(144,404,390,130)$, so it answers both \textup{(i)} and \textup{(ii)}
negatively in dimension four.

Smilansky also proposed a sufficient condition for decomposability
in terms of the numbers of vertices and facets
\cite[Conjecture~6.12]{Smi87}. Let $f_k(P)$ denote the
number of $k$-faces of a $d$-polytope $P$, and set
$f(P):=(f_0(P),\ldots,f_{d-1}(P))$. Let $\varphi_0(r,m)$
denote the maximum number of vertices of an $r$-polytope with
$m$ facets. By the upper
bound theorem \cite{McM70a},
\[
 \varphi_0(r,m)=
 \binom{m-\lfloor(r+1)/2\rfloor}{m-r}
 +\binom{m-\lfloor(r+2)/2\rfloor}{m-r}
 \qquad(r\ge2,\ m\ge r+1).
\]
Smilansky conjectured that
\begin{equation}\label{eq:Sm87threshold}
 f_0(P)>1+\varphi_0\bigl(d-1,f_{d-1}(P)-1\bigr)
 \quad\Longrightarrow\quad P\text{ is decomposable}.
\end{equation}
A counterexample in dimension four was given in the discussion
following Conjecture~3.3.11 in \cite{PadPou25}. Our constructions
give three further counterexamples.

\begin{corollary}\label{cor:smilansky-upper-bound-counterexample}
The polytopes $\mathsf{R}_4$, $\mathsf{M}_4$, and $\mathsf{A}_6$
are counterexamples to \eqref{eq:Sm87threshold}.
\end{corollary}

\begin{proof}
The three polytopes are indecomposable by
Theorem~\ref{thm:existence}. Their $f$-vectors, computed from
\eqref{Rd:eq:Rd}, \eqref{Md:eq:replacement}, and
\eqref{sAd:eq:Ad}, respectively, give the following comparisons:
\[
\begin{array}{c|c|c}
 P & f(P) & 1+\varphi_0(d-1,f_{d-1}(P)-1)\\ \hline
 \mathsf{R}_4 & (35,80,60,15)          & 25\\
 \mathsf{M}_4 & (90,218,168,40)        & 75\\
 \mathsf{A}_6 & (58,186,240,160,60,12) & 57
\end{array}
\]
In each row, $f_0(P)$ exceeds the number in the last column.
\end{proof}

In dimension three, every polytope with more vertices than facets
is decomposable \cite[Theorem~6.11]{Smi87}. This does not extend
to higher dimensions, as asked in \cite[Problem~6.5.22]{Pin24}:
for $d\ge4$, the pyramid over a $(d-1)$-cube is indecomposable
and has $2^{d-1}+1$ vertices but only $2d-1$ facets.

\subsubsection*{Admissible dimension sets for decomposable faces}\label{sec:admissible} Smilansky's constructions \cite{Smi86} and ours give indecomposable polytopes
with different patterns of decomposability among their proper faces.

\begin{definition}[Admissible sets]\label{def:admissible}
For a $d$-polytope $P$, set
\[
 \D_d(P):=\set*{k\in\set{2,\ldots,d-1}:
 \text{every $k$-face of $P$ is decomposable}}.
\]
A set $S\subseteq\set{2,\ldots,d-1}$ is \emph{admissible in
dimension $d$} if $\D_d(P)=S$ for some indecomposable
$d$-polytope $P$.
\end{definition}

\begin{problem}[Admissible-set problem]
For each $d\ge4$, determine the sets admissible in dimension $d$.
\end{problem}

If every $2$-face of $P$ is decomposable, then each $3$-face
of $P$ has only decomposable facets and is therefore decomposable
by \cite[Corollary~6.9]{Smi87}. Thus, for $d\ge4$,
\begin{equation}\label{eq:admissible23}
 2\in\D_d(P)\quad\Longrightarrow\quad 3\in\D_d(P).
\end{equation}

\begin{corollary}[Exact admissible sets]\label{cor:admissibleprofiles}
The polytopes in Table~\ref{tab:admissibleprofiles}
realise the indicated admissible sets.
\end{corollary}

\begin{table}[htbp]
\centering
\refstepcounter{table}\label{tab:admissibleprofiles}
\begin{tabular}{lll}
\hline
Polytope $P$ & Dimension & $\D_d(P)$\\
\hline
The simplex $T(d)$ & $d\ge4$ & $\varnothing$\\
Smilansky's polytope and its extensions \cite{Smi86}
  & $d\ge4$ & $\set{d-1}$\\
$\mathsf{R}_d$ & $d\ge4$ & $\set{2,3}$\\
$\mathsf{M}_d$ & $d\ge4$ & $\set{2,\ldots,d-1}$\\
$\mathsf{A}_d$ & $d\ge5$ & $\set{3,\ldots,d-1}$\\
\hline
\end{tabular}
\end{table}

\begin{proof}
Every positive-dimensional face of a simplex is an indecomposable
simplex \cite[Theorem~13]{She63}. For Smilansky's $4$-polytope and its successive extensions,
the equality $\D_d(P)=\set{d-1}$ follows from the construction
in \cite[Section~3]{Smi86}. For $\mathsf{R}_d$, Theorem~\ref{Rd:thm:Rd} gives decomposability
in dimensions two and three and, for every $4\le k\le d-1$,
a face affinely equivalent to the indecomposable polytope
$\mathsf{R}_k$. The assertions for $\mathsf{M}_d$ and
$\mathsf{A}_d$ follow from Theorems~\ref{Md:thm:main}
and~\ref{thm:Ad}, respectively.
\end{proof}

Together, \eqref{eq:admissible23} and
Table~\ref{tab:admissibleprofiles} give the following corollary.

\begin{corollary}[Admissible sets in dimensions four and five]
\label{cor:admissible-d45}
The admissible sets in dimension four are exactly
\[
 \varnothing,\qquad \set{3},\qquad \set{2,3}.
\]
In dimension five, the sets
\[
 \varnothing,\qquad \set{4},\qquad \set{2,3},\qquad
 \set{3,4},\qquad \set{2,3,4}
\]
are admissible, whereas $\set{2}$ and $\set{2,4}$ are not.
Only the admissibility of $\set{3}$ is left unresolved here.
\end{corollary}

\subsubsection*{Minimum number of vertices for a prescribed admissible set}

\begin{problem}[Minimum number of vertices]\label{sec:minimum}
For each $d\ge4$ and each set $S$ admissible in dimension $d$,
determine $n_d(S)$, the minimum number of vertices of an
indecomposable $d$-polytope $P$ with $\D_d(P)=S$.
\end{problem}

The vertex counts in Proposition~\ref{Rd:prop:Rdvertices}, Theorem~\ref{Md:thm:main}, and Theorem~\ref{thm:Ad},
respectively, give
\[
\begin{aligned}
 n_d(\set{2,3})
 &\le f_0(\mathsf{R}_d)
   =\binom{d+1}{3}+(d+1)\sum_{j=3}^d\binom{d}{j} &&(d\ge4),\\
 n_d(\set{2,\ldots,d-1})
 &\le f_0(\mathsf{M}_d)
   =(3d+4)2^{d-1}-d^2-5d-2 &&(d\ge4),\\
 n_d(\set{3,\ldots,d-1})
 &\le f_0(\mathsf{A}_d)=2^d-d &&(d\ge5).
\end{aligned}
\]
In dimension four, $\mathsf{R}_4$ gives $n_4(\set{2,3})\le35$,
and Smilansky's $20$-vertex polytope \cite[Section~2]{Smi86}
gives $n_4(\set{3})\le20$. In dimension five,
\[
 n_5(\set{2,3,4})\le252,\qquad
 n_5(\set{2,3})\le116,\qquad
 n_5(\set{3,4})\le27.
\]

\section{Preliminaries}\label{sec:prelim}
Our notation follows \cite{Pin24}. We write $\card X$ for the
cardinality of a finite set $X$, and $\V(P)$, $\E(P)$, and $G(P)$
for the vertex set, edge set, and graph of a polytope $P$,
respectively. The supporting function of $P$ and its face
exposed by $u$ are given by
\[
 h(P,u):=\max_{x\in P}u\cdot x,\qquad
 F(P,u):=\set{x\in P:u\cdot x=h(P,u)}.
\]
For polytopes $Q$ and $R$ in the same space,
\[
 h(Q+R,u)=h(Q,u)+h(R,u),\qquad
 F(Q+R,u)=F(Q,u)+F(R,u).
\]

We regard vectors as columns and write $X^t$ for the transpose
of $X$. For column vectors $a,b$, we write $(a,b)$ for the
column vector obtained by placing $b$ below $a$. For a matrix
$B$, we write $B_{ij}$ for its entry in row $i$ and column $j$,
and $(Bx)_i$ for the $i$th coordinate of $Bx$.

Let $P$ be a $d$-polytope with $m$ facets. After identifying
its affine hull with $\R^d$, we write its irredundant facet
description as
\begin{equation}\label{eq:Fsupport}
 P=\set{x\in\R^d:a_j\cdot x\le b_j\quad(1\le j\le m)}.
\end{equation}
Set $b:=(b_1,\ldots,b_m)^t$ and let $A\in\R^{m\times d}$
be the matrix with $j$th row $a_j^t$. Then
$P=\set{x\in\R^d:Ax\le b}$. For each vertex $v$ of $P$, set
\[
 I_v:=\set{j\in\set{1,\ldots,m}:a_j\cdot v=b_j},\qquad
 s_v:=\card I_v,\qquad A_v:=A_{I_v}.
\]
Thus $I_v$ indexes the facets containing $v$, and $A_v$
consists of the corresponding rows of $A$. For $h\in\R^m$,
the entries of $h_{I_v}$ are indexed in the same order.

\begin{proposition}[Face-rank property; see {\cite[Proposition~2.3.2]{Pin24}}]
\label{prop:face-rank-property}
Let $F$ be a nonempty proper $k$-face of a full-dimensional
$d$-polytope. The normals of the facets containing $F$
have rank $d-k$.
\end{proposition}

A \emph{weak summand} of $P$ is a Minkowski summand of a
positive dilate of $P$.

\begin{definition}[Smilansky's summand set, {
\cite[pp.~37--38]{Smi87}}]\label{def:summand}
For a polytope $R\subseteq\R^d$, its \emph{support vector}
with respect to the facet normals $a_1,\ldots,a_m$ of $P$ is
\[
 \eta(R):=\bigl(h(R,a_1),\ldots,h(R,a_m)\bigr)^t.
\]
Set
\[
 S_0:=S_0(P):=\set{\eta(R):R\text{ is a weak summand of }P},
 \qquad T:=\set{At:t\in\R^d}.
\]
The \emph{summand set} of $P$ is
\[
 S(P):=S_0/T=\set{h+T:h\in S_0}\subseteq\R^m/T.
\]
Set $\lambda(P):=\dim S(P)$.
\end{definition}

Minkowski addition and nonnegative scaling make $S_0$ a
convex cone. Translating $R$ by $t$ gives
$\eta(R+t)=\eta(R)+At$, so $S_0+T=S_0$.
By Proposition~\ref{prop:face-rank-property}, the facet normals
at any vertex of $P$ span $\R^d$. Thus $\dim T=\rank A=d$, and
\begin{equation}\label{eq:lambda-exp}
 \lambda(P)=\dim\lin S(P)
 =\dim\lin S_0(P)-\dim T
 =\dim\lin S_0(P)-d.
\end{equation}

We call $h=(h_1,\ldots,h_m)^t\in\R^m$ a \emph{parameter vector}:
its entry $h_j$ prescribes the right-hand side of the equation
$a_j\cdot x=h_j$. We say that $h$ is \emph{compatible at $v$}
if $h_{I_v}\in\col A_v$, and \emph{compatible with $P$} if it
is compatible at every vertex of $P$. The compatible parameter
vectors form the linear span of $S_0(P)$:
\begin{equation}\label{eq:S0-matrix-description}
 \lin S_0(P)
 =\set{h\in\R^m:h_{I_v}\in\col A_v\text{ for every }v\in\V(P)}.
\end{equation}
This matrix description is suggested by the remarks in
\cite[p.~38]{Smi87} and follows from
\cite[Lemma~4.1, Theorems~4.2--4.3]{Smi87} and their proofs.
We give a proof in the next lemma.


\begin{lemma}[Compatibility and Minkowski addition]\label{lem:support}
Let $P$ be a $d$-polytope, $d\ge1$, with the irredundant
$H$-description \eqref{eq:Fsupport}. Then the following hold.
\begin{enumerate}[label=\textup{(\roman*)}]
\item The matrix description of $\lin S_0(P)$ in \eqref{eq:S0-matrix-description} holds. 
\item The space $\col(A\mid b)$ has dimension $d+1$ and is contained in $\lin S_0(P)$.
\item $P$ is indecomposable if and only if $\lambda(P)=1$. Equivalently, $P$ is decomposable if and only if there exists $h\in \lin S_0(P)\setminus \col(A\mid b)$. 
\item If $s_v=\card I_v$, then $ \lambda(P)\ge m-d-\sum_{v\in \V(P)}(s_v-d).$ 
\end{enumerate}
\end{lemma}
\begin{proof}
For every vertex $v$, the incident facet normals span $\R^d$, so $\rank A_v=d$ and $\nsp A_v=\set{0}$.

\textbf{(i):} Suppose $R$ is a weak summand of $P$, and write $cP=R+R'$ with $c>0$. The vertex $cv$ has unique summand vertices $r_v,r'_v$ with $cv=r_v+r'_v$. Since $A_vv=b_{I_v}$, for $j\in I_v$, we have 
\[
 cb_j=a_j\cdot r_v+a_j\cdot r'_v
 \le h(R,a_j)+h(R',a_j)=h(cP,a_j)=cb_j.
\]
Both support inequalities must be equalities. Thus
\(a_j\cdot r_v=h(R,a_j)\) for \(j\in I_v\),   and \( A_vr_v=\eta(R)_{I_v}.
\)
Consequently, every $h=\eta(R)\in S_0(P)$ satisfies the
compatibility conditions $h_{I_v}\in\col A_v$ for all $v\in\V(P)$. These conditions are preserved under linear combinations, so every vector in $\lin S_0(P)$ is compatible with $P$.

For the reverse inclusion, we give a 
formulation of the perturbation argument outlined in
\cite[Section~4]{Smi87}. The underlying fact is that sufficiently
small compatible perturbations of the support vectors of $P$
give polytopes that are weak summands of $P$; see
\cite[Lemma~4.1 and the proof of Theorem~4.3]{Smi87}.

Suppose that $h_{I_v}\in\col A_v$ for every vertex $v\in\V(P)$. There is a unique vector $u_v\in\R^d$ with $ A_vu_v=h_{I_v}$. We will move $v$ to $v\pm\varepsilon u_v$. Choose $\varepsilon>0$ so small that, for every vertex $v$ and every $j\notin I_v$,
\begin{equation}\label{eq:epsbound}
 \varepsilon|a_j\cdot u_v-h_j|<b_j-a_j\cdot v.
\end{equation}
Such a choice exists because there are finitely many 
pairs $(v,j)$ and $0<b_j-a_j\cdot v$. If $j\in I_v$, then
\[
 a_j\cdot(v\pm\varepsilon u_v)=b_j\pm\varepsilon h_j.
\]
If $j\notin I_v$, inequality \eqref{eq:epsbound} gives
\[
 a_j\cdot(v\pm\varepsilon u_v)-(b_j\pm\varepsilon h_j)
 =a_j\cdot v-b_j\pm\varepsilon(a_j\cdot u_v-h_j)<0.
\]
Put
\[
 P^\pm:=\conv\set{v\pm\varepsilon u_v:v\in \V(P)}.
\]
Every point $x$ of $P^\pm$ satisfies
$a_j\cdot x\le b_j\pm\varepsilon h_j$.
For each $j$, choose a vertex $v$ of the $j$th facet of $P$.
The point $v\pm\varepsilon u_v$ attains equality, so
\begin{equation}
\label{eq:support-1}
 \eta(P^+)=b+\varepsilon h,\qquad
 \eta(P^-)=b-\varepsilon h.
\end{equation}
For arbitrary $x^+\in P^+$ and $x^-\in P^-$, adding the two inequalities for each $j$ gives
 \[
  a_j\cdot(x^++x^-)
  \le (b_j+\varepsilon h_j)+(b_j-\varepsilon h_j)=2b_j,
 \]  
 establishing  $P^++P^-\subseteq2P$.
Conversely,
$2v=(v+\varepsilon u_v)+(v-\varepsilon u_v)$
belongs to $P^++P^-$ for every vertex $v$ of $P$.
Convexity therefore gives $2P\subseteq P^++P^-$. 
Hence both $P^\pm$ are weak summands of $P$, and
\[
 h=\frac{\eta(P^+)-\eta(P^-)}{2\varepsilon}
 \in\lin S_0(P).
\]
This proves the matrix description.

\textbf{(ii):}  For $h=At+\alpha b$, the active equations at a vertex $v$ of $P$ give $b_{I_v}=A_vv$, so
\[
 h_{I_v}=A_vt+\alpha b_{I_v}=A_v(t+\alpha v)\in\col A_v.
\]
Thus $\col(A\mid b)\subseteq\lin S_0(P)$.

We already know $\rank A=d$. If $b\in\col A$, there would be a vector $z$ with $Az=b$, and hence every facet-supporting hyperplane would contain $z$. Translating by $-z$ would give $ P-z=\set{y\in\R^d:Ay\le0}.$ 
This would be a full-dimensional cone in $\R^d$, contradicting boundedness of $P$. Therefore
$b\notin\col A$ and $\dim\col(A\mid b)=d+1$. 

\textbf{(iv):} The $s_v\times d$ matrix $A_v$ has rank $d$, so, by the nullity--rank theorem,  $\dim\nsp A_v^t=s_v-d$. Additionally, $ \col A_v=(\nsp A_v^t)^\perp.$ 

 For $h_{I_v}\in \col A_v$  and a basis $ \beta^{(v,1)},\ldots,\beta^{(v,s_v-d)}$ of $\nsp A_v^t$, with coordinates indexed by $I_v$, we have the following $s_v-d$ independent equations $\paren*{\beta^{(v,r)}}^th_{I_v}=0$, for  $1\le r\le s_v-d$.

Let $C$ have columns indexed by $j=1,\ldots,m$ and rows indexed by the pairs $(v,r)$ above, with entries
\[
 C_{(v,r),j}:=
 \begin{cases}
 \beta_j^{(v,r)},&j\in I_v,\\
 0,&j\notin I_v.
 \end{cases}
\]
Thus $C$ has $m$ columns and $N:=\sum_v(s_v-d)$ rows. For example, if $m=7$, $d=3$, and $I_v=\set{1,3,5,7}$,
then a basis vector $(c_1,c_3,c_5,c_7)^t$ gives the row
$(c_1,0,c_3,0,c_5,0,c_7)$ of $C$. 
For every $h\in\R^m$,
\[
 (Ch)_{(v,r)}
 =\sum_{j\in I_v}\beta_j^{(v,r)}h_j
 =\paren*{\beta^{(v,r)}}^th_{I_v}.
\]
Consequently, $Ch=0$ if and only if $h$ satisfies the
compatibility conditions at every vertex. Hence
$\lin S_0(P)=\nsp C$.  The rows arising at one vertex are independent, but rows from different vertices may be dependent. Hence
\[
 \rank C\le N=\sum_v(s_v-d),
 \qquad
 \dim\lin S_0(P)=m-\rank C\ge m-\sum_v(s_v-d).
\]
Passing to the expression of $\lambda(P)$ in \eqref{eq:lambda-exp} gives (iv).

\textbf{(iii):} This equivalence is stated explicitly in \cite[p.~37]{Smi87}. We prove the second equivalence. By (ii), $\col(A\mid b)\subseteq\lin S_0(P)$
and $\dim\col(A\mid b)=d+1$.
Hence there exists
$h\in\lin S_0(P)\setminus\col(A\mid b)$
if and only if $\dim\lin S_0(P)>d+1$.
By \eqref{eq:lambda-exp}, this is equivalent
to $\lambda(P)>1$, and therefore to
decomposability of $P$ by the first equivalence.
\end{proof}

\subsection{Decomposing functions}\label{subsec:redrawings}
In this paper, a \emph{decomposing function} on a polytope $P$ is a map $\phi:\V(P)\to\R^d$ satisfying
\[
 \phi(w)-\phi(v)=\lambda_{vw}(w-v)
 \qquad([v,w]\in \E(P)),
\]
where the edge coefficients $\lambda_{vw}$ may be real. We say that $\phi$ is a \emph{homothety} if there are $t\in\R^d$ and $\alpha\in\R$ such that $ \phi(v)=t+\alpha v$ for $v\in\V(P)$.  
Here the scalar may be negative. 

In the terminology of \cite[Section~6.2]{Pin24}, a decomposing function additionally requires every edge coefficient to be nonnegative. However, allowing real coefficients does not change the decomposability criterion. To see this, define
\[
 \psi_\varepsilon(v):=v+\varepsilon\phi(v),\qquad
 M:=\max_{[v,w]\in \E(P)}|\lambda_{vw}|.
\]
Choose $0<\varepsilon<1/(1+M)$. For every edge $[v,w]$, \(
 \psi_\varepsilon(w)-\psi_\varepsilon(v)
 =(1+\varepsilon\lambda_{vw})(w-v),
\) 
where
\(
 1+\varepsilon\lambda_{vw}\ge1-\varepsilon M>0.
\)
Moreover, $\psi_\varepsilon$ is a homothety if and only if
$\phi$ is a homothety.

There is also a direct linear isomorphism between the space of decomposing functions and $\lin S_0(P)$. Suppose an edge $[v,w]$ lies in the facet $F_j$ of $P$ with normal $a_j$. Then
\[
 a_j\cdot\bigl(\phi(w)-\phi(v)\bigr)
 =\lambda_{vw}\,a_j\cdot(w-v)=0.
\]
The scalar product $a_j\cdot\phi$ has equal values at adjacent vertices of $F_j$, and since the facet graph is connected, it is constant on all of $\V(F_j)$. Denote this value by $h_j$. At each vertex,
\[
 A_v\phi(v)=h_{I_v}.
\]
Thus $h$ is compatible with $P$ and belongs to $\lin S_0(P)$.

Conversely, if $h\in\lin S_0(P)$, compatibility means $h_{I_v}\in\col A_v$, so the equation $A_vx=h_{I_v}$ has a solution. It is unique because $\nsp A_v=\set{0}$. Define $\phi(v)$ to be this solution. For an edge $e=[v,w]$, let $I_e:=I_v\cap I_w$ and $A_e:=A_{I_e}$. The two vertex equations give
\[
 A_e\bigl(\phi(w)-\phi(v)\bigr)=0.
\]
Since $\rank A_e=d-1$ and $\nsp A_e=\lin\set{w-v}$, $\phi$ is a decomposing function. 
Under this isomorphism, homotheties correspond exactly to $\col(A\mid b)$.

\subsection{Known decomposability results}

\begin{proposition}[Polygons and 3-polytopes]
\label{prop:three-decomposability}
A polygon is indecomposable exactly when it is a triangle. 
A 3-polytope with at most three triangular facets is decomposable
\cite[Corollary~6.8]{Smi87}.
\end{proposition}

We use the following standard criterion for projective equivalence; see \cite[Section~2.6]{Zie95}.

\begin{lemma}\label{lem:projective-criterion}
Let $P$ and $Q$ be $d$-polytopes, and choose affine
coordinates identifying their affine hulls with $\R^d$.
Suppose that $c^tx+\delta>0$ for every $x\in P$ and that
the map $f(x):=(Ax+b)/(c^tx+\delta)$ maps $P$ onto $Q$.
Then the matrix
\[
 M:=\begin{pmatrix}A&b\\ c^t&\delta\end{pmatrix}
\]
is nonsingular and induces an admissible projective
transformation mapping $P$ onto $Q$.
\end{lemma}
\begin{proof}
For every $y\in Q$, choose $x\in P$ with $f(x)=y$. Then
\[
 \binom{y}{1}
 =\frac{1}{c^tx+\delta}M\binom{x}{1},
\]
so $\binom{y}{1}$ belongs to the range of $M$.
The polytope $Q$ is $d$-dimensional, so these vectors
span $\R^{d+1}$. Thus $M$ is nonsingular.
The positivity of the denominator makes the induced
projective transformation admissible on $P$.
It maps $P$ onto $Q$, proving projective equivalence.
\end{proof}

In applications of Lemma~\ref{lem:projective-criterion},
we verify that $f(P)\subseteq Q$ and construct a map
$g:Q\to P$ such that $f(g(y))=y$ for every $y\in Q$.
Thus $f(P)=Q$, and the lemma gives projective equivalence
without a separate determinant calculation or an explicit
matching of supporting hyperplanes. For polytopes in larger
ambient spaces, we apply the criterion in their affine hulls.
Admissible projective
transformations preserve decomposability  \cite[Section~2]{Kal84}.

\section{The polytope \texorpdfstring{$\mathsf{R}_ d$}{Rd}}\label{sec:polytope-Rd}

We first explain the idea behind the construction. For $d\ge4$,
begin with the $d$-dimensional hypersimplex
\[
 \Delta(d-2,d+1)
 :=\set{y\in\R^{d+1}:
 0\le y_i\le1,\ \sum_{i=1}^{d+1}y_i=d-2}.
\]
All its two-faces are triangles, so it is indecomposable
\cite[Theorem~13]{She63}. Replace the lower bounds $y_i\ge0$
by the weaker pair inequalities $y_i+y_j\ge0$ for $i<j$.
The resulting polytope $\mathsf{R}_ d$ permits at most one negative
coordinate and retains  all the hypersimplex vertices, each with
exactly three zero coordinates. These vertices are nonsimple
in $\mathsf{R}_ d$ and provide the constraints used to prove its
indecomposability. Besides the hypersimplex vertices, $\mathsf{R}_ d$ has new simple vertices with exactly one negative coordinate.
The upper facets
$y_i=1$ of $ \Delta(d-2,d+1)$ enlarge into affine copies of $\mathsf{R}_ {d-1}$, obtained by omitting the coordinate \(y_i=1\). The lower facets $y_i=0$
disappear, and the pair equations $y_i+y_j=0$ define
$\binom{d+1}{2}$ new facets.
 In contrast to
the hypersimplex, every 2-face of $\mathsf{R}_ d$ is a quadrilateral. Thus every 3-face is decomposable by Proposition~\ref{prop:three-decomposability}.

For $d\ge3$,  set
\begin{equation}\label{Rd:eq:Rd}
 \boxed{\quad \mathsf{R}_ d:=\set*{y\in\R^{d+1}:
 \sum_{i=1}^{d+1} y_i=d-2,\quad y_i\le1,\quad
 y_i+y_j\ge0\ (i<j)}.\quad}
\end{equation}
Set
\[
 H:=\set*{y\in\R^{d+1}:\sum_i y_i=d-2},\qquad
 H_0:=\set*{x\in\R^{d+1}:\sum_i x_i=0},\qquad [n]:=\set{1,\ldots,n}.
\]

\begin{proposition}[Vertices and facets]\label{Rd:prop:Rdvertices}
For $d\ge4$, $\mathsf{R}_ d$ is a  $d$-polytope. Its facets are exactly
\[
 F_i:=\mathsf{R}_ d\cap\set{y:y_i=1},\qquad
 F_{ij}:=\mathsf{R}_ d\cap\set{y:y_i+y_j=0}\quad(i<j).
\]
For $i>j$, set $F_{ij}:=F_{ji}$.
Its vertices consist of the following two classes:
\begin{align}
 u_T&:=\sum_{h\notin T}e_h,
 &&T\subseteq[d+1],\;\card T=3,\label{Rd:eq:Rdu}\\
 v_{i,J}&:=-\frac{r-2}{r-1}e_i
       +\frac{r-2}{r-1}\sum_{j\in J}e_j
       +\sum_{h\notin J\cup\set{i}}e_h, &&i\in[d+1],\;
J\subseteq[d+1]\setminus\set{i},\; r:=\card J\ge3.\label{Rd:eq:Rdv}
\end{align}
Consequently, the number of vertices is
\[
 f_0(\mathsf{R}_d)
 =\binom{d+1}{3}+(d+1)\sum_{r=3}^{d}\binom{d}{r}.
\]
Additionally,
 \begin{enumerate}[label=\textup{(\roman*)}]
    \item 
    At $u_T$, the incident facets are $F_h$ for $h\notin T$ and $F_{ij}$ for $\set{i,j}\subseteq T$. 
    \item  At $v_{i,J}$, they are $F_h$ for $h\notin J\cup\set{i}$ and $F_{ij}$ for $j\in J$. These vertices are simple.
\end{enumerate}
\end{proposition}
\begin{proof}
The point $o:=\frac{d-2}{d+1}\one$ is strict for every inequality in \eqref{Rd:eq:Rd}. If $y\in H$ and $\|y-o\|<1/(d+1)$, then
\(
|y_i-(d-2)/(d+1)|\le\|y-o\|<1/(d+1),
\) for every $i$, so  \((d-3)/(d+1)<y_i<(d-1)/(d+1)\). Consequently, $\mathsf{R}_ d$ contains a neighbourhood
of $o$ in $H$. Thus $\mathsf{R}_ d$ is full-dimensional in the hyperplane $H$. Since $y_i\ge-y_j\ge-1$, it is bounded. To see that $F_i$ is a facet, set $y_i=1$ and all other coordinates to $(d-3)/d$; to see that $F_{ij}$ is a facet, set $y_i=-1/4$, $y_j=1/4$ and all other coordinates to $(d-2)/(d-1)$. For $d\ge4$, each point has exactly the specified inequality active, proving the facet assertions.

Every feasible point has at most one negative coordinate. At most $d-2$ coordinates can equal one: choosing $d-1$ such coordinates would leave two others with sum $-1$, contrary to their pair inequality.

At a vertex with no negative coordinate, a pair equality requires two zero coordinates. If there were at most two zeros, there would be at most one active pair inequality and at most $d-2$ active upper inequalities. These at most $d-1$ equations cannot define a vertex in dimension $d$. There are therefore at least three zeros. The sum condition and the upper bounds force exactly three zeros and all other coordinates one. These are the vertices $u_T$.

If $y_i=-a<0$, the other coordinates belong to $[a,1]$. One has $0<a<1$: if $a=1$, all other coordinates would equal one, so the
sum of all coordinates would be $d-1$ rather than $d-2$. The only possible active inequalities are $y_j=1$ and $y_i+y_j=0 \Longleftrightarrow\ y_j=a$ for $j\ne i$, and at most one is active for each $j$. A vertex needs $d$ independent active equations, so every other coordinate must be either  $a$ or 1. Let $J$ index the coordinates equal to $a$, and put $r:=\card J$. The sum equation gives
\[
d-2=(d-r)+(r-1)a,
 \qquad (r-1)a=r-2.
\]
Thus $r=1$ is impossible, and $0<a<1$ rules out $r=0,2$. Hence $r\ge3$ and $a=(r-2)/(r-1)$, giving \eqref{Rd:eq:Rdv}. Conversely, all the displayed points are feasible and are uniquely determined by their stated active equations together with the sum equation. This proves the vertex list and all incidences. Each $v_{i,J}$ lies on $(d-r)+r=d$ facets and is simple.

There are $\binom{d+1}{3}$ choices for $T$ in \eqref{Rd:eq:Rdu}.
In \eqref{Rd:eq:Rdv}, there are $d+1$ choices for $i$ and, for each
$r\in\set{3,\ldots,d}$, $\binom{d}{r}$ choices for $J$.
\end{proof}

\begin{theorem}\label{Rd:thm:Rd}
For every $d\ge4$, the polytope $\mathsf{R}_d$ is indecomposable
and every 2-face is a quadrilateral. Consequently, every
2-face and every 3-face of $\mathsf{R}_ d$ is decomposable. Additionally, for each $4\le k\le d-1$, fixing $d-k$ coordinates equal to one gives a face affinely isomorphic to $\mathsf{R}_ k$.
\end{theorem}

\begin{proof}
We first prove the indecomposability of $\mathsf{R}_d$, then describe its
2-faces and its faces $\mathsf{R}_ k$.

\medskip
\noindent\textbf{Indecomposability.}
Put $ o:=\frac{d-2}{d+1}\one$. 
Translate $\mathsf{R}_ d$ by $-o$, and put $P':=\mathsf{R}_ d-o \subseteq H_0$, 
\[
 F_i':=F_i-o=P'\cap\set*{x:x_i=\frac{3}{d+1}},\quad
 F_{ij}':=F_{ij}-o=P'\cap\set*{x:x_i+x_j=-\frac{2(d-2)}{d+1}}.
\]
By Proposition~\ref{Rd:prop:Rdvertices}, $P'$ is
full-dimensional in $H_0$.

Let $\phi:\V(P')\to\R^{d+1}$ be a decomposing
function. We will prove that it is a homothety. Fix $p_0\in\V(P')$ and define
\[
 \widetilde\phi(p):=\phi(p)-\phi(p_0).
\]

Every image  difference $\widetilde\phi(w)-\widetilde\phi(v)$ along an edge $[v,w]$ of $P'$ belongs to $H_0$.   Since $\widetilde\phi(p_0)=0$, following a path from $p_0$ to $p$ in the
connected graph of $P'$ shows that
$\widetilde\phi(p)\in H_0$ for every vertex.

On $F_i'$, every edge difference has $i$th coordinate
zero. Since its graph is connected,
$\widetilde\phi(p)_i$ is constant on $\V(F_i')$;
denote this constant by $\alpha_i$. 
Put
\[
 \rho:=\frac13\sum_{i=1}^{d+1}\alpha_i,
 \qquad
 t_i:=\alpha_i-\frac{3\rho}{d+1}, 
 \qquad 
 t:=(t_1,\ldots,t_{d+1})^t,
 \qquad 
 \widehat\phi(p):=\widetilde\phi(p)-t-\rho p.
\]
Then $\sum_i t_i=0$, so $t\in H_0$, and therefore  
$\widehat\phi(p)\in H_0$. For $p\in\V(F_i')$,
\[
 \widehat\phi(p)_i
 =\alpha_i-\left(\alpha_i-\frac{3\rho}{d+1}\right)
  -\rho\frac{3}{d+1}
 =0.
\]
Subtracting $t+\rho p$ from $\widetilde\phi(p)$ preserves edge parallelism: if an edge $[p,q]$ has coefficient $\mu$ under $\widetilde\phi$, then
\(
 \widehat\phi(q)-\widehat\phi(p)
 =(\mu-\rho)(q-p).
\)
Thus $\widehat\phi$ is again a decomposing function.

Similarly, every edge difference in $F_{ij}'$
has its $i$th and $j$th coordinates summing to zero.
Connectedness of its graph therefore shows that
\[
 z_{ij}:=\widehat\phi(p)_i+\widehat\phi(p)_j
 \qquad(p\in\V(F_{ij}'))
\]
is independent of the chosen vertex $p$.

For distinct indices $i,j,k$, set
$p:=u_{\set{i,j,k}}-o$. This vertex belongs to
$F_h'$ for every $h\notin\set{i,j,k}$, so
$\widehat\phi(p)_h=0$ at each such index.
Since $\widehat\phi(p)\in H_0$, it follows that
\[
 \widehat\phi(p)_i+
 \widehat\phi(p)_j+
 \widehat\phi(p)_k=0.
\]
The vertex also belongs to $F_{ij}'$, $F_{ik}'$
and $F_{jk}'$. Consequently,
\[
z_{ij}+z_{ik}+z_{jk}=2\bigl(\widehat\phi(p)_i+\widehat\phi(p)_j+\widehat\phi(p)_k\bigr)=0.
\]

\begin{claim}\label{Rd:cl:Rd1}
These triangle equations imply $z_{ij}=0$ for
every pair of indices.
\end{claim}
\begin{proof}[Proof of Claim~\ref{Rd:cl:Rd1}]
Choose any five-element subset
$S\subseteq\set{1,\ldots,d+1}$, and put
\[
 s:=\sum_{\set{i,j}\subseteq S}z_{ij},
 \qquad
 s_i:=\sum_{j\in S\setminus\set{i}}z_{ij}
 \quad(i\in S).
\]
We view the real numbers $z_{ij}=z_{ji}$ with $\set{i,j}\subseteq S$ as labels on the edges of the complete graph $K_5$. 

Each edge is contained in three triangles of $K_5$, so summing all ten triangle equations on $S$ gives
\begin{equation}\label{Rd:eq:Rd-triangle-total}
 3s=0.
\end{equation}
Among the six triangles containing a fixed label $i$, every incident edge occurs three times. An edge $\set{j,k}$ not incident with $i$ occurs only in the triangle $\set{i,j,k}$ and hence once. Therefore, summing the six triangle equations containing
a fixed $i\in S$ gives
\begin{equation}\label{Rd:eq:Rd-triangle-incident}
  3s_i+(s-s_i)=2s_i+s=0.
\end{equation}
Finally, the triangle complementary to
$\set{i,j}$ in $S$ gives
\begin{equation}\label{Rd:eq:Rd-triangle-complement}
 s-s_i-s_j+z_{ij}=0.
\end{equation}
Indeed, subtracting $s_i,s_j$ removes all edges incident with either label but removes $z_{ij}$ twice. 

Equations~\eqref{Rd:eq:Rd-triangle-total},
\eqref{Rd:eq:Rd-triangle-incident} and
\eqref{Rd:eq:Rd-triangle-complement} successively give
$s=0$, every $s_i=0$, and every $z_{ij}=0$ on $S$.
Since $d+1\ge5$ and every pair belongs to such a
set $S$, the claim follows.
\end{proof}

\begin{claim}\label{Rd:cl:Rd2}
The polytope $\mathsf{R}_ d$ is indecomposable.
\end{claim}
\begin{proof}[Proof of Claim~\ref{Rd:cl:Rd2}]
By Claim~\ref{Rd:cl:Rd1} and the preceding normalisation, we have
\[
 \widehat\phi(p)_i=0
 \quad(p\in\V(F_i')),
 \qquad
 \widehat\phi(p)_i+\widehat\phi(p)_j=0
 \quad(p\in\V(F_{ij}')).
\]
The intrinsic outward facet normals are
\[
 n_{F_i'}:=e_i-\frac1{d+1}\one,
 \qquad
 n_{F_{ij}'}:=-e_i-e_j+\frac2{d+1}\one.
\]
They belong to $H_0$. At every vertex $p$,
the preceding equalities and
$\widehat\phi(p)\in H_0$ show that
$\widehat\phi(p)$ is orthogonal to every incident
intrinsic facet normal: 
\[
 n_F\cdot\widehat\phi(p)=0
 \qquad\text{for every facet }F\text{ containing }p.
\]
The face-rank property in Proposition~\ref{prop:face-rank-property} gives that the  normals incident with $p$ span $H_0$. A vector in $H_0$ orthogonal to this spanning set is zero, so $\widehat\phi(p)=0$ at every vertex. 

Restoring the subtracted functions gives
\[
 \phi(p)=\phi(p_0)+t+\rho p
 \qquad(p\in\V(P')).
\]
Thus every decomposing function is a homothety,
which proves that $P'$, and hence $\mathsf{R}_ d$, is
indecomposable.
\end{proof}

\begin{claim}\label{Rd:cl:Rd3}
Every 2-face of $\mathsf{R}_ d$ is a quadrilateral.
Consequently, every 2-face and every 3-face of $\mathsf{R}_ d$
is decomposable.
\end{claim}
\begin{proof}[Proof of Claim~\ref{Rd:cl:Rd3}]
Set $x_i:=1-y_i$ for $i\in[d+1]$. In these coordinates,
\[
 \mathsf{R}_d=\set*{x\ge0:\sum_i x_i=3,\quad
 x_i+x_j\le2\quad(i<j)}.
\]
Let $F$ be a $2$-face. We show that $F$ lies in a face
combinatorially equivalent to a cube.

Suppose first that at most one facet defined by an equation
$x_i+x_j=2$ contains $F$. By
Proposition~\ref{prop:face-rank-property}, at least $d-2$
facets contain $F$. By Proposition~\ref{Rd:prop:Rdvertices},
every other facet containing $F$ is defined by a coordinate
equation $x_h=0$. Thus at least $d-3$ coordinates vanish
throughout $F$. Choose $d-3$ of these coordinates, and set
$G$ equal to the face of $\mathsf{R}_d$ obtained by fixing
them at zero. Then $F\subseteq G$. Relabel the remaining
four coordinates as $x_1,\ldots,x_4$. We claim that $G$
is affinely isomorphic to $[1,2]^3$.

Set $u:=x_1+x_2$, $v:=x_1+x_3$, and $w:=x_1+x_4$.
Since $x_1+x_2+x_3+x_4=3$, we recover $x$ from $(u,v,w)$ by
\[
 x_1=\frac{u+v+w-3}{2},\qquad
 x_2=u-x_1,\qquad x_3=v-x_1,\qquad x_4=w-x_1.
\]
Thus $f(x):=(u,v,w)$ is an affine bijection from the
hyperplane $x_1+x_2+x_3+x_4=3$ onto $\R^3$.

Since $x_3+x_4=3-u$, the inequalities $x_1+x_2\le2$
and $x_3+x_4\le2$ are equivalent to $1\le u\le2$.
The same argument applies to $v$ and $w$. Thus the six
pair inequalities among the four remaining coordinates are
equivalent to $(u,v,w)\in[1,2]^3$.

It remains to show that the bounds $1\le u,v,w\le2$ also
imply $x_i\ge0$ for $1\le i\le4$ and $x_i+x_h\le2$ for
$1\le i\le4<h\le d+1$. Since $x_h=0$ for $h>4$ and two
coordinates fixed at zero have sum zero, it suffices to show
that $0\le x_i\le2$ for $1\le i\le4$. For each $i\in\set{1,2,3,4}$, the three sums $x_i+x_j$
with $j\in\set{1,2,3,4}\setminus\set{i}$ lie in $[1,2]$, so
\[
 3\le\sum_{\substack{1\le j\le4\\j\ne i}}(x_i+x_j)
   =3x_i+(3-x_i)=2x_i+3\le6.
\]
Hence $0\le x_i\le3/2$, and no further inequality restricts
the three pair sums. Thus, in the four remaining coordinates,
\[
 G=\set*{x\in\R^4:
 x_1+x_2+x_3+x_4=3,\quad
 1\le x_1+x_j\le2\quad(j=2,3,4)}.
\]
Consequently, $f$ restricts to an affine bijection from $G$
onto $[1,2]^3$. Since $F$ is a $2$-face of $G$, its image
is a square face of $[1,2]^3$. Hence $F$ is a quadrilateral.

Now suppose that $F$ is contained in two distinct facets
defined by pair sums. Their index pairs must meet: since
$x\ge0$, two disjoint pairs with sum two would contribute
four to the coordinate sum three. After relabelling, the
facets are $F_{12}$ and $F_{13}$, defined by $x_1+x_2=2$
and $x_1+x_3=2$, respectively. We show that $F_{12}\cap F_{13}$
is combinatorially equivalent to the cube $[0,1]^{d-2}$. On $F_{12}\cap F_{13}$, set $t:=x_2=x_3$, so $x_1=2-t$.
In the coordinates $(t,x_4,\ldots,x_{d+1})$, the intersection
is given by
\[
 0\le x_j\le t\quad(4\le j\le d+1),\qquad
 t+\sum_{j=4}^{d+1}x_j=1.
\]
Indeed, for $j\ge4$, the bound $x_j\le t$ is precisely
$x_1+x_j\le2$, and the displayed equation follows from
$\sum_i x_i=3$. Conversely, the displayed system gives
$0<t\le1$: the sum equation gives $t\le1$, and $t=0$
would force every $x_j$ with $j\ge4$ to vanish, contrary
to that equation. Thus $x_1=2-t>0$, and all remaining
pair inequalities hold because $x_p+x_q\le2t\le2$ for
$2\le p<q\le d+1$.

Set $z_j:=x_j/t$ for $4\le j\le d+1$. Then $0\le z_j\le1$.
Conversely, given any $(z_4,\ldots,z_{d+1})\in[0,1]^{d-2}$,
the equation $t+\sum_{j=4}^{d+1}x_j=1$ determines $t$, and
hence $x$, uniquely:
\[
 t=\frac{1}{1+\sum_{j=4}^{d+1}z_j},\qquad
 x_j=tz_j\quad(4\le j\le d+1),\qquad
 x_1=2-t,\quad x_2=x_3=t.
\]
Under this bijection, $x_j=0$ corresponds to $z_j=0$,
and $x_j=t$ to $z_j=1$. Hence $F_{12}\cap F_{13}$
is combinatorially equivalent to $[0,1]^{d-2}$. Since $F$
is a $2$-face of this intersection, it corresponds to a
square face of the cube and is therefore a quadrilateral.

In either case, $F$ is a quadrilateral. Since every $3$-face
has only quadrilateral facets, Proposition~\ref{prop:three-decomposability}
gives decomposability of all $2$-faces and $3$-faces.
\end{proof}

\begin{claim}\label{Rd:cl:Rd4}
For each $4\le k\le d-1$, fixing $d-k$ coordinates
of $\mathsf{R}_ d$ equal to one gives a face affinely
isomorphic to $\mathsf{R}_ k$.
\end{claim}
\begin{proof}[Proof of Claim~\ref{Rd:cl:Rd4}]

For each $4\le k\le d-1$, choose
$U\subseteq\set{1,\ldots,d+1}$ with $\card U=d-k$.
The face
\[
\mathsf{R}_ d\cap\bigcap_{i\in U}\set*{y:y_i=1}
\]
is affinely isomorphic to $\mathsf{R}_ k$. Indeed, deleting the
fixed coordinates leaves $k+1$ coordinates satisfying
\[
 \sum_{j\notin U}y_j=k-2,\qquad
 y_j\le1\quad(j\notin U),\qquad
 y_j+y_\ell\ge0
 \quad(j,\ell\notin U,\ j\ne\ell),
\]
which is precisely the defining system of $\mathsf{R}_ k$ because the pair inequalities involving fixed coordinates from $U$  impose
no additional restrictions. 
 Indeed, if $w\in U$ and
$j\notin U$, choose $\ell\notin U$ with $\ell\ne j$, and since $y_w=1$, the remaining inequalities give
\[
 y_w+y_j=1+y_j\ge1-y_\ell\ge0.
\]
If both indices belong to $U$, their coordinate sum
is two. Thus deleting the fixed coordinates leaves
exactly the defining system of $\mathsf{R}_ k$.
\end{proof}

Claims~\ref{Rd:cl:Rd2}, \ref{Rd:cl:Rd3}, and~\ref{Rd:cl:Rd4}
prove the theorem.
\end{proof}

\section{The polytope \texorpdfstring{$\mathsf{M}_d$}{Md}}\label{sec:polytope-Md}

We prove Theorem~\ref{thm:existence}(ii).
We construct an indecomposable $d$-polytope whose proper
faces of dimension at least two are decomposable, for
every $d\ge4$.

We explain the idea behind the construction. For $d\ge4$,
let $g_0,\ldots,g_d$ be the vertices of a $d$-simplex centred
at the origin, and set $N:=\set{0,\ldots,d}$ and
$Z:=\sum_{j\in N}[0,g_j]$.
This is the $\Delta$-zonotope associated with the centred
simplex $\Delta:=\conv\set{g_0,\ldots,g_d}$;
see \cite[Section~3]{Ziv15}.
The generators of the zonotope $Z$ have a unique linear relation, up to scalar
multiples, and every proper subset is linearly independent.
The vertices of $Z$ are precisely
$v_S:=\sum_{j\in S}g_j$, where
$\varnothing\ne S\subsetneq N$; we refer to $S$ as the label
of $v_S$. Moreover, every proper face of $Z$
is a parallelotope.

\begin{figure}[htbp]
\centering
\includegraphics[pagebox=artbox,clip]{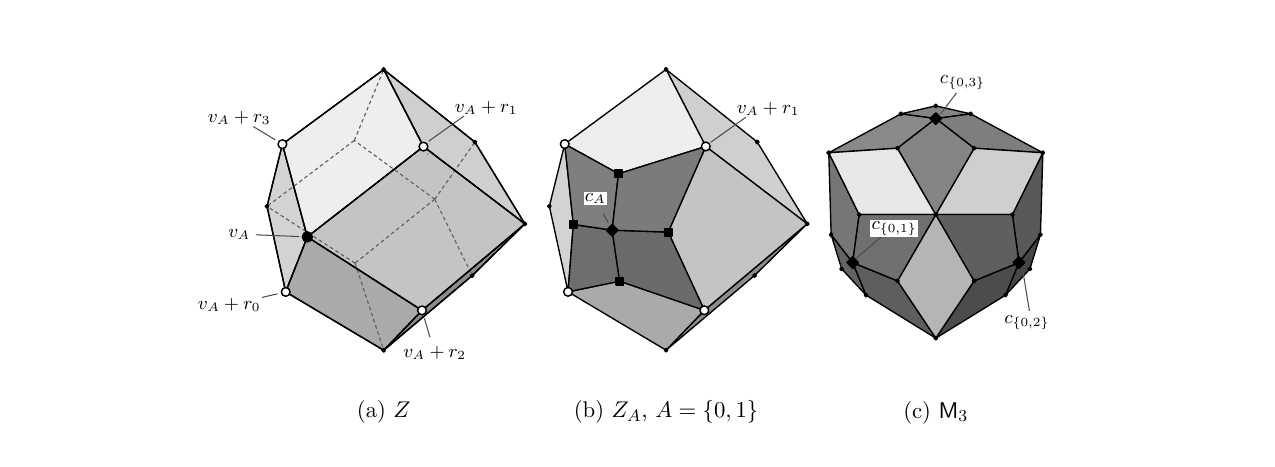}
\caption{The construction $\mathsf{M}_3$.
(a) The zonotope $Z$ and the neighbours of the vertex $v_A$, where
$A=\set{0,1}$.
(b) The polytope $Z_A$: the vertex $v_A$ is removed and
five vertices are added, including $c_A$ (diamond).
(c) The polytope $\mathsf{M}_3$, obtained by applying the modifications
with labels $\set{0,1}$, $\set{0,2}$, and $\set{0,3}$.
Added facets are shaded more darkly.}
\label{Md:fig:M3-construction}
\end{figure}

For each $i=1,\ldots,d$, set $A:=\set{0,i}$. At $v_A$,
we impose $d+1$ inequalities $L_{A,j}(x-v_A)\ge1$, one
for each $j\in N$. The corresponding bounding hyperplanes
each contain one neighbour of $v_A$ and a common point $c_A$
in the interior of $Z$. Set
\[
 Z:=\sum_{j\in N}[0,g_j],\qquad
 Z_A:=\set*{x\in Z:L_{A,j}(x-v_A)\ge1\text{ for every }j\in N},
 \qquad
 \mathsf{M}_d:=\bigcap_{i=1}^d Z_{\set{0,i}}.
\]
Figure~\ref{Md:fig:M3-construction} illustrates the construction
when $d=3$. In this dimension, however, $\mathsf{M}_3$ is
decomposable.

We impose two requirements on each functional $L_{A,j}$:
the hyperplane $L_{A,j}(x-v_A)=1$ must contain both $c_A$
and the neighbour of $v_A$ specified in
Construction~\ref{Md:construction:functionals}(i), and
$L_{A,j}$ must satisfy the symmetry condition in part~(ii).
These requirements determine the functionals, which satisfy
\[
 \frac12\sum_{a\in A}L_{A,a}
 =\frac1{d-1}\sum_{b\notin A}L_{A,b}.
\]
For $d\ge4$, we use this identity to show that every decomposing function on
$\mathsf{M}_d$ is a homothety.

Decomposability of the proper faces of $\mathsf{M}_d$ requires a separate argument. Each added facet $\mathsf{M}_d\cap\set{x:L_{A,j}(x-v_A)=1}$ is either combinatorially equivalent to a $(d-1)$-cube or projectively equivalent to an auxiliary polytope $C_m(c)$; in both cases all faces of dimension at least two are decomposable. Let $F$ be a proper $k$-face of $\mathsf{M}_d$, with $k\ge2$,
not contained in an added facet. Then every facet of
$\mathsf{M}_d$ containing $F$ is inherited from $Z$. We show that $F=F_0\cap \mathsf{M}_d$ for a $k$-dimensional
proper face $F_0$ of $Z$, where $F_0$ is
a parallelotope. If $k=2$, then $F$ is a quadrilateral.
For $k\ge3$, all  facets of $F_0$ survive in $F$, and counting incidences
between added facets and retained vertices then establishes decomposability of $F$ via Lemma~\ref{lem:support}(iii)--(iv).

The use of local modifications of a zonotope to obtain
indecomposability is related to the deep truncations
studied in \cite[Section~5.1]{PadPou25}.
A deep truncation cuts off a vertex by a single hyperplane through all its neighbours. Our modification instead uses $d+1$
supporting hyperplanes through a common interior point,
introducing new vertices while retaining the neighbours.
In particular, deep truncation turns affected parallelogram
2-faces into triangles, whereas our modifications keep
the 2-faces quadrilateral.

\subsection{A zonotope \texorpdfstring{$Z$}{Z} generated by the
vertices of a simplex.}

Fix $d\ge4$, and set $N:=\set{0,\ldots,d}$.
Work in the $d$-dimensional vector space
\begin{equation}
\label{Md:eq:H-gj-Td}
 H:=\set*{x\in\R^{d+1}:\sum_{j\in N}x_j=0},
 \quad
 g_j:=e_j-\frac1{d+1}\one\quad(j\in N),
 \quad  T(d):=\conv\set*{g_j:j\in N}.
    \end{equation}
For every $x\in H$,  
\begin{equation}
\label{Md:eq:vertices-H}
 \sum_{j\in N}x_jg_j
 =\sum_{j\in N}x_j\left(e_j-\frac1{d+1}\one\right)
 =x-\frac{\sum_{j\in N}x_j}{d+1}\one
 =x.
\end{equation}

The polytope $T(d)$ is a regular simplex. Its vertices span $H$, and their
unique linear relation, up to scalar multiplication, is
\[
 \sum_{j\in N}g_j=0.
\]
Indeed, a linear relation $\sum_j\alpha_jg_j=0$
implies $\alpha_i=(\sum_{j\in N}\alpha_j)/(d+1)$
for every $i\in N$.
In particular, every proper subset of the generators
is linearly independent.

Define
\[
 Z:=\sum_{j\in N}[0,g_j],\qquad
 \pi(p):= \sum_{j=0}^d p_jg_j=p-\frac1{d+1}\paren*{\sum_{j=0}^d p_j}\one.
\]
Since $Z$ contains $0$ and every $g_j$, and the
generators span $H$, we have $\aff Z=H$. By the formula above, $\pi$ is the orthogonal projection onto $H$.  The coordinates of $p\in[0,1]^{d+1}$ vary
independently, so we have
\[
 \pi([0,1]^{d+1})
 =\set*{\sum_{j=0}^d p_jg_j:0\le p_j\le1}
 =\sum_{j=0}^d[0,g_j]=Z.
\]

For $x\in H$, the equality $\pi(p)=x$ implies
\[
 p=x+\frac{\sum_j p_j}{d+1}\one.
\]
Conversely, $\sum_jx_j=0$ gives
$\pi(x+t\one)=x$ for every $t\in\R$.
Thus $x$ belongs to the image of the cube precisely
when $x+t\one\in[0,1]^{d+1}$ for some $t\in\R$.
This requires $-x_j\le t\le1-x_j$ for $0\le j\le d$,
or equivalently
\[
 -\min_jx_j\le t\le1-\max_jx_j.
\]
Such a $t$ exists if and only if $ \max_jx_j-\min_jx_j\le1$,  which is equivalent to $x_a-x_b\le1$ for every
pair of distinct indices. Hence
the zonotope $Z$ admits the following description:
\begin{equation}\label{Md:eq:Z}
 Z=\sum_{j\in N}[0,g_j]=\set*{\sum_{j\in N}p_jg_j:  0\le p_j\le1}
   =\set*{x\in H:x_a-x_b\le1
                    \text{ for all distinct }a,b\in N}.
\end{equation}

A \emph{$k$-dimensional parallelotope} is a polytope of the form $t+\sum_{i=1}^{k}[0,a_i]$,
where $a_1,\ldots,a_k$ are linearly independent vectors. That is, it is affinely isomorphic to a $k$-cube. Thus, for $k\ge1$, a $k$-dimensional parallelotope has
$2k$ facets, with exactly $k$ facets containing
each vertex; in particular, it is simple.

\begin{proposition}\label{prop:vertices-faces-Z}
\begin{enumerate}[label=\textup{(\roman*)}]
\item Every proper face of $Z$ is a parallelotope.
More precisely, for every nonzero $u\in H$, set $S:=\set{j\in N:u_j>0}$ and $J:=\set{j\in N:u_j=0}$.
Then
\[
 F(Z,u)=\sum_{j\in S}g_j+\sum_{j\in J}[0,g_j],
 \qquad \dim F(Z,u)=\card J.
\]
\item The vertices of $Z$ are precisely the points $v_S:=\sum_{j\in S}g_j$ with $\varnothing\ne S\subsetneq N$.
\item For distinct $i,j\in N$, the equation $x_i-x_j=1$ defines
a facet of $Z$. This facet contains $v_S$ if and only if
$i\in S$ and $j\notin S$.
\end{enumerate}
\end{proposition}
\begin{proof}
\textbf{(i):} Let $F$ be a proper face of $Z$. Working in $H$,
choose a nonzero vector $u\in H$ such that $F=F(Z,u)$. Set $q:=\sum_{u_j>0}g_j$.
Since $u\cdot g_j=u_j$, and $F(Q+R,u)=F(Q,u)+F(R,u)$ (see, for instance, \cite[Lemma~6.1.2]{Pin24}), we have 
\[
 F(Z,u)=F\paren*{\sum_{j\in N}[0,g_j],u}=\sum_{j\in N}F\paren*{[0,g_j],u}=q+\sum_{j\in J}[0,g_j].
\]
Consequently, $\aff F(Z,u)=q+\lin\set{g_j:j\in J}$.
Since $u\ne0$, $J$ is a proper subset of $N$, so the
vectors $g_j$ for $j\in J$ are linearly independent.
Thus $F(Z,u)$ is a parallelotope of dimension $\card J$.

\textbf{(ii):} 
In particular, $F(Z,u)$ is a vertex precisely when
$J=\varnothing$. In this case, $\sum_j u_j=0$ implies
that $S$ is nonempty and proper, and the vertex is $v_S$.
Conversely, for every $\varnothing\ne S\subsetneq N$,
define
\[
 u_j:=
 \begin{cases}
 \card(N\setminus S),&j\in S,\\
 -\card S,&j\notin S.
 \end{cases}
\]
Then $u\in H$, no coordinate is zero, and the face
formula gives $F(Z,u)=\set{v_S}$.
Hence the listed points are exactly the vertices of $Z$.

\textbf{(iii):}  For distinct $i,j\in N$, the vector $e_i-e_j$ has $d-1$
zero coordinates, so the face it exposes has dimension $d-1$.
Since
\[
 v_S=\sum_{h\in S}e_h-\frac{\card S}{d+1}\one,
\]
the difference $(v_S)_i-(v_S)_j$ attains its maximum value
of one precisely when $i\in S$ and $j\notin S$.
Thus $x_i-x_j=1$ defines the stated facet.
\end{proof}

\subsection{Construction of  \texorpdfstring{$\mathsf{M}_d$}{Md}.}
\label{subsec:polytope-Md}

From the polytope $Z$, we modify the vertices
\[
 v_{\set{0,i}}=g_0+g_i\qquad(1\le i\le d).
\]
Fix one selected pair $A=\set{0,i}$ and set
$B:=N\setminus A$. Thus $\card B=d-1$.
For $a\in A$, choose $u\in H$ with $u_a=0$, positive
coordinates on $A\setminus\set{a}$, and negative
coordinates on $B$. Write $A=\set{a,a'}$, and set
\begin{equation}
    \label{Md:eq-rj}
 r_a:=-g_a=-e_a+\frac1{d+1}\one,\quad
 r_{a'}:=-g_{a'}=-e_{a'}+\frac1{d+1}\one,\quad
 r_b:=g_b=e_b-\frac1{d+1}\one\quad(b\in B).
\end{equation}
The face formula in Proposition~\ref{prop:vertices-faces-Z} gives
\[
 F(Z,u)=g_{a'}+[0,g_a]=[v_A-g_a,v_A].
\]
Thus the outgoing edge vector at $v_A$ is $r_a=-g_a$.  Similarly, for $b\in B$, choose $u\in H$ with $u_b=0$,
positive coordinates on $A$, and negative coordinates
on $B\setminus\set{b}$. Then
\[
 F(Z,u)=v_A+[0,g_b]=[v_A,v_A+g_b],
\]
so the corresponding outgoing edge vector is $r_b=g_b$. By the face and dimension formulas in
Proposition~\ref{prop:vertices-faces-Z}, these are
all the edges incident with $v_A$.
Since $A$ and $B$ partition $N$ and $\sum_{j\in N}g_j=0$,
\begin{equation}
\label{Md:eq:ra-rb}
 \sum_{a\in A}r_a
 =-\sum_{a\in A}g_a
 =\sum_{b\in B}g_b
 =\sum_{b\in B}r_b.
\end{equation}
Moreover,
\[
 Z-v_A=\sum_{a\in A}\bigl([0,g_a]-g_a\bigr)+\sum_{b\in B}[0,g_b]=\sum_{j\in N}[0,r_j].
\]

We modify $Z$ near each selected vertex $v_A$, removing
$v_A$ while retaining its old neighbours. The modification
introduces a common vertex $c_A$ and additional vertices
on proper faces of $Z$. For a fixed pair $A=\set{a,a'}$, set
\[
 c_A:=\frac{d}{d+1}v_A.
\]
Since $r_a+r_{a'}=-v_A$, its displacement from $v_A$ is
\[
 c_A-v_A=\frac{r_a+r_{a'}}{d+1}.
\]
We will impose inequalities $L_{A,j}(x-v_A)\ge1$, for $j\in N$, 
where $L_{A,j}:H\to\R$ is linear.

\begin{construction}[The functionals $L_{A,j}$ defining the modification]
\label{Md:construction:functionals}
Fix $A=\set{a,a'}$ and set $B:=N\setminus A$. The linear functionals $L_{A,j}:H\to\R$
satisfy the following requirements:
\begin{enumerate}[label=\textup{(\roman*)}]
\item The bounding hyperplane contains $c_A$ and the neighbour 
$v_A+r_j$ of $v_A$. Since
$c_A-v_A=(r_a+r_{a'})/(d+1)$, this is equivalent to
\[
 L_{A,j}(r_a)+L_{A,j}(r_{a'})=d+1,\qquad L_{A,j}(r_j)=1.
\]
\item The functional $L_{A,j}$ takes the same value
on all $r_i$ with $i\in A\setminus\set{j}$, and
likewise on all $r_i$ with $i\in B\setminus\set{j}$.
\end{enumerate}

 These requirements determine $L_{A,j}(r_i)$
for every $i,j\in N$. For $j=a$, the values at $r_a$ and
$r_{a'}$ are $1$ and $d$. Applying $L_{A,a}$ to $ r_a+r_{a'}=\sum_{b\in B}r_b$
shows that its common value on the $B$-vectors
is $(d+1)/(d-1)$. For $j=b\in B$, the equal values at $r_a$ and
$r_{a'}$ are $(d+1)/2$, and the value at $r_b$ is $1$.
The same relation $r_a+r_{a'}=\sum_{b\in B}r_b$ shows that the common
value $\beta$ on the remaining $d-2$ vectors indexed
by $B$ satisfies $ 1+(d-2)\beta=d+1$, so $\beta=d/(d-2)$. Thus we obtain
\begin{equation}\label{Md:eq:table}
\begin{array}{c|cccc}
 &r_a&r_{a'}&r_b&r_{b'}\ (b'\in B\setminus\set{b})\\
\hline
L_{A,a}
 &1&d&\dfrac{d+1}{d-1}&\dfrac{d+1}{d-1}\\[6pt]
L_{A,b}
 &\dfrac{d+1}{2}&\dfrac{d+1}{2}
 &1&\dfrac{d}{d-2}.
\end{array}
\end{equation}
The first row applies to either choice of $a\in A$,
and the second to every $b\in B$.
Each row respects \eqref{Md:eq:ra-rb}, the only linear relation
among the $r_j$ up to scalar multiplication. Thus its entries
define a linear functional on $H$, and this functional is unique
because the $r_j$ span $H$.

Additionally, because $v_A=-(r_a+r_{a'})$ and
$c_A=\frac{d}{d+1}v_A$, we have
\[
 L_{A,j}(v_A)=-(d+1),\qquad
 L_{A,j}(c_A)=-d.
\]
Thus each imposed inequality is equivalently
$L_{A,j}(x)\ge-d$; it excludes $v_A$ and has $c_A$
on its boundary.
All table entries other than $L_{A,j}(r_j)$ exceed
$1$. Hence every neighbour $v_A+r_i$ satisfies every
imposed inequality, and $v_A+r_j$ lies on exactly
the $j$th bounding hyperplane.

\begin{claim}\label{Md:claim:functionals-span}
The functionals $L_{A,j}$, for $j\in N$, have the
following properties:
\begin{enumerate}[label=\textup{(\roman*)}]
\item They satisfy
\begin{equation}\label{Md:eq:normalrelation}
 \frac12\sum_{a\in A}L_{A,a}
 =\frac1{d-1}\sum_{b\in B}L_{A,b}.
\end{equation}
\item They span $H^*$.
\end{enumerate}
\end{claim}

\begin{proof}[Proof of the claim]
For (i), evaluate both sides of \eqref{Md:eq:normalrelation}
on the spanning vectors $r_i$. By \eqref{Md:eq:table}, both
sides have value $(d+1)/2$ for $i\in A$ and $(d+1)/(d-1)$
for $i\in B$.

For (ii), since $w=\sum_{j\in N} w_jg_j$ for every $w\in H$, the same table gives  
\begin{align}
 (L_{A,a}-L_{A,a'})(w)&=(d-1)(w_a-w_{a'}),\label{Md:eq:La-La'}\\
 (L_{A,b}-L_{A,b'})(w)&=-\frac{2}{d-2}(w_b-w_{b'})
 \qquad(b,b'\in B).\label{Md:eq:Lb-Lj}
\end{align}
It suffices to check each identity on the spanning vectors $r_i$.
For the first identity, only $r_a$ and $r_{a'}$ need to be
checked, since $L_{A,a}-L_{A,a'}$ vanishes on every other $r_i$.
Similarly, for distinct $b,b'\in B$, only $r_b$ and $r_{b'}$
need to be checked in the second identity.

Suppose that $L_{A,j}(w)=0$ for every $j\in N$.
The first identity gives $w_a=w_{a'}$, and the second
gives $w_b=w_{b'}$ for all $b,b'\in B$.
Set $\alpha:=w_a=w_{a'}$. Since the coordinates of $w$
sum to zero, writing those indexed by $A$ first gives
\[
 w=\alpha\left(1,1,-\frac{2}{d-1},\ldots,-\frac{2}{d-1}\right)^t.
\]
As $\alpha$ ranges over $\R$, the vectors of this form
constitute a line through the origin. The nonzero vector
$r_a+r_{a'}$ lies on this line, so it spans that line. Hence $w=t(r_a+r_{a'})$ for some
$t\in\R$. By hypothesis, $L_{A,a}(w)=0$,   so the table in 
\eqref{Md:eq:table} gives
\[
 0=L_{A,a}(w)
  =t\bigl(L_{A,a}(r_a)+L_{A,a}(r_{a'})\bigr)
  =t(1+d).
\]
Thus $t=0$ and $w=0$. 
Set $W:=\lin\set{L_{A,j}:j\in N}\subseteq H^*$.
Under the natural identification of $H$ with $H^{**}$,
the \textit{annihilator} $W^\circ$ of $W$ consists of the vectors $w\in H$
such that $L(w)=0$ for every $L\in W$. Since the $L_{A,j}$
span $W$, this is equivalent to $L_{A,j}(w)=0$ for every
$j\in N$. We have just shown that the only such vector is
$w=0$. Thus $W^\circ=\set{0}$. By
\cite[\S~17, Theorem~1]{Hal74}, $ \dim W=\dim H^*-\dim W^\circ=d.$ Hence $W=H^*$, proving~(ii).
\end{proof}
\end{construction}

For $i=1,\ldots,d$, define
\begin{equation}\label{Md:eq:replacement}
 Z_{\set{0,i}}:=Z\cap\bigcap_{j\in N}
 \set*{x\in H:L_{\set{0,i},j}(x-v_{\set{0,i}})\ge1}, \qquad \boxed{\quad \mathsf{M}_d:=\bigcap_{i=1}^d Z_{\set{0,i}}.\quad}
\end{equation}

\subsection{The auxiliary polytope \texorpdfstring{$C_m(c)$}{Cm(c)}}

We introduce a family of polytopes whose coordinate facets
describe, up to projective equivalence, all the added facets of $Z_A$.
For $m\ge1$, $c>0$, and $z=(z_1,\ldots,z_m)^t$,   define
\begin{equation}\label{Md:eq:upperbounds}
 C_m(c):=\set*{(u,v,z)\in\R_{\ge0}^{m+2}:
 \sum_{j=1}^m z_j=c(u+v),\;
 z_j+u\le1,\; z_j+v\le1\;(1\le j\le m)}.
\end{equation}

\begin{equation*}
 H_c:=\set*{(u,v,z)\in\R^{m+2}:
 \sum_{j=1}^m z_j=c(u+v)}.
\end{equation*}
\begin{lemma}\label{Md:lem:upperbounds}
The polyhedron $C_m(c)$ is bounded of dimension $m+1$.
Moreover, $C_m(c)$ and its faces of dimension
at least two are all decomposable. Every 2-face is a quadrilateral.
\end{lemma}

\begin{proof}
Choose $0<t<m/(m+2c)$
and set $u=v=t$ and $z_j=2ct/m$ for every $j$.
This point belongs to $H_c$, all its coordinates are
positive, and
\[
 z_j+u=z_j+v=t\left(1+\frac{2c}{m}\right)<1.
\]
All defining inequalities are strict at this point,
so a sufficiently small open ball in $H_c$ centred
there lies in $C_m(c)$.
Hence $\dim C_m(c)=m+1$.
Nonnegativity and the upper inequalities give
$0\le u,v,z_j\le1$, so $C_m(c)$ is bounded.

\begin{claim}\label{Md:cl:upperbounds1}
The vertices of $C_m(c)$ are the origin and three
points for each nonempty subset
$J\subseteq\set{1,\ldots,m}$, one for each row
labelled $+$, $-$, and $0$ in the table below.
Writing $r:=\card J$, these points have $z_j=0$
for $j\notin J$ and the following remaining coordinates:
\begin{equation}\label{Md:eq:upperboundsvertices}
\begin{array}{c|ccc}
 &u&v&z_j\ (j\in J)\\
\hline
 +&r/(c+r)&0&c/(c+r)\\
 -&0&r/(c+r)&c/(c+r)\\
 0&r/(2c+r)&r/(2c+r)&2c/(2c+r).
\end{array}
\end{equation}
\end{claim}

\begin{proof}[Proof of Claim~\ref{Md:cl:upperbounds1}]
The origin is a vertex: all coordinates are nonnegative,
so it is the unique minimiser of the linear functional
$(u,v,z)\longmapsto u+v+\sum_{j=1}^m z_j$
on $C_m(c)$.
Now let $(u,v,z)$ be any other vertex
and set $J:=\set{j:z_j>0}$.
The equation $\sum_j z_j=c(u+v)$ shows that
$J$ is nonempty.
Moreover, $u,v<1$: if, for example, $u=1$, then
$z_j+u\le1$ forces every $z_j=0$, contradicting
$\sum_j z_j=c(1+v)>0$. By the definition of $J$ and nonnegativity, $z_j=0$
for every $j\notin J$. 
Thus $z_j+u<1$ and $z_j+v<1$ for $j\notin J$.

Substituting $z_j=0$ for $j\notin J$ leaves the $r+2$ variables
$u,v$, and $z_j$ for $j\in J$.
At a vertex, the sum equation and the active
inequalities must determine these $r+2$ variables
uniquely.

Suppose first that $u>v$.
Then $u>0$, and every inequality $z_j+v\le1$
is strict, since $z_j+v<z_j+u\le1$.
The only possible active inequalities among the
remaining variables are therefore $v=0$ and
$z_j+u=1$ for $j\in J$.
All $r+1$ of these equations must hold:
otherwise, together with the sum equation,
there would be fewer than $r+2$ equations,
leaving a nonzero direction of motion.
Consequently, $v=0$ and $z_j=1-u$ for $j\in J$.
Substituting into the sum equation gives
$r(1-u)=cu$, which yields the first row.
The case $v>u$ gives the second row by symmetry.

Finally, suppose that $u=v>0$.
Set $K:=\set{j\in J:z_j+u=1}$.
For each $j\in K$, we have $z_j+u=1$ and $z_j+v=1$.
If $K$ is empty, the sum equation alone cannot
determine the vertex.
If $K$ is nonempty, these active equations are
equivalent to $u=v$ and $z_j=1-u$ for $j\in K$.
Together with the sum equation, they give at most
$\card K+2$ independent equations in $r+2$ variables.
Hence a vertex requires $K=J$.
We therefore obtain $r(1-u)=2cu$,
which gives the third row.

Conversely, every point in the table satisfies the defining
inequalities and is uniquely determined by the sum equation
and the inequalities active at that point. Hence every
point in the table is a vertex.
\end{proof}

\begin{claim}\label{Md:cl:upperbounds4}
For $m\ge2$, every inequality in
\eqref{Md:eq:upperbounds} defines a facet of $C_m(c)$.
The facets defined by $z_j=0$ are affinely
isomorphic to $C_{m-1}(c)$.
Every other facet is combinatorially equivalent
to an $m$-cube.
\end{claim}

\begin{proof}[Proof of Claim~\ref{Md:cl:upperbounds4}]
On $z_i=0$, deleting this coordinate gives $C_{m-1}(c)$:
the remaining upper inequalities already imply $u,v\le1$.
This face has dimension $m$. By symmetry it remains to consider
$u=0$ and $u+z_i=1$.

On $u=0$, the defining system reduces to
$\sum_jz_j=cv$ and $0\le z_j\le1-v$. Here $v<1$,
since $v=1$ would force $z_j=0$  for every $j$ and hence $v=0$.
Set $y_j:=z_j/(1-v)$. The resulting map is a bijection
onto $[0,1]^m$: for $y\in[0,1]^m$ its inverse is
\[
 v=\frac{\sum_j y_j}{c+\sum_j y_j},\qquad
 z_j=(1-v)y_j .
\]
Every nonempty face of the facet defined by $u=0$ is obtained
by imposing some of the equalities $z_j=0$ or $z_j=1-v$.
Under the bijection, these correspond to $y_j=0$ and $y_j=1$,
respectively, whose intersections give all nonempty faces
of $[0,1]^m$. Thus the facet is combinatorially equivalent
to $[0,1]^m$.

On $u+z_i=1$, the remaining inequalities reduce to
\begin{equation}\label{Md:eq:upperbounds4-facet-u+zi}
 0\le v\le u,\qquad 0\le z_j\le z_i\quad(j\ne i).
\end{equation}
Indeed, $v\le u$ and $z_j\le z_i$ follow from the upper
bounds involving $z_i$ and $u$, respectively, and then imply
every other upper bound. Both $u$ and $z_i$ are positive:
if either were zero, these inequalities and
$\sum_jz_j=c(u+v)$ would force both to be zero.
Set $s:=v/u$ and $y_j:=z_j/z_i$ for $j\ne i$.
Conversely, for any $s,y_j\in[0,1]$, recover $u,z_i$ from
\[
 u+z_i=1,\qquad
 z_i\Bigl(1+\sum_{j\ne i}y_j\Bigr)=cu(1+s).
\]
The coefficients in the second equation are positive, so
there is a unique solution with $u,z_i>0$. Now set
$v:=su$ and $z_j:=y_jz_i$ for $j\ne i$.
This gives a bijection with $[0,1]^m$. Under this bijection
$v=0$ and $v=u$ correspond to $s=0$ and $s=1$, while
$z_j=0$ and $z_j=z_i$ correspond to $y_j=0$ and $y_j=1$.
Thus equality in any collection of the inequalities
in \eqref{Md:eq:upperbounds4-facet-u+zi} gives precisely
the corresponding cube face. In both cases the face is
combinatorially equivalent to an $m$-cube, and hence is a facet.
All defining inequalities have now been accounted for.
\end{proof}

\begin{claim}\label{Md:cl:upperbounds2}
The polytope $C_m(c)$ is decomposable.
\end{claim}

\begin{proof}[Proof of Claim~\ref{Md:cl:upperbounds2}]
For $m=1$, Claim~\ref{Md:cl:upperbounds1} shows that $C_1(c)$
is a quadrilateral, so it is decomposable by Proposition~\ref{prop:three-decomposability}.
Suppose that $m\ge2$. We apply Lemma~\ref{lem:support} in $H_c$,
using the facet inequalities in \eqref{Md:eq:upperbounds}
without rescaling them. Set $h$ equal to the parameter vector
that assigns zero to each coordinate inequality, $1$ to each
inequality $z_j+u\le1$, and $-1$ to each inequality $z_j+v\le1$.
These are precisely the facet inequalities by
Claim~\ref{Md:cl:upperbounds4}.

We verify compatibility of $h$ at each vertex $x=(u,v,z)$.
Let $I_x$ index the facets containing $x$, and let $A_x$ be
the matrix whose rows represent their defining linear
functionals in a fixed basis of $H_c$. We find $q\in H_c$
such that $A_xq=h_{I_x}$.
If $u>v$, then $z_j+v<z_j+u\le1$ for every $j$.
Thus each active coordinate functional has value $0$ at $x$,
and every other active functional has the form $z_j+u$
and has value $1$ at $x$. So $q=x$ satisfies $A_xq=h_{I_x}$.
If $v>u$, the only upper inequalities that can be active
are $z_j+v\le1$. Their functionals have value $-1$ at $-x$,
while the active coordinate functionals still vanish there,
so $q=-x$ satisfies the same equation.
If $u=v>0$, set $q:=(1,-1,0_m)\in H_c$.
Since $u,v>0$, every active coordinate inequality has the
form $-z_j\le0$, and its functional vanishes at $q$.
The functionals $z_j+u$ and $z_j+v$ take the prescribed
values $1$ and $-1$ at $q$, respectively.
Finally, if $u=v=0$, then $\sum_{j=1}^m z_j=0$.
Since $z_j\ge0$ for every $j$, we have $x=0$.
Only the coordinate inequalities are active at the origin,
and their prescribed values are zero, so $q=0$ suffices.
Thus $h$ is compatible at every vertex, and
$h\in\lin S_0(C_m(c))$ by Lemma~\ref{lem:support}(i).

Let $A$ and $b$ be the facet matrix and right-hand side in
the chosen coordinates on $H_c$. Suppose that $h=At+\rho b$
for some $t\in H_c$ and $\rho\in\R$. For each coordinate
facet, the corresponding entries of $b$ and $h$ are both
zero. Hence every coordinate functional vanishes at $t$,
so $t=0$ and $h=\rho b$. The entries of $b$ corresponding
to $z_1+u\le1$ and $z_1+v\le1$ are both $1$, whereas
the corresponding entries of $h$ are $1$ and $-1$.
Thus $\rho=1$ and $\rho=-1$, a contradiction.
Hence $h\notin\col(A\mid b)$, and $C_m(c)$ is decomposable
by Lemma~\ref{lem:support}(iii).
\end{proof}

\begin{claim}\label{Md:cl:upperbounds3}
Every proper face of $C_m(c)$ of dimension
at least two is decomposable.
\end{claim}

\begin{proof}[Proof of Claim~\ref{Md:cl:upperbounds3}]
We proceed by induction on $m$.
For $m=1$, the polytope has dimension two,
so there are no proper faces of dimension
at least two.

Suppose that $m\ge2$, and let $F$ be a proper
face of $C_m(c)$ of dimension at least two.
Choose a facet containing $F$.
By Claim~\ref{Md:cl:upperbounds4}, this facet
is either affinely isomorphic to $C_{m-1}(c)$
or combinatorially equivalent to an $m$-cube. In the first case, the facet itself is
decomposable by Claim~\ref{Md:cl:upperbounds2},
and its proper faces of dimension at least
two are decomposable by induction.
Thus $F$ is decomposable. In the second case, $F$ is combinatorially
equivalent to a cube of dimension at least two, so it is simple and
decomposable by \cite[Theorem~15]{She63}. The same induction shows that every \(2\)-face of \(C_m(c)\)
is a quadrilateral: \(C_1(c)\) is a quadrilateral,
and for \(m\ge2\) every \(2\)-face lies in a facet affinely
isomorphic to \(C_{m-1}(c)\) or combinatorially equivalent
to an \(m\)-cube, by Claim~\ref{Md:cl:upperbounds4}.
This completes the induction.
\end{proof}
Claims~\ref{Md:cl:upperbounds2}
and~\ref{Md:cl:upperbounds3} complete the proof.
\end{proof}

\subsection{The vertices and facets of \texorpdfstring{$Z_A$}{ZA}}

Refer to Subsection~\ref{subsec:polytope-Md} and \eqref{Md:eq:replacement} for the construction of the polytope $\mathsf{M}_d$. Until the end of Lemma~\ref{Md:lem:replacement},
fix $A=\set{a,a'}$, set $B:=N\setminus A$,
and write $L_j$ instead of $L_{A,j}$.
We first determine where a modification can occur.

\begin{lemma}\label{Md:lem:KA}
Set $K_A:=\conv\bigl(\set{v_A}\cup
\set{v_A+r_j:j\in N}\bigr)$.
Let $x=v_A+\sum_{j\in N}t_jr_j$, where $t_j\ge0$
for every $j\in N$, and suppose that $L_i(x-v_A)\le1$
for some $i\in N$. Then the following hold.
\begin{enumerate}[label=\textup{(\roman*)}]
\item $x\in K_A$.
\item If $x\ne v_A+r_i$, then $x$ is a convex combination
of $v_A$ and its neighbours with a strictly positive
coefficient at $v_A$.
\item If $x\ne v_A+r_i$, then every face of $Z$
containing $x$ also contains $v_A$.
\end{enumerate}
In particular, these conclusions apply to every $x\in Z$
satisfying $L_i(x-v_A)\le1$ for some $i\in N$.
\end{lemma}

\begin{proof}
\textbf{(i)--(ii):} Set $w:=x-v_A$. The table in \eqref{Md:eq:table} gives $L_i(r_i)=1$
and $L_i(r_j)>1$ for $j\ne i$. Hence
\[
 1\ge L_i(w)
 =\sum_{j\in N}t_j
  +\sum_{j\ne i}t_j\bigl(L_i(r_j)-1\bigr)
 \ge\sum_{j\in N}t_j.
\]
If $\sum_jt_j=1$, the second sum must be zero,
forcing $t_j=0$ for every $j\ne i$ and $t_i=1$.
Then $x=v_A+r_i$. Consequently,
\[
 x=\left(1-\sum_{j\in N}t_j\right)v_A
   +\sum_{j\in N}t_j(v_A+r_j)
\]
is a convex combination, with a strictly positive
coefficient at $v_A$ whenever $x\ne v_A+r_i$.

\textbf{(iii):}  Let $F$ be a face of $Z$ containing $x\ne v_A+r_i$.
If $x=v_A$, the conclusion is immediate.
Otherwise, grouping the convex combination gives
$x=\lambda v_A+(1-\lambda)y$, where
$\lambda\in(0,1)$ and $y\in Z$.
The definition of a face then gives $v_A\in F$.

The final assertion follows from
$Z-v_A=\sum_{j\in N}[0,r_j]$.
\end{proof}

Set \[Z_A:=Z\cap\bigcap_{j\in N}
 \set*{x\in H:L_{j}(x-v_A)\ge1}; \qquad 
E_j:=Z_A\cap\set{x:L_j(x-v_A)=1},\quad \text{for $j\in N$}.\]

The polytope $K_A$ contains every point of $Z\setminus Z_A$ and every
point on an added facet of $Z_A$. Every point of
$Z\setminus K_A$ satisfies all added inequalities
strictly, so this part of $Z$ is unchanged. We next study the combinatorics of $Z_A$.

\begin{lemma}\label{Md:lem:replacement} The polytope $Z_A$ is full-dimensional in $H$. Furthermore, the following hold.
\begin{enumerate}[label=\textup{(\roman*)}]
\item $\V(Z)\cap Z_A=\V(Z)\cap\V(Z_A)=\V(Z)\setminus\set{v_A}$.
For every $j\in N$, the inequality
$L_{j}(x-v_A)\ge1$ defines the facet $E_j$ of $Z_A$.
This facet contains $c_A$ as a vertex, and its only vertex
belonging to $\V(Z)$ is $v_A+r_j$.
The faces of $Z$ containing $v_A$, other than $Z$ itself,
are precisely the distinct faces
\[
 F_{I,J}:=v_A+\sum_{h\in I\cup J}[0,r_h],
 \qquad I\subsetneq A,\quad J\subsetneq B,
\]
with $\dim F_{I,J}=\card(I\cup J)$. The vertices of $Z_A$
not belonging to $\V(Z)$ are $c_A$ and exactly one point
in the relative interior of each such face of dimension
at least two.

\item
Every proper face of $Z_A$ is either contained in some $E_j$
or has the form $F_A:=F\cap Z_A$ for a proper face $F$ of $Z$.
If $v_A\notin F$, then $F_A=F$.
For every proper face $F$ of $Z$ of dimension at least two,
we have $\dim F_A=\dim F$, and every vertex in
$\V(F_A)\setminus\V(F)$ is simple in $F_A$.
Moreover, every facet of this $F_A$ not contained in a facet
of $F$ contains exactly one vertex of $F$, which is a
neighbour of $v_A$ in $F$.

\item
For $j\in A$, the facet of $Z_A$ defined by
$L_{j}(x-v_A)=1$ is combinatorially equivalent
to a $(d-1)$-cube. For $j\in B$, it is projectively
equivalent to the polytope $ C_{d-2}\left(\frac{(d-1)^2(d-2)}4\right).$
\end{enumerate}
\end{lemma}

\begin{proof}
Set
$w:=x-v_A$ for $x\in H$.
Since $0$ lies in the relative interior of $Z$ and
$L_j(-v_A)=d+1>1$ for every $j\in N$, all defining
inequalities of $Z_A$ are strict at $0$.
Hence $Z_A$ is full-dimensional in $H$.

\begin{claim}\label{Md:cl:replacement1}
We have
$\V(Z)\cap Z_A=\V(Z)\cap\V(Z_A)
=\V(Z)\setminus\set{v_A}$.
For every $j\in N$, the only vertex of $Z$ satisfying
$L_j(x-v_A)=1$ is $v_A+r_j$.
The point $c_A$ is a vertex of $Z_A$, satisfies
every added equation, and is the only vertex
of $Z_A$ in the relative interior of $Z$.
\end{claim}

\begin{proof}[Proof of Claim~\ref{Md:cl:replacement1}]
By Proposition~\ref{prop:vertices-faces-Z},  for every vertex $v_S\ne v_A$ in $Z$, we have
\[
 v_S-v_A
 =-\sum_{a\in A\setminus S}g_a
   +\sum_{b\in S\setminus A}g_b
 =\sum_{a\in A\setminus S}r_a
   +\sum_{b\in S\setminus A}r_b.
\]
Because $S\ne A$, this is a nonempty sum of distinct
vectors $r_j$. Since $L_j(r_i)\ge1$ for every
$i,j\in N$ by the table in \eqref{Md:eq:table}, linearity of $L_j$ gives $L_j(v_S-v_A)\ge1$
for every $j\in N$.
Thus, $ \V(Z)\cap Z_A=\V(Z)\setminus\set{v_A}$. Since $Z_A\subseteq Z$, any expression of a
vertex $v\in\V(Z)\cap Z_A$ as a convex combination
$v=\lambda x+(1-\lambda)y$, with $x,y\in Z_A\subseteq Z$
and $0<\lambda<1$, forces $x=y=v$.
Thus $v\in\V(Z_A)$.
Moreover, equality in $L_{j}(x-v_A)\ge1$ holds
at a vertex of $Z$ only when $x=v_A+r_j$.

Since $c_A-v_A=(r_a+r_{a'})/({d+1})$,
Construction~\ref{Md:construction:functionals} of the linear functionals $L_j$   gives $ L_{j}(c_A-v_A)=1$ for $j\in N$.
Also, the point $c_A$ lies in the relative interior of $Z$: since $c_A=d/({d+1})v_A$,  $c_A$ lies on the
open segment from $0$ to $v_A$. As $0$ lies in the relative
interior of $Z$ and $v_A\in Z$, this segment lies in
the relative interior of $Z$. 

The added equations determine $c_A$ uniquely. 
Let $x\in H$ satisfy $L_j(x-v_A)=1$ for every $j\in N$,
and set $w:=x-c_A$. Since $L_j(c_A-v_A)=1$ for every
$j\in N$, subtraction gives $L_j(w)=0$ for every $j\in N$.
By Claim~\ref{Md:claim:functionals-span}(ii), the $L_j$ span
$H^*$. Hence every linear functional on $H$ vanishes at $w$.
In particular, applying the functional $y\mapsto w\cdot y$
gives $w\cdot w=0$, so $w=0$ and $x=c_A$. Thus the added
supporting hyperplanes intersect $Z_A$ in the singleton
$\set{c_A}$. Since this intersection is a face of $Z_A$,
$c_A$ is a vertex of $Z_A$.

Conversely, let $x$ be a vertex of $Z_A$ in the relative interior
of $Z$. 
Since $x$ is a vertex and $\dim H=d$, the added equations
active at $x$ include $d$ with linearly independent normals.
These $d$ equations have a unique solution in $H$.
Since $c_A$ satisfies all of them, $x=c_A$.
Thus $c_A$ is the only vertex of $Z_A$ in the relative interior of $Z$.
\end{proof}

\begin{claim}\label{Md:cl:replacement2}
Every $E_j$ is a facet of $Z_A$.
\end{claim}

\begin{proof}[Proof of Claim~\ref{Md:cl:replacement2}]
 Set $x_j:=\frac12(c_A+v_A+r_j)$.
Since $c_A$ lies in the relative interior of $Z$
and $v_A+r_j\in Z$, the point $x_j$ lies in the
relative interior of $Z$. Moreover,  Construction~\ref{Md:construction:functionals} gives
\[
 L_i(x_j-v_A)=\frac{1+L_i(r_j)}2,\quad \text{for $i\in N$}.
\]
The table in \eqref{Md:eq:table} therefore yields $L_j(x_j-v_A)=1$
and $L_i(x_j-v_A)>1$ for every $i\ne j$.
Thus every defining inequality of $Z_A$ except
the $j$th added inequality is strict at $x_j$.
A sufficiently small neighbourhood of $x_j$
in the hyperplane $L_j(x-v_A)=1$ within $H$
therefore lies in $E_j$. Hence $\dim E_j=d-1$.
\end{proof}

Claims~\ref{Md:cl:replacement1} and
\ref{Md:cl:replacement2} prove the assertions in (i) about
the vertices of $Z$ retained in $Z_A$ and the facets $E_j$.

\begin{claim}\label{Md:cl:replacement3} Every proper face of $Z_A$ is either
contained in some $E_j$ or has the form $F_A:=F\cap Z_A$
for a proper face $F$ of $Z$.  If $v_A\notin F$, then $F_A=F$.
If $v_A\in F$, then
\[
 F=v_A+\sum_{j\in I_0\cup J_0}[0,r_j]
 \quad\text{for some } I_0\subsetneq A,\ J_0\subsetneq B.
\]
If $\dim F\ge2$, then $\dim F_A=\dim F$.
If $F=[v_A,v_A+r_j]$ is an edge, then
$F_A=\set{v_A+r_j}$.
\end{claim}

\begin{proof}[Proof of Claim~\ref{Md:cl:replacement3}]
Let $J$ be a proper face of $Z_A$.
If an added inequality is active throughout $J$,
then $J\subseteq E_j$ for some $j$; otherwise, all
defining inequalities active throughout $J$ are
inherited from $Z$. Their supporting hyperplanes
intersect $Z$ in a proper face $F$, and $J=F\cap Z_A$.
The two families of faces may overlap. 

We first show that every proper face $F$ of $Z$ not
containing $v_A$ is unchanged. Suppose that some
$x\in F$ is excluded by an added inequality, so
$L_i(x-v_A)<1$ for some $i\in N$.
Lemma~\ref{Md:lem:KA} yields, after grouping terms,
a convex combination $x=\lambda v_A+(1-\lambda)y$,
where $\lambda\in(0,1)$ and $y\in Z$.
The definition of a face forces $v_A\in F$,
a contradiction. Hence $F\subseteq Z_A$, so
$F\cap Z_A=F$. 

Let  $F$ be  a proper face of $Z$ containing $v_A$.  Write $F=F(Z,u)$ with $0\ne u\in H$.
Since $v_A$ maximises $u\cdot x$ on $Z$ and $u\cdot g_j=u_j$ for $j\in N$, we have
$u_a\ge0$ for every $a\in A$: otherwise,
$v_A-g_a\in Z$ would satisfy
$u\cdot(v_A-g_a)=u\cdot v_A-u_a>u\cdot v_A$.
Similarly, $u_b\le0$ for every $b\in B$. Set
$I_0:=\set{a\in A:u_a=0}$ and
$J_0:=\set{b\in B:u_b=0}$. Since $\sum_j u_j=0$ and $u\ne0$, some coordinate
in $A$ is positive and some coordinate in $B$
is negative. Hence $I_0\subsetneq A$ and
$J_0\subsetneq B$.
By Proposition~\ref{prop:vertices-faces-Z} and
$[0,g_a]=g_a+[0,-g_a]$ for $a\in I_0$, $F$ has the form
\[
 F=v_A+\sum_{j\in I_0\cup J_0}[0,r_j].
\]
It follows that $F$ is a parallelotope.  Suppose that $\dim F=k\ge2$. Every vertex of $F$
except $v_A$ belongs to $F_A:=F\cap Z_A$.
The vertices of a $k$-dimensional parallelotope
other than one vertex still affinely span its
affine hull when $k\ge2$. Hence  $\dim F_A=\dim F.$
If $F=[v_A,v_A+r_j]$ is an edge, every $x\in F$ has the form
$x=v_A+tr_j$ with $0\le t\le1$. Since $L_j(r_j)=1$, we have
$L_j(x-v_A)=t$. If $x\in F_A$, then $x\in Z_A$, so
$L_j(x-v_A)\ge1$. Hence $t=1$. Conversely, $v_A+r_j\in Z_A$
by Claim~\ref{Md:cl:replacement1}, so $F_A=\set{v_A+r_j}$.
\end{proof}

\begin{claim}
    \label{Md:cl:DA}
Set $D_A:=\set{w\in H:w_a,w_{a'}\le w_b
\text{ for every }b\in B}$.
Every point of $D_A$ is a nonnegative combination
of the vectors $r_j$.
Moreover, if $w\in D_A$ satisfies $L_i(w)=1$ for
some $i\in N$, then $v_A+w\in K_A\subseteq Z$.
Unless $w=r_i$, this point admits a convex
representation using $v_A$ and its neighbours
with a strictly positive coefficient at $v_A$.
\end{claim}

\begin{proof}[Proof of Claim~\ref{Md:cl:DA}]
Let $w\in D_A$. Choose
$\max(w_a,w_{a'})\le\theta\le\min_{b\in B}w_b$,
and set $t_a:=\theta-w_a$ for $a\in A$ and
$t_b:=w_b-\theta$ for $b\in B$.
Then $t_j\ge0$, and
\eqref{Md:eq:H-gj-Td} and \eqref{Md:eq:ra-rb} give
\[
\begin{aligned}
 \sum_{j\in N}t_jr_j
 =\theta\left(\sum_{a\in A}r_a-\sum_{b\in B}r_b\right)
   -\sum_{a\in A}w_ar_a+\sum_{b\in B}w_br_b=\sum_{j\in N}w_jg_j=w-\frac{\sum_{j\in N}w_j}{d+1}\one
 =w,
\end{aligned}
\]
where the last equality follows from $w\in H$.
The remaining assertions follow from
Lemma~\ref{Md:lem:KA} applied to $x=v_A+w$.
\end{proof}

The \emph{star} of a vertex $v$ in the boundary complex of a
polytope $P$ is the subcomplex consisting of the facets of $P$
that contain $v$, together with all their faces.

\begin{claim}\label{Md:cl:coordinate-facets}
Set $c:=(d-1)^2(d-2)/4$, and write the coordinates of
$C_{d-1}(c)$ as $(U_a,U_{a'},(z_b)_{b\in B})$.
\begin{enumerate}[label=\textup{(\roman*)}]
    \item The star of $c_A$ in the boundary complex of $Z_A$ is
combinatorially isomorphic to the star of the origin in
the boundary complex of $C_{d-1}(c)$.
\item  The isomorphism sends $c_A$ to the origin. For $j\in A$,
it sends $E_j$ to the coordinate facet $U_j=0$, and for
$j\in B$, it sends $E_j$ to the coordinate facet $z_j=0$.
In each case, a projective map takes $E_j$ onto the
corresponding facet and each face of $E_j$ onto its
corresponding face.
\end{enumerate}
\end{claim}

\begin{proof}[Proof of Claim~\ref{Md:cl:coordinate-facets}]
Fix $j\in N$. We first describe $E_j$ in terms of $D_A$:
\[
 v_A+w\in E_j
 \quad\Longleftrightarrow\quad
 w\in D_A,\qquad L_h(w)\ge1\quad(h\in N),\qquad L_j(w)=1.
\]
For the forward implication, set $x:=v_A+w$. Since $x\in Z$,
we have $x_p-x_b\le1$ for every $p\in A$ and $b\in B$,
whereas $(v_A)_p-(v_A)_b=1$ by
Proposition~\ref{prop:vertices-faces-Z}(iii).
Thus $w_p\le w_b$, so $w\in D_A$.
The remaining conditions follow from $x\in E_j$.
Conversely, if $w\in D_A$ and $L_j(w)=1$, then
$v_A+w\in Z$ by Claim~\ref{Md:cl:DA}. The inequalities
$L_h(w)\ge1$ give $v_A+w\in Z_A$, and equality for $j$
gives $v_A+w\in E_j$.

We seek coordinates that take $E_j$ onto a coordinate facet
of $C_{d-1}(c)$.  For $x=v_A+w\in E_j$, the quantities $L_h(w)-1$ are
nonnegative, and $L_j(w)-1=0$.  To make the
change of coordinates linear, we replace $1$ by a variable
$\tau$ and use $\tau=1$ for points of $E_j$.
For $(w,\tau)\in H\times\R$, set
\[
 U_p:=\frac{L_p(w)-\tau}{d-1}\quad(p\in A),\qquad
 z_b:=\frac{d-2}{2}\bigl(L_b(w)-\tau\bigr)\quad(b\in B).
\]
By \eqref{Md:eq:La-La'} and \eqref{Md:eq:Lb-Lj},
\[
 U_a-U_{a'}=w_a-w_{a'},\qquad
 z_b-z_{b'}=w_{b'}-w_b\quad(b,b'\in B).
\]
Thus $U_p-w_p$ is independent of $p\in A$, and $z_b+w_b$
is independent of $b\in B$. Set $T$ equal to the sum of
these two quantities. Then
\[
 T-U_p-z_b=w_b-w_p\qquad(p\in A,\ b\in B).
\]
Moreover, \eqref{Md:eq:normalrelation} gives
\[
 \sum_{b\in B}z_b=c(U_a+U_{a'}).
\]
The sum equation holds for every $(w,\tau)\in H\times\R$. Set
\[
 W:=\set*{(U_a,U_{a'},(z_b)_{b\in B},T)\in\R^{d+2}:
          \sum_{b\in B}z_b=c(U_a+U_{a'})}.
\]
We first show that the linear map
\[
 \varrho:H\times\R\longrightarrow W,\qquad
 (w,\tau)\longmapsto(U_a,U_{a'},(z_b)_{b\in B},T)
\]
is an isomorphism. To prove injectivity, suppose that
$U_a=U_{a'}=T=0$ and $z_b=0$ for every $b\in B$.
Then $w_b-w_p=T-U_p-z_b=0$ for every $p\in A$ and $b\in B$.
Hence all coordinates of $w$ are equal. Since $w\in H$,
their sum is zero, so $w=0$. The definition of $U_a$ then
gives $\tau=0$. The domain $H\times\R$ has dimension
$d+1$, since $\dim H=d$. In $W$, the coordinates $U_a$,
$(z_b)_{b\in B}$, and $T$ can be chosen freely, and the
defining equation determines $U_{a'}$ because $c>0$.
Since $\card B=d-1$, we also have $\dim W=d+1$.
Thus $\varrho$ is an isomorphism onto $W$.

We identify each point $y\in C_{d-1}(c)$ with $(y,1)\in W$.
By \eqref{Md:eq:upperbounds}, this identifies $C_{d-1}(c)$
with the set of points $(U_a,U_{a'},(z_b)_{b\in B},T)\in W$
satisfying
\[
 T=1,\qquad U_p\ge0,\qquad z_b\ge0,\qquad U_p+z_b\le1
 \qquad(p\in A,\ b\in B).
\]

We now map $E_j$ to the corresponding coordinate facet of
$C_{d-1}(c)$. Let $x\in E_j$ and set $w:=x-v_A$.
We take $\tau=1$ because the added inequalities are
$L_h(w)\ge1$ for $h\in N$, with $L_j(w)=1$ on $E_j$.
Apply $\varrho$ to $(w,1)$ and obtain
$(U_a,U_{a'},(z_b)_{b\in B},T)\in W$.
Its last coordinate $T$ need not equal one. We show that
$T>0$, so that we may divide all the coordinates by $T$
to obtain a point in the hyperplane $T=1$.
Since $L_h(w)\ge1$ for every $h\in N$, all $U_p$ and $z_b$
are nonnegative. Since $w\in D_A$, we have $w_p\le w_b$,
so $U_p+z_b\le T$ for every $p\in A$ and $b\in B$.
In particular, $T\ge0$. If $T=0$, then every $U_p$ and $z_b$
is zero, and the identity $w_b-w_p=T-U_p-z_b$ gives
$w_b=w_p$ for every $p\in A$ and $b\in B$. All coordinates
of $w$ would then be equal, so $w=0$ because $w\in H$.
This contradicts $L_j(w)=1$. Thus $T>0$, and we may define
$f:E_j\to C_{d-1}(c)$ by
\[
 f(x):=\left(\frac{U_a}{T},\frac{U_{a'}}{T},
                  \left(\frac{z_b}{T}\right)_{b\in B}\right).
\]
The sum equation from $W$ is preserved, and the inequalities
$U_p+z_b\le T$ give $U_p/T+z_b/T\le1$. Hence
$f(x)\in C_{d-1}(c)$. Since $L_j(w)=1=\tau$, we have
$U_j=0$ if $j\in A$ and $z_j=0$ if $j\in B$.
To see that $f$ is injective, suppose that $f(x)=f(x')$ for
$x,x'\in E_j$. By the definition of $f$, $\varrho$ sends
$(x-v_A,1)$ to $(Tf(x),T)$ and $(x'-v_A,1)$ to $(T'f(x'),T')$;
equivalently, it sends $((x-v_A)/T,1/T)$ to $(f(x),1)$ and
$((x'-v_A)/T',1/T')$ to $(f(x'),1)$. Since $\varrho$ is
injective, $((x-v_A)/T,1/T)=((x'-v_A)/T',1/T')$.
Comparing the last coordinates gives $1=T/T'$. Comparing
the remaining coordinates then gives $x-v_A=x'-v_A$, so $x=x'$.

Conversely, let $y=(\bar U_a,\bar U_{a'},(\bar z_b)_{b\in B})$
belong to this coordinate facet. We now start with $T=1$,
since $y$ is represented by $(y,1)\in W$. Set
$(w,\tau):=\varrho^{-1}(y,1)$. This time $\tau$ need not
equal one. Since $T=1$, the inequalities of $C_{d-1}(c)$
give
\[
 w_b-w_p=1-\bar U_p-\bar z_b\ge0
 \qquad(p\in A,\ b\in B),
\]
so $w\in D_A$. The nonnegativity of the coordinates of $y$
gives $L_h(w)\ge\tau$ for every $h\in N$. The coordinate
equation $\bar U_j=0$ if $j\in A$, or $\bar z_j=0$ if
$j\in B$, gives $L_j(w)=\tau$. We have $w\ne0$: otherwise
$\tau=L_j(w)=0$, whereas $(w,\tau)$ maps to $(y,1)$.
By Claim~\ref{Md:cl:DA}, $w$ is a nonnegative combination
of the $r_h$, with at least one positive coefficient.
Since $L_j(r_h)\ge1$ for every $h\in N$ by
\eqref{Md:eq:table}, we have $\tau=L_j(w)>0$.
Hence $w/\tau\in D_A$, $L_h(w/\tau)\ge1$ for every $h\in N$,
and $L_j(w/\tau)=1$. By the characterisation of $E_j$ at
the start of the proof,
\[
 x:=v_A+w/\tau\in E_j.
\]
To verify that $f(x)=y$, apply $\varrho$ to
\[
 (x-v_A,1)=(w/\tau,1)=\frac1\tau(w,\tau).
\]
Since $\varrho(w,\tau)=(y,1)$, linearity gives
$(y/\tau,1/\tau)$ as the image of $(x-v_A,1)$.
Thus the last coordinate is $T=1/\tau$. By the definition
of $f$, we divide the coordinates $y/\tau$ by $T$, giving
$f(x)=(y/\tau)/(1/\tau)=y$. Thus $f$ maps $E_j$ bijectively onto the corresponding
coordinate facet of $C_{d-1}(c)$.

Since $\varrho$ is linear, its last coordinate $T(w,\tau)$
is linear in $(w,\tau)$. Hence $T(x-v_A,1)=T(x,0)+T(-v_A,1)$ and $\varrho(x-v_A,1)=\varrho(x,0)+\varrho(-v_A,1)$ are affine in $x$. Thus
\[
 (f(x),1)=\frac{\varrho(x-v_A,1)}{T},
\]
where $T=T(x-v_A,1)$ is positive on $E_j$.  Since $f$ maps $E_j$ onto the stated
coordinate facet of $C_{d-1}(c)$ and both facets have dimension $d-1$,  $f$ has the form required by
Lemma~\ref{lem:projective-criterion}, applied in their
affine hulls, which yields projective equivalence.

By Claim~\ref{Md:cl:replacement1}, $c_A$ lies in the relative
interior of $Z$ and satisfies every added equation. Thus the
facets of $Z_A$ containing $c_A$ are precisely the $E_j$.
The facets of $C_{d-1}(c)$ containing the origin are precisely
its coordinate facets, since every upper inequality defining $C_{d-1}(c)$  is strict
at the origin. Each projective equivalence takes faces to
faces. If $x\in E_j\cap E_k$, its image is obtained by dividing
$\varrho(x-v_A,1)$ by its last coordinate, whether we regard
$x$ as a point of $E_j$ or of $E_k$. Likewise, if $y$ belongs
to both corresponding coordinate facets of $C_{d-1}(c)$, its inverse is
$v_A+w/\tau$, where $(w,\tau)=\varrho^{-1}(y,1)$, regardless
of which facet we use. Thus the projective equivalences on
the individual facets give an isomorphism of the two stars. Finally, since $L_h(c_A-v_A)=1$ for every $h\in N$, the
definitions of $U_p$ and $z_b$ give $\varrho(c_A-v_A,1)=(0,T)$
with $T>0$. Dividing by $T$ gives $(f(c_A),1)=(0,1)$, so
$f(c_A)=0$.
\end{proof}

We now use the isomorphism of the two stars from Claim~\ref{Md:cl:coordinate-facets} to locate the
new vertices of $Z_A$ and determine how the modification
changes each proper face of $Z$ containing $v_A$.

\begin{claim}\label{Md:cl:replacement4}
The vertices of $Z_A$ not belonging to $\V(Z)$ are $c_A$
and one point in the relative interior of each proper face
of $Z$ that contains $v_A$ and has dimension at least two.
More precisely, for $I\subsetneq A$ and $J\subsetneq B$ set
\[
 F_{I,J}:=v_A+\sum_{h\in I\cup J}[0,r_h].
\]
If $\card(I\cup J)\ge2$, the new vertex in the relative
interior of $F_{I,J}$ belongs to $E_h$ precisely when
$h\in I\cup J$.

Let $F$ be a proper face of $Z$ of dimension at least two,
and set $F_A:=F\cap Z_A$. Every vertex in
$\V(F_A)\setminus\V(F)$ is simple in $F_A$.
Every facet of $F_A$ not contained in a facet of $F$
contains exactly one vertex of $F$, a neighbour of $v_A$ in $F$.
\end{claim}

\begin{proof}[Proof of Claim~\ref{Md:cl:replacement4}]
Every new vertex of $Z_A$ lies on an added facet: otherwise
only inequalities of $Z$ would be active there, so it would
already be a vertex of $Z$. By Claim~\ref{Md:cl:coordinate-facets},
the isomorphism of the two stars sends $c_A$ to the origin
and each added facet $E_h$ to its corresponding coordinate
facet of $C_{d-1}(c)$. It therefore gives a bijection between
the vertices on the added facets and the vertices of
$C_{d-1}(c)$ with at least one zero coordinate.

Let $(\bar U_a,\bar U_{a'},(\bar z_b)_{b\in B})$ be a
nonzero vertex of $C_{d-1}(c)$ lying on a coordinate facet.
Set $I:=\set{p\in A:\bar U_p=0}$ and
$J:=\set{b\in B:\bar z_b=0}$. By the vertex table in
\eqref{Md:eq:upperboundsvertices}, every pair
$I\subsetneq A$, $J\subsetneq B$ with $I\cup J\ne\varnothing$
occurs exactly once: the row specifies which of the two
$\bar U$-coordinates vanish, and $B\setminus J$ indexes
the positive $\bar z$-coordinates. Let $x=v_A+w$ be the
corresponding vertex of $Z_A$. By Claim~\ref{Md:cl:coordinate-facets}, if $h\in A$, then
$x\in E_h$ precisely when $\bar U_h=0$, that is, when $h\in I$.
If $h\in B$, then $x\in E_h$ precisely when $\bar z_h=0$,
that is, when $h\in J$. Thus the added facets containing $x$
are exactly the $E_h$ with $h\in I\cup J$. 

If $I\cup J=\set{h}$, then $x=v_A+r_h$: by
Claim~\ref{Md:cl:replacement1}, this neighbour of $v_A$ in $Z$ is a vertex
of $Z_A$ and lies on $E_h$ and no other added facet. Thus the pairs $(I,J)$ with $\card(I\cup J)=1$ give no
new vertices of $Z_A$. 

Now suppose that $\card(I\cup J)\ge2$. Then  $x$ lies on at least
two added facets. By Claim~\ref{Md:cl:replacement1}, the
only vertex of $Z$ on $E_h$ is $v_A+r_h$, and these
neighbours are distinct for distinct elements in $I\cup J$. Hence $x$ is not a vertex of $Z$.  Choose $h\in I\cup J$. Since $L_h(w)=1$ and
$x\ne v_A+r_h$, Lemma~\ref{Md:lem:KA}(iii) shows that
every face of $Z$ containing $x$ also contains $v_A$.
Thus, to locate $x$ in $Z$, we consider only the facet
equations through $v_A$. By \eqref{Md:eq:Z} and
Proposition~\ref{prop:vertices-faces-Z}(iii), these are precisely
the equations $x_p-x_b=1$ with $p\in A$ and $b\in B$.
Since $x=v_A+w$, it follows that $x_p-x_b=1+w_p-w_b$.
Moreover, by the construction of $f$ in the proof of
Claim~\ref{Md:cl:coordinate-facets}, we have 
$\bar U_p=U_p/T$ and $\bar z_b=z_b/T$, and  $w_b-w_p=T-U_p-z_b$, where $T>0$. 
Dividing $w_b-w_p=T-U_p-z_b$ by $T$ gives
\[
 \frac{w_b-w_p}{T}=1-\bar U_p-\bar z_b.
\]
Hence
\begin{equation}\label{Md:eq:replacement-w}
 x_p-x_b=1
 \quad\Longleftrightarrow\quad
 w_p=w_b
 \quad\Longleftrightarrow\quad
 \bar U_p+\bar z_b=1.
\end{equation}
For the vertex corresponding to $(I,J)$, the set $I$
determines the row of \eqref{Md:eq:upperboundsvertices},
and $B\setminus J$ indexes the positive $\bar z$-coordinates. In that row the positive $\bar z$-coordinates have value
$\beta$. If the vertex lies in the first or second row, its unique
positive $\bar U$-coordinate has value $\alpha$; if it lies
in the third row, both $\bar U$-coordinates have the same
value $\alpha$. In each case, $\alpha+\beta=1$. If $p\notin I$ and $b\notin J$,
then $\bar U_p+\bar z_b=\alpha+\beta=1$. If $p\in I$ or
$b\in J$, at least one summand is zero, so the sum is at most
$\max\{\alpha,\beta\}<1$. Thus, by \eqref{Md:eq:replacement-w},
the facets of $Z$ containing $x$ are exactly those defined
by $x_p-x_b=1$ with $p\in A\setminus I$ and $b\in B\setminus J$. 

These are also exactly the facets containing $F_{I,J}$.
To see this, write a point of $F_{I,J}$ as
$y=v_A+\sum_{h\in I\cup J}t_hr_h$, where $0\le t_h\le1$,
and set $t_h:=0$ for $h\notin I\cup J$. Since $r_p=-g_p$
for $p\in A$ and $r_b=g_b$ for $b\in B$, we have
\[
 y_p-y_b=1-t_p-t_b\qquad(p\in A,\ b\in B).
\]
Thus $y_p-y_b=1$ throughout $F_{I,J}$ precisely when
$p\notin I$ and $b\notin J$. Moreover, $F_{I,J}$ is a
face of $Z$: since $A\setminus I$ and $B\setminus J$ are nonempty,
choose $u\in H$ positive on $A\setminus I$, negative on
$B\setminus J$, and zero on $I\cup J$.
By Proposition~\ref{prop:vertices-faces-Z},
$F(Z,u)=F_{I,J}$.  Since $u_h=0$ precisely for $h\in I\cup J$, the same
proposition gives $\dim F_{I,J}=\card(I\cup J)$. The facet equations containing $F_{I,J}$ determine
$A\setminus I$ and $B\setminus J$, so distinct pairs $(I,J)$
give distinct faces.

Since $x$ and $F_{I,J}$ lie in exactly the same facets of $Z$,
$x$ lies in the relative interior of $F_{I,J}$.
By Claim~\ref{Md:cl:replacement3}, the proper faces of $Z$
containing $v_A$ and having dimension at least two are precisely
the $F_{I,J}$ with $\card(I\cup J)\ge2$.
Each contains exactly one new vertex of $Z_A$ in its relative
interior. Since every new vertex lies on an added facet, these
vertices and $c_A$ are all the new vertices of $Z_A$.

It remains to consider $F_A$. If $v_A\notin F$, then $F_A=F$
by Claim~\ref{Md:cl:replacement3}. Otherwise write $F=F_{I_0,J_0}$,
and set $k:=\dim F$. Let $x\in\V(F_A)\setminus\V(F)$.
Let $H_F$ be a supporting hyperplane of $Z$ exposing $F$.
Since $Z_A\subseteq Z$, $Z_A$ and  $Z$ lie in the same closed halfspace
bounded by $H_F$, and
\[
 Z_A\cap H_F=Z_A\cap(Z\cap H_F)=Z_A\cap F=F_A.
\]
Since $F_A\ne\varnothing$, $H_F$ supports $Z_A$ and exposes
$F_A$.  Thus $x$ is a
vertex of $Z_A$. It is not a vertex of $Z$, since every
vertex of $Z$ lying in $F$ is a vertex of $F$. Moreover,
$x\ne c_A$, because $F$ is proper and $c_A$ lies in the
relative interior of $Z$. By the vertex classification of $Z_A$ just
proved, $x$ lies in the relative interior of some $F_{I,J}$.
Hence $F_{I,J}$ is the smallest face of $Z$ containing $x$,
so $F_{I,J}\subseteq F=F_{I_0,J_0}$. 

For each $h\in I\cup J$, the edge $[v_A,v_A+r_h]$ of $F_{I,J}$
is also an edge of $F_{I_0,J_0}$, since $F_{I,J}\subseteq F_{I_0,J_0}$.
The edges of $F_{I_0,J_0}$ at $v_A$ are indexed by $I_0\cup J_0$,
so $I\cup J\subseteq I_0\cup J_0$. Intersecting with $A$ and $B$
gives $I\subseteq I_0$ and $J\subseteq J_0$, respectively. 
Set $s:=\card(I\cup J)$. Since $x\in F=v_A+\sum_{h\in I_0\cup J_0}[0,r_h]$, we may write
\[
 x=v_A+\sum_{h\in I_0\cup J_0}t_hr_h,\qquad 0\le t_h\le1.
\]
The coefficients $t_h$ are unique because $I_0\cup J_0\subsetneq N$,
every proper subset of the generators $g_h$ is linearly
independent, and $r_h=\pm g_h$ for each $h$.   Since $x$ lies in the relative interior of $F_{I,J}$, we have
$0<t_h<1$ for every $h\in I\cup J$: if $t_h=0$ or $t_h=1$,
then $x$ would lie on the corresponding facet of $F_{I,J}$.
Moreover, $x\in F_{I,J}$ can be represented using only the
vectors $r_h$ with $h\in I\cup J$. By uniqueness of its
representation in $F_{I_0,J_0}$, we therefore have $t_h=0$
for the remaining $k-s$ indices in $(I_0\cup J_0)\setminus(I\cup J)$.  Thus, among
the inequalities $0\le t_h\le1$ defining $F$, exactly $k-s$
are active at $x$. Among the added inequalities, precisely
those indexed by $I\cup J$ are active at $x$, giving another
$s$. Every facet of $F_A$ containing $x$ is defined by one
of these active inequalities, so at most $(k-s)+s=k$ facets
of $F_A$ contain $x$. Since $\dim F_A=k$,  $x$ is simple in $F_A$. 

Finally, we show that every facet of $F_A$ not contained in a
facet of $F$ contains exactly one vertex of $F$. Such a facet
has the form $F_A\cap E_h$ for some $h\in N$. By
Claim~\ref{Md:cl:replacement1}, $v_A+r_h$ is the only vertex
of $Z$ on $E_h$, so it is the only possible vertex of $F$
in $F_A\cap E_h$. Suppose that $F_A\cap E_h$ contains no
vertex of $F$, and choose a vertex $x$ of $F_A\cap E_h$.
Then $x$ is a new vertex lying in the relative interior of
some $F_{I,J}\subseteq F$. Since $x\in E_h$, the vertex
classification gives $h\in I\cup J\subseteq I_0\cup J_0$.
Thus $[v_A,v_A+r_h]$ is an edge of $F$. Its endpoint $v_A+r_h$
belongs to $E_h$ and hence to $F_A\cap E_h$, a contradiction.
\end{proof}

Claims~\ref{Md:cl:replacement3} and~\ref{Md:cl:replacement4}
complete the proof of (i) and prove (ii).

\begin{claim}\label{Md:cl:replacement5}
For every $a\in A$, the facet $E_a$ is
combinatorially equivalent to a $(d-1)$-cube.
\end{claim}

\begin{proof}[Proof of Claim~\ref{Md:cl:replacement5}]
For $a\in A$, the facet $E_a$ corresponds to the facet
$U_a=0$ of $C_{d-1}(c)$. This facet is combinatorially
equivalent to a $(d-1)$-cube by Claim~\ref{Md:cl:upperbounds4}.
\end{proof}

\begin{claim}\label{Md:cl:replacement6}
For every $b\in B$, the facet $E_b$ is projectively
equivalent to $C_{d-2}\bigl((d-1)^2(d-2)/4\bigr)$.
\end{claim}

\begin{proof}[Proof of Claim~\ref{Md:cl:replacement6}]
By Claim~\ref{Md:cl:coordinate-facets}, $E_b$ is projectively
equivalent to the facet $z_b=0$ of $C_{d-1}(c)$.
By Claim~\ref{Md:cl:upperbounds4}, deleting the coordinate
$z_b$ identifies this facet affinely with $C_{d-2}(c)$. 
\end{proof}

Claims~\ref{Md:cl:replacement5} and
\ref{Md:cl:replacement6} prove (iii).
\end{proof}

We now compare two modifications $Z_A$ and $Z_{A'}$ and restore
the notation $L_{A,h}$ to distinguish their
defining functionals.

\begin{lemma}\label{Md:lem:noninterference}
Let $A=\set{0,i}$ and $A'=\set{0,j}$, where $i\ne j$.
Set
\[
 Z_A:=Z\cap\bigcap_{h\in N}
 \set*{x\in H:L_{A,h}(x-v_A)\ge1},
 \qquad
 E_{A,h}:=Z_A\cap\set{x:L_{A,h}(x-v_A)=1},
\]
and define $Z_{A'}$ and $E_{A',h}$ analogously.
Then the following hold
\begin{enumerate}[label=\textup{(\roman*)}]
    \item Every $E_{A,h}$ is contained in $Z_{A'}$,
and every $E_{A',h}$ is contained in $Z_A$.
\item For every $h,q\in N$,
\[
 Z\cap\set{x\in H:L_{A,h}(x-v_A)=1}
 \cap\set{x\in H:L_{A',q}(x-v_{A'})=1}
 \subseteq\set{g_0,g_0+g_i+g_j}\subseteq\V(Z).
\]
Both points $g_0$ and $g_0+g_i+g_j$ are vertices of $Z$
retained by both modifications.

\item Every vertex of $Z_A\cap Z_{A'}$ is already a
vertex of $Z_A$ or $Z_{A'}$.
\end{enumerate}
Thus each $Z_A$ or $Z_{A'}$ preserves the added facets
of the other, and applying them together creates
no additional vertices.
\end{lemma}

\begin{proof}
We first compare $K_A$ and $K_{A'}$.
For the modification at $v_A=g_0+g_i$, the
oriented vectors satisfy $r_i=-g_i$ and $r_j=g_j$.
Consequently,
\[
 v_A+r_i=g_0,\qquad
 v_A+r_j=g_0+g_i+g_j.
\]
Each of these two points satisfies $x_i=x_j$.
At $v_A$, we have $(v_A)_i-(v_A)_j=1$.
For every $h\in N$, we have
\[
 (v_A+r_h)_i-(v_A+r_h)_j=
 \begin{cases}
 0,&h\in\set{i,j},\\
 1,&h\notin\set{i,j}.
 \end{cases}
\]
It follows that
\[
 K_A\subseteq\set{x:x_i-x_j\ge0},
 \qquad
 K_A\cap\set{x:x_i=x_j}
 =[g_0,g_0+g_i+g_j].
\]
Interchanging $i$ and $j$ gives
\[
 K_{A'}\subseteq\set{x:x_i-x_j\le0},
 \qquad
 K_A\cap K_{A'}=[g_0,g_0+g_i+g_j].
\]

Suppose that $x\in Z$ satisfies
$L_{A,h}(x-v_A)\le1$ for some $h\in N$.
If $x\ne v_A+r_h$, Lemma~\ref{Md:lem:KA}(ii) gives
\[
 x=\lambda v_A+\sum_{\ell\in N}\lambda_\ell(v_A+r_\ell),
 \qquad \lambda>0,\quad \lambda_\ell\ge0,\quad
 \lambda+\sum_{\ell\in N}\lambda_\ell=1.
\]
Thus, using the
differences $(v_A+r_\ell)_i-(v_A+r_\ell)_j$ computed above gives    $x_i-x_j=\lambda+\sum_{\ell\in N\setminus\set{i,j}}\lambda_\ell
 \ge\lambda>0$. If $x=v_A+r_h$ and $h\notin\set{i,j}$, the same
strict inequality holds. Thus, unless
$x\in\set{g_0,g_0+g_i+g_j}$, we have
$x\notin K_{A'}$.
By the contrapositive of Lemma~\ref{Md:lem:KA},
\[
 L_{A',q}(x-v_{A'})>1
 \qquad\text{for every }q\in N.
\]
The corresponding assertion holds with $A$ and
$A'$ interchanged.

The two exceptional points $g_0$ and $g_0+g_i+g_j$ are neighbours of both
selected vertices $v_A$ and $v_{A'}$:
\[
 g_0=v_A-g_i=v_{A'}-g_j,\qquad
 g_0+g_i+g_j=v_A+g_j=v_{A'}+g_i.
\]
Since every entry in the table in \eqref{Md:eq:table} is at least
one, both points satisfy every added inequality
of both modifications.

Every $x\in E_{A,h}$ satisfies $L_{A,h}(x-v_A)=1$ and hence,
by the preceding two paragraphs, belongs to $Z_{A'}$.
Thus $E_{A,h}\subseteq Z_{A'}$, and interchanging $A$ and $A'$
gives $E_{A',h}\subseteq Z_A$. This proves (i).  

\textbf{(ii):} The same argument shows that, if $x\in Z$ lies
on an added supporting hyperplane from each
modification, then
$x\in\set{g_0,g_0+g_i+g_j}$.
Thus no point outside $\V(Z)$ can satisfy added
equations from both modifications.

\textbf{(iii):} Finally, let $x$ be a vertex of $Z_A\cap Z_{A'}$.
If $x\in\V(Z)$,  then  it is a vertex of both
$Z_A$ and $Z_{A'}$, by Lemma~\ref{Md:lem:replacement}(i).
Otherwise, added equations from at most one
modification are active at $x$.
Consequently, all defining equations active at
$x$ in $Z_A\cap Z_{A'}$ are also defining equations
of one of $Z_A$ or $Z_{A'}$.
Since these equations determine $x$ uniquely
in $H$, it is a vertex of that polytope.
\end{proof}

\subsection{Indecomposability of \texorpdfstring{$\mathsf{M}_d$}{Md} and
decomposability of all proper \texorpdfstring{$k$}{k}-faces
for \texorpdfstring{$k\ge 2$}{kge2}}

\begin{theorem}\label{Md:thm:main}
For every $d\ge4$, $\mathsf{M}_d$ is an indecomposable $d$-polytope and has
$(3d+4)2^{d-1}-d^2-5d-2$ vertices.
Every proper face of dimension at least two is decomposable,
and every \(2\)-face is a quadrilateral.
\end{theorem}

\begin{proof}
The origin is interior to $Z$ relative to $H$.
For every selected $A=\set{0,i}$  where $1\le i\le d$,
\[
 -v_A=\sum_{a\in A}r_a,
 \qquad L_{A,j}(0-v_A)=d+1>1 \quad (0\le j\le d).
\]
Hence the origin remains interior to $\mathsf{M}_d$ relative
to $H$. Thus $\mathsf{M}_d\subseteq Z$ is a $d$-dimensional polytope.

By Lemma~\ref{Md:lem:noninterference}, every added
facet of each $Z_A$ is contained in every other
$Z_{A'}$. It therefore remains unchanged in $\mathsf{M}_d$.
Moreover, at a point of an added facet that is
not a vertex of $Z$, every added inequality from another
modification is strict. Consequently, near such
a point, $\mathsf{M}_d$ coincides with $Z_A$.
We use these consequences throughout the proof.

We first count the vertices of $\mathsf{M}_d$. Of the
$2^{d+1}-2$ vertices of $Z$, exactly the $d$ vertices
$v_{\set{0,i}}$, $1\le i\le d$, are removed. For each
modification, the proper faces of $Z$ containing $v_A$ are
indexed by $I\subsetneq A$ and $J\subsetneq B$, by
Lemma~\ref{Md:lem:replacement}(i). There are
$3(2^{d-1}-1)$ such pairs. The empty pair gives $v_A$,
and the $d+1$ singleton choices for $I\cup J$ give its edges.
Every remaining pair gives one new vertex, and $c_A$ is one
further vertex. Thus the number of new vertices is
\[
 3(2^{d-1}-1)-1-(d+1)+1=3\cdot2^{d-1}-d-4.
\]
By Lemma~\ref{Md:lem:noninterference}, these new vertices
are retained and are distinct for different modifications.
Let $x\in\V(\mathsf{M}_d)\setminus\V(Z)$. At least one added
inequality is active at $x$; otherwise the inequalities of
$Z$ active at $x$ would already determine $x$ as a vertex
of $Z$. By Lemma~\ref{Md:lem:noninterference}(ii), all added
inequalities active at $x$ belong to a single modification
at $v_A$. Thus the equations active at $x$ already determine
it as a vertex of $Z_A$.
Hence
\[
 f_0(\mathsf{M}_d)
 =(2^{d+1}-2-d)+d(3\cdot2^{d-1}-d-4)
 =(3d+4)2^{d-1}-d^2-5d-2.
\]

\begin{claim}\label{Md:cl:main1}
For every proper face $F_0$ of $Z$ of dimension
at least two, the intersection $F_0\cap \mathsf{M}_d$
has the same dimension as $F_0$ and contains
a vertex of $Z$. If $\dim F_0=2$, then
$F_0\cap \mathsf{M}_d$ is a quadrilateral.
\end{claim}

\begin{proof}[Proof of Claim~\ref{Md:cl:main1}]
Set $k:=\dim F_0$. By Proposition~\ref{prop:vertices-faces-Z},
the vertices of $F_0$ are $v_{U\cup J}$ for $J\subseteq W$,
where $U$ and $W$ are the sets of positive and zero coordinates
of an exposing vector in $H$. Thus $U\ne\varnothing$ and
$\card W=k$. In particular, $v_{U\cup W}$ is retained:
its label has at least three elements, whereas all removed labels
have two. If $k\ge3$, then the $k$ neighbours of this vertex
in $F_0$ are retained as well, since their labels have
$\card U+k-1\ge3$ elements. These neighbours, together with
$v_{U\cup W}$, affinely span the parallelotope $F_0$, proving
$\dim(F_0\cap\mathsf{M}_d)=k$.

Suppose that $k=2$. By Lemma~\ref{Md:lem:replacement}(i), each
modification at a vertex of $F_0$ replaces that vertex by a
single new vertex in the relative interior of $F_0$: the only
face of $F_0$ of dimension at least two is $F_0$ itself.
A modification at a vertex outside $F_0$ leaves $F_0$
unchanged by Lemma~\ref{Md:lem:replacement}(ii).
The vertex count preceding this claim shows that all these new
vertices survive, that they are distinct, and that combining
the modifications creates no other vertices. Since $F_0\cap
\mathsf{M}_d$ is a face of $\mathsf{M}_d$, its vertices are
exactly the vertices of $\mathsf{M}_d$ lying in $F_0$.
It therefore has four vertices, as did $F_0$, and is a quadrilateral.
\end{proof}

\begin{claim}\label{Md:cl:main2}
The polytope $\mathsf{M}_d$ is indecomposable.
\end{claim}

\begin{proof}[Proof of Claim~\ref{Md:cl:main2}]
Let $\phi$ be a decomposing function on $\mathsf{M}_d$.
Fix $p_0\in\V(\mathsf{M}_d)$, and set
$\widetilde\phi(v):=\phi(v)-\phi(p_0)$.
Along every edge $[v,w]$, the difference
$\phi(w)-\phi(v)$ is parallel to $w-v\in H$,
so it belongs to $H$.
For a path $p_0=v_0,v_1,\ldots,v_s=v$ in $G(\mathsf{M}_d)$,
\[
 \widetilde\phi(v)
 =\sum_{j=1}^{s}
   \bigl(\phi(v_j)-\phi(v_{j-1})\bigr)\in H.
\]
The connectivity of $G(\mathsf{M}_d)$ therefore gives
$\widetilde\phi(v)\in H$ at every vertex.
This translation preserves all image differences
and preserves whether the function is a homothety.
Replacing $\phi$ by $\widetilde\phi$, we may
thus assume that all its values lie in $H$.

If a facet of $\mathsf{M}_d$ has normal $n\in H$, then
$n\cdot\phi(v)$ is constant on its vertices: along each edge $[v,w]$ of the facet,
the vector $\phi(w)-\phi(v)$ is parallel to
$w-v$ and hence orthogonal to $n$;
the assertion follows because the graph of the facet is connected.

We first determine $\phi$ on the retained vertices of $Z$.
For $j\in N$, set
\[
 y_j:=\phi(v_{N\setminus\set{j}}),\qquad
 \ell_j:=y_j+\R g_j .
\]
We show that these $d+1$ lines pass through a common point.
Let $j,k\in N$ be distinct. The vertex
$v_{N\setminus\set{j,k}}$ is retained, since its label has
cardinality $d-1\ge3$, whereas every removed vertex has
a two-element label.
\textbf{This is where the proof uses $d\ge4$: when $d=3$,
the vertex $v_{N\setminus\set{j,k}}$ need not be retained.}
In $Z$ it is adjacent to
$v_{N\setminus\set{j}}$ and $v_{N\setminus\set{k}}$ by edges
parallel to $g_k$ and $g_j$, respectively, by
Proposition~\ref{prop:vertices-faces-Z}. Both edges remain
edges of $\mathsf{M}_d$: their endpoints
are retained, so each entire edge lies in $\mathsf{M}_d$
and is exposed by the same functional as in $Z$. Set
$y_{jk}:=\phi(v_{N\setminus\set{j,k}})$. Since $\phi$
preserves edge directions, there are scalars $\alpha,\beta$
such that
\[
 y_j=y_{jk}+\alpha g_k,\qquad y_k=y_{jk}+\beta g_j.
\]
Hence $y_j+\beta g_j=y_k+\alpha g_k$. This point belongs
to both $\ell_j$ and $\ell_k$, and it is their unique
intersection because $g_j$ and $g_k$ are linearly independent.

Set $p$ equal to the intersection of $\ell_0$ and $\ell_1$.
For each $j\notin\set{0,1}$, the line $\ell_j$ meets both
$\ell_0$ and $\ell_1$. If it met them at different points,
it would lie in their plane, contrary to the independence of
$g_0,g_1,g_j$. Hence $p\in\ell_j$ for every $j\in N$.
For each $j$, set $\lambda_j$ equal to the unique scalar
such that $y_j=p-\lambda_jg_j$.

Let $v_S$ be any retained vertex of $Z$. For $i\in S$ and
$j\notin S$, both $v_S$ and $v_{N\setminus\set{j}}$ belong to
the facet of $Z$ defined by $x_i-x_j=1$, by
Proposition~\ref{prop:vertices-faces-Z}(iii).
Since $\mathsf{M}_d\subseteq Z$, the inequality $x_i-x_j\le1$
also holds on $\mathsf{M}_d$. By Claim~\ref{Md:cl:main1},
the points of $\mathsf{M}_d$ satisfying $x_i-x_j=1$ form
a facet. Both polytopes have affine hull $H$, so $e_i-e_j$
is also an outward normal to this facet of $\mathsf{M}_d$.
Hence $(e_i-e_j)\cdot\phi$ takes the same value at its
vertices $v_S$ and $v_{N\setminus\set{j}}$, giving
\[
 (e_i-e_j)\cdot\phi(v_S)
 =(e_i-e_j)\cdot y_j=p_i-p_j+\lambda_j .
\]
Since $(e_i-e_j)\cdot g_h$ equals $1$ for $h=i$, $-1$
for $h=j$, and zero otherwise, we have 
\[
 (e_i-e_j)\cdot
 \left(p-\sum_{h\notin S}\lambda_hg_h\right)
 =p_i-p_j+\lambda_j
 =(e_i-e_j)\cdot\phi(v_S).
\]  The difference of the two vectors $p-\sum_{h\notin S}\lambda_hg_h$ and $\phi(v_S)$ therefore has
equal coordinates at $i$ and $j$ for every $i\in S$ and
$j\notin S$. Both sets $S$ and $N\setminus S$ are nonempty, so all its coordinates
are equal. The difference belongs to $H$, and hence is zero.
Setting $t:=p-\sum_{h\in N}\lambda_hg_h$, we obtain
\begin{equation}\label{Md:eq:generator}
 \phi(v_S)=t+\sum_{h\in S}\lambda_hg_h.
\end{equation}

Let $A=\set{0,i}$ be a selected set, and set
$B:=N\setminus A$ and
\[
 u_A:=t+\sum_{a\in A}\lambda_ag_a.
\]
Each neighbour $v_A+r_j$ of $v_A$ is retained
in $\mathsf{M}_d$, by Lemma~\ref{Md:lem:replacement}(i)
and Lemma~\ref{Md:lem:noninterference}(i).
By \eqref{Md:eq:generator}, $\phi(v_A+r_j)$ is
$u_A+\lambda_jr_j$: if $j\in A$, then $r_j=-g_j$ and
$v_A+r_j=v_{A\setminus\set{j}}$; if $j\in B$,
then $r_j=g_j$ and $v_A+r_j=v_{A\cup\set{j}}$.

Let $j\in N$.  The added facet $E_{A,j}$ contains both
$v_A+r_j$ and $c_A$, by
Lemma~\ref{Md:lem:replacement}(i), and remains
unchanged in $\mathsf{M}_d$, by
Lemma~\ref{Md:lem:noninterference}(i).  For every edge $[v,w]$ of $E_{A,j}$, we have
$L_{A,j}(w-v)=0$. Since $\phi(w)-\phi(v)$ is a scalar
multiple of $w-v$, it follows that
$L_{A,j}(\phi(w))=L_{A,j}(\phi(v))$.
The graph of $E_{A,j}$ is connected, so $L_{A,j}\circ\phi$
takes the same value at all its vertices. Hence
\[
 L_{A,j}\bigl(\phi(c_A)\bigr)
 =L_{A,j}\bigl(\phi(v_A+r_j)\bigr)
 =L_{A,j}(u_A)+\lambda_jL_{A,j}(r_j)
 =L_{A,j}(u_A)+\lambda_j.
\]
By linearity, $L_{A,j}(\phi(c_A)-u_A)=\lambda_j$.
Since $j\in N$ was arbitrary, we may substitute these values
for every $j\in N$ when evaluating \eqref{Md:eq:normalrelation}
at $\phi(c_A)-u_A$. As $A=\set{0,i}$, this gives
\[
 \frac{\lambda_0+\lambda_i}{2}
 =\frac{\sum_{j\notin\set{0,i}}\lambda_j}{d-1}.
\]
Thus, for every $i\in\set{1,\ldots,d}$,
\[
 (d+1)(\lambda_0+\lambda_i)=2\sum_{j\in N}\lambda_j.
\]
For $i,k\in\set{1,\ldots,d}$, subtracting the
corresponding equations gives $ (d+1)(\lambda_i-\lambda_k)=0$.
Thus $\lambda_i=\lambda_k$, and hence
$\lambda_1=\cdots=\lambda_d$.
Set $\rho$ equal to their common value.
Substitution gives $\lambda_0=\rho$ as well.

It follows from \eqref{Md:eq:generator} that
$\phi(v)=t+\rho v$ at every retained vertex
of $Z$. Every facet inherited from $Z$ contains
such a vertex by Claim~\ref{Md:cl:main1}, and
every added facet contains the
retained vertex $v_A+r_j$. Thus every facet contains a retained vertex $v$,
where $\phi(v)=t+\rho v$.
If $n$ is a normal of that facet, then for
every vertex $w$ of the facet,
\[
 n\cdot\phi(w)=n\cdot\phi(v)
 =n\cdot(t+\rho v)=n\cdot(t+\rho w).
\]
Here the first equality holds because $n\cdot\phi$ takes the same
value at every vertex of the facet. The last holds because
$v$ and $w$ lie in the same hyperplane with normal $n$,
so $n\cdot v=n\cdot w$.

Let $v\in\V(\mathsf{M}_d)\setminus\V(Z)$. For every intrinsic normal $n$ of a facet
containing $v$, the preceding argument gives
\[
 n\cdot\bigl(\phi(v)-t-\rho v\bigr)=0.
\]
Since $v$ is a vertex of $\mathsf{M}_d$, these incident
facet normals span $H$.
Thus $\phi(v)-t-\rho v$ is orthogonal to $H$.
It also belongs to $H$, because $\phi(v)$,
$t$, and $v$ belong to $H$.
Hence it is zero, and $\phi(v)=t+\rho v$.
Hence every decomposing function is a homothety,
and $\mathsf{M}_d$ is indecomposable.
\end{proof}

\begin{claim}\label{Md:cl:main3}
Every proper face of $\mathsf{M}_d$ of dimension at least two
is decomposable. Every 2-face is a quadrilateral.
\end{claim}

\begin{proof}[Proof of Claim~\ref{Md:cl:main3}]
Let $F$ be a proper face of $\mathsf{M}_d$, and set
$k:=\dim F\ge2$.

Suppose first that $F$ is contained in an added
facet $E_{A,j}$.
This facet is unchanged by the other modifications,
by Lemma~\ref{Md:lem:noninterference}(i).
By Lemma~\ref{Md:lem:replacement}(iii),
it is either combinatorially equivalent to a
$(d-1)$-cube or projectively equivalent to
 $C_{d-2}((d-1)^2(d-2)/4)$. In the first case, $F$ is combinatorially
equivalent to a $k$-cube.
Since $k\ge2$, it is simple and is not a simplex,
so it is decomposable by \cite[Theorem~15]{She63}. In the second case, the corresponding face of
$C_{d-2}((d-1)^2(d-2)/4)$ has dimension $k$
and is decomposable by
Lemma~\ref{Md:lem:upperbounds}.
Hence $F$ is decomposable by the projective invariance
of decomposability \cite[Section~2]{Kal84}; see also the note after Lemma~\ref{lem:projective-criterion}. If \(k=2\), then \(F\) is a quadrilateral in the cube case
and also in the projective case, since the corresponding
\(2\)-face of \(C_{d-2}((d-1)^2(d-2)/4)\) is a quadrilateral
by Lemma~\ref{Md:lem:upperbounds}.

Now suppose that $F$ is not contained in an
added facet.
Every facet of $\mathsf{M}_d$ containing $F$ is then
inherited from $Z$.
Set $F_0$ equal to the intersection in $Z$
of the corresponding facets. Then $F=\mathsf{M}_d\cap F_0$.
Here $F_0$ is a proper face of $Z$ and
$\dim F_0\ge k\ge2$.
Claim~\ref{Md:cl:main1} gives $\dim F_0=k$.
Moreover, $F_0$ is a parallelotope by
Proposition~\ref{prop:vertices-faces-Z}. If $k=2$, Claim~\ref{Md:cl:main1} shows that
$F$ is a quadrilateral and decomposable by
Proposition~\ref{prop:three-decomposability}.
Suppose that $k\ge3$.
We count the facets incident with the vertices
of $F$ and apply Lemma~\ref{lem:support}(iv).

We first determine the facets of $F$ inherited from $F_0$.
Let $G_0$ be a facet of $F_0$.
Since $\dim G_0=k-1\ge2$,
Claim~\ref{Md:cl:main1} gives
$\dim(G_0\cap \mathsf{M}_d)=k-1$.
Hence $G_0\cap \mathsf{M}_d=G_0\cap F$ is a facet of $F$.
Thus all $2k$ facets of $F_0$ survive.

Let $G$ be a facet of $F$ not contained in a
facet of $F_0$. Then
$G$ is defined by an added equation from some
modification at $v_A$.
Thus $G=F\cap E_{A,j}$ for some $j\in N$.
By Lemma~\ref{Md:lem:noninterference}(i),
$E_{A,j}\subseteq \mathsf{M}_d$, so
\[
 G=F_0\cap E_{A,j}.
\]
By Lemma~\ref{Md:lem:replacement}(ii),
$\dim(F_0\cap Z_A)=k$.
Consequently, $G$ is also a facet of
$F_0\cap Z_A$. Set $q$ equal to the number of facets of $F$
not contained in a facet of $F_0$.  Hence $F$ has $2k+q$ facets. 
Parts (i) and (ii) of Lemma~\ref{Md:lem:replacement} show that
$G$ contains exactly one vertex of $F_0$,
namely $v_A+r_j$.

Finally, we show that every vertex of $F$
not inherited from $F_0$ is simple. Let $x\in\V(F)\setminus\V(F_0)$.
Then $x\notin\V(Z)$. 
At least one added inequality is active at $x$.
By Lemma~\ref{Md:lem:noninterference}(ii),
all added inequalities active there belong
to a single modification, say at $v_{A'}$:
equality in added inequalities from
two distinct modifications would force
$x\in\V(Z)$.
Every added inequality from another modification is
strict at $x$. Hence, in a sufficiently small
neighbourhood of $x$, the face $F$ coincides
with $F_0\cap Z_{A'}$.
Since the two polytopes coincide near $x$ and $x$ is a vertex
of $F$, it is also a vertex of $F_0\cap Z_{A'}$. As
$x\notin\V(F_0)$, Lemma~\ref{Md:lem:replacement}(ii) gives
that $x$ is simple in $F_0\cap Z_{A'}$. Since $F$ and $F_0\cap Z_{A'}$ coincide in a neighbourhood
of $x$, they have the same supporting hyperplanes at $x$
in $\aff F_0$, and each such hyperplane cuts out a facet
through $x$ in one polytope if and only if it does so in
the other. Hence exactly $k$ facets of $F$ contain $x$,
so $x$ is simple in $F$. 

For each $x\in\V(F)$, set $s_x$ equal to the
number of facets of $F$ containing $x$.  Each retained vertex
$x\in\V(F_0)\cap\V(F)$ is incident with
exactly $k$ facets inherited from $F_0$, since $F_0$ is a  simple $k$-polytope.
Thus $s_x-k$ counts the added facets
containing $x$. Each facet of $F$ not contained in a facet of $F_0$ contains exactly one retained vertex, namely a vertex of the form $v_A+r_j$.
Counting incidences between added facets
and retained vertices therefore gives
\[
 \sum_{x\in\V(F_0)\cap\V(F)}(s_x-k)=q.
\]
Every vertex in $\V(F)\setminus\V(F_0)$
is simple in $F$, so it contributes zero. Consequently,
\[
 \sum_{x\in\V(F)}(s_x-k)=q.
\]
Lemma~\ref{lem:support}(iv) now gives
\[
 \lambda(F)\ge(2k+q)-k-q=k>1.
\]
Hence $F$ is decomposable by
Lemma~\ref{lem:support}(iii).
\end{proof}

Claims~\ref{Md:cl:main2} and~\ref{Md:cl:main3}
complete the proof.
\end{proof}

\begin{remark}
The same modifications can be performed when $d=3$,
as illustrated in Figure~\ref{Md:fig:M3-construction},
but the resulting polytope $\mathsf{M}_3$ is decomposable.
The proofs of Lemmas~\ref{Md:lem:replacement}
and~\ref{Md:lem:noninterference} also apply when $d=3$.
In this case, each added facet is combinatorially equivalent
to a square or projectively equivalent to $C_1(1)$,
which is a quadrilateral. Each inherited facet starts
as a parallelogram, and each of its removed vertices is
replaced by exactly one new vertex in its relative interior,
as in the proof of Claim~\ref{Md:cl:main1}.
Thus Proposition~\ref{prop:three-decomposability} applies.
The indecomposability argument for $d\ge4$ in Claim~\ref{Md:cl:main2} uses the
vertex $v_{N\setminus\set{j,k}}$ for every pair of distinct
indices $j,k\in N$.
When $d=3$, its label has cardinality two and may
be one of $\set{0,1}$, $\set{0,2}$, or $\set{0,3}$,
so this vertex need not be retained.
\end{remark}

\section{The polytope \texorpdfstring{$\mathsf{A}_d$}{Ad}}
\label{sec:polytope-Ad}

We construct, for every $d\ge5$, an indecomposable
$d$-polytope $\mathsf{A}_d$ whose proper faces of dimension
at least three are decomposable. Unlike the polytope $\mathsf{M}_d$, $\mathsf{A}_d$ has triangular faces.

We first explain the idea behind the construction.
For $d\ge5$, let $L$ and $K$ be the Laplacian
matrices of a $d$-cycle and its complement,
respectively. We define
\[
 \mathsf{A}_d:=\set*{(a,b)\in\R^{2d}:
 a,b\ge0,\ La+Kb=0,\ \one^t(a+b)=1}.
\]
Thus $\mathsf{A}_d$ is an affine section of the
$(2d-1)$-simplex of nonnegative vectors whose
coordinates sum to one. The cycle and its complement give $\mathsf{A}_d$ the
face structure of a $d$-cube with $d$ pairwise
vertex-disjoint edges contracted, one in each
coordinate direction. For each $i$, denote the contracted edge
in direction $i$ by $E_i$. Each contraction produces
a vertex incident with $d+1$ facets. The relations
among the facet normals at these vertices force
every compatible parameter vector to arise from
translation and scaling, proving indecomposability.

Decomposability of the proper faces requires a separate argument.
Let $F$ be a proper $k$-face of $\mathsf{A}_d$, with $k\ge3$,
and let $Q$ be the corresponding $k$-face of the cube $[0,1]^d$.
If $Q$ contains exactly $t$ of the edges $E_i$, then $t\le k-2$.
The face $F$ has $2k$ facets, exactly $t$ vertices incident with
$k+1$ facets, and all its other vertices are simple.
Lemma~\ref{lem:support}(iv) then gives
$\lambda(F)\ge k-t\ge2$, proving decomposability.
A square containing an edge $E_i$ gives a triangular $2$-face of $\mathsf{A}_d$.

The construction is connected with the identification
of minimally infeasible subsystems of linear inequalities.
A subsystem is \textit{minimally infeasible} if it is infeasible
but becomes feasible upon deleting any one of its
inequalities. For an infeasible system $Mx\ge c$,
Khachiyan et al.~\cite[p.~177]{KhaEtAl08} consider
$Q:=\set*{y\ge0:y^tM=0,\ y^tc=1}$,
which they call the \emph{alternative polyhedron}. In our case, set
\[
 M:=\begin{pmatrix}L\\K\end{pmatrix},
 \qquad c:=\one\in\R^{2d},
 \qquad y:=\begin{pmatrix}a\\b\end{pmatrix}.
\]
The system $Mx\ge c$ is equivalent to $Lx\ge\one$, $Kx\ge\one$.
It is infeasible: summing the inequalities
$Lx\ge\one$ would give $0=\one^tLx\ge d$.
Since $L$ and $K$ are symmetric,
$y^tM=(La+Kb)^t$ and $y^tc=\one^t(a+b)$.
Hence $Q=\mathsf{A}_d$.
The positive coordinates of each
vertex of $\mathsf{A}_d$ index a minimally infeasible subsystem
of $Mx\ge c$, and every such subsystem arises from a unique vertex \cite[p.~177]{KhaEtAl08}.

\subsection{Construction of  \texorpdfstring{$\mathsf{A}_d$}{Ad}}

Let $d\ge3$, and set $N:=\mathbb Z/d\mathbb Z$.
All indices are read modulo $d$. The \emph{Laplacian matrix} of a  graph $G$
with vertex set $N$ is the matrix $L(G)$ indexed by $N$
whose entries are
\[
 L(G)_{ij}:=
 \begin{cases}
  \deg_G(i),&i=j,\\
  -1,&i\ne j\text{ and }i,j\text{ are adjacent},\\
  0,&\text{otherwise}.
 \end{cases}
\]
This matrix is symmetric, and each row and each column
sums to zero.
Let $C^d$ be the cycle with vertex set $N$ in which the
neighbours of $i$ are $i-1$ and $i+1$. Let $L$ and $K$ be
the Laplacian matrices of $C^d$ and its complement, respectively.
Thus
\[
 (Lx)_i=2x_i-x_{i-1}-x_{i+1},
 \quad
 (Kx)_i=(d-3)x_i
 -\sum_{j\notin\set{i-1,i,i+1}}x_j,\quad L+K=dI-\one\one^t.
\]
For $a,b\in\R^d$, write $(a,b)$ for their concatenation
in $\R^{2d}$. Set
\begin{equation}\label{sAd:eq:Ad}
 \mathsf{A}_d:=
 \set*{(a,b)\in\R^{2d}:
 a,b\ge0,\quad La+Kb=0,\quad
 \one^t(a+b)=1}.
\end{equation}
Then we have
\[M:=\begin{pmatrix}
 L&K\\
 \one^t&\one^t
 \end{pmatrix},
 \qquad c:=\begin{pmatrix}0_d\\1\end{pmatrix},\qquad \mathsf{A}_d=\set*{x\in\R^{2d}:x\ge0,\ Mx=c}
\]
Thus $\mathsf{A}_d$ is the intersection of the standard
$(2d-1)$-simplex in $\R^{2d}$ 
\[
 \set*{(a,b)\in\R^{2d}:
 a,b\ge0,\quad \one^t(a+b)=1} 
\]
with the linear
subspace defined by $La+Kb=0$.

\begin{proposition}\label{sAd:prop:Ad-dimension}
For every $d\ge3$, the polyhedron $\mathsf{A}_d$ is a $d$-polytope.
\end{proposition}
\begin{proof}
    The matrix $(L\mid K)$ has rank $d-1$.
Since $L$ is a submatrix of $(L\mid K)$,
$\rank(L\mid K)\ge\rank L=d-1$.
Also, $\one^tL=\one^tK=0$, so the $d$ rows
of $(L\mid K)$ sum to zero.
Hence $\rank(L\mid K)\le d-1$, and therefore
$\rank(L\mid K)=d-1$.  

Every row of $(L\mid K)$ has dot product zero
with $(\one,\one)$, whereas the last row of $M$, namely
$(\one^t\mid\one^t)$, has
dot product $2d$ with this vector.
Thus the last row is independent of the preceding
rows, and the  matrix $M$ has rank $d$. 
The point $a=b=\one/(2d)$ satisfies the equations,
so their affine solution space is nonempty and
has dimension $2d-d=d$.
All coordinates of this point are strictly
positive. Hence a sufficiently small neighbourhood
of it within the affine solution space satisfies
$a,b\ge0$ and lies in $\mathsf{A}_d$.
Consequently, $\dim \mathsf{A}_d=d$. 
It is bounded because every
coordinate lies in $[0,1]$. 
Thus $\mathsf{A}_d$ is a bounded polyhedron.  
\end{proof}

For the remainder of this section, assume that $d\ge5$. We first record a  basic property of the cycle
that controls the construction.

\begin{lemma}\label{sAd:lem:cycleproperty}
Let $C^d$ be a cycle with $d\ge5$.
For every subset $T\subseteq\V(C^d)$ with
$2\le\card T\le d-1$, there is a vertex in
$\V(C^d)\setminus T$ that is adjacent to some,
but not to all vertices of $T$. 
Moreover, if $\card T=2$, there are at least
two such vertices in $\V(C^d)\setminus T$.
\end{lemma}

\begin{proof}
Suppose that $\card T\ge3$. Since $T$ is nonempty and proper
and $C^d$ is connected, an edge joins $T$ to its complement.
Its endpoint outside $T$ is adjacent to a vertex of $T$,
but not to all vertices of $T$, since its degree is two. Suppose that $T=\set{u,v}$.
If $u$ and $v$ are adjacent, their respective
neighbours other than each other are distinct
and adjacent to exactly one of $u,v$, since
$d\ge5$. For a nonadjacent pair, their neighbourhoods cannot be equal:
otherwise, $u,v$ and their two common neighbours
would form a four-cycle component, contrary
to $C^d$ being connected with $d\ge5$.
Both neighbourhoods have cardinality two,
so their symmetric difference has at least
two vertices. These vertices lie outside
$\set{u,v}$ and are adjacent to exactly one
of $u,v$.
\end{proof}

In this section, we write $B_j$ for column $j$ of a matrix $B$.
For a word $w\in\set{0,1}^d$, define $D_w$
to be the matrix whose $i$th column is $L_i$
when $w_i=0$ and $K_i$ when $w_i=1$.  Thus, for each $i\in N$, the $i$th column of $D_w$
is $(D_w)_i=(1-w_i)L_i+w_iK_i$.

For $q\in\R^d$, set
$a_i:=(1-w_i)q_i$ and $b_i:=w_iq_i$
for every $i\in N$. Then $a,b\ge 0$ if and only if $q\ge 0$.
Matrix multiplication gives
\[
 La+Kb
 =\sum_{i\in N}a_iL_i+\sum_{i\in N}b_iK_i
 =\sum_{i\in N}q_i\bigl((1-w_i)L_i+w_iK_i\bigr)
 =D_wq.
\]
Also, $a_i+b_i=(1-w_i)q_i+w_iq_i=q_i$
for every $i\in N$. Hence
\[
 \one^t(a+b)=\sum_{i\in N}(a_i+b_i)
 =\sum_{i\in N}q_i=\one^tq.
\]
Consequently, $(a,b)\in \mathsf{A}_d$ if and only if
$q\ge0$, $D_wq=0$, and $\one^tq=1$.

For a word $w\in\set{0,1}^d$, define a digraph $G_w$ on $N$ by including an arc
$i\to j$, for distinct $i,j\in N$, precisely when
either $w_i=0$ and $\set{i,j}\in \E(C^d)$,
or $w_i=1$ and $\set{i,j}\notin \E(C^d)$. Then  the off-diagonal entries of column $i$ of $D_w$
record the arcs leaving $i$ in $G_w$, and those
of row $i$ record the arcs entering $i$.
The diagonal entry $(D_w)_{ii}$ is the \textit{outdegree} 
of $i$, that is, the number of arcs leaving $i$.

Let $D$ be a digraph.
A subset $S\subseteq\V(D)$ is \emph{out-closed}
in $D$ if no arc of $D$ leaves $S$.
A \emph{strongly connected component} of $D$ is a maximal
nonempty induced subdigraph in which every vertex has a
directed path to every other vertex. Such a component is
\emph{terminal} if its vertex set is out-closed in $D$.

The \emph{support} of a vector $x\in\R^d$ is
$\supp(x):=\set{i\in N:x_i\ne0}$.

\begin{lemma}\label{lem:stationary}
For every word $w\in\set{0,1}^d$, the system
\[
 D_wq=0,\qquad \one^tq=1
\]
has a unique solution $q(w)$.
This solution is nonnegative, and its positive
coordinates are indexed by either $N$ or
$N\setminus\set{i}$ for some $i\in N$.
More precisely, for every $i\in N$,
$q_i(w)=0$ if and only if
$N\setminus\set{i}$ is out-closed in $G_w$.
In this case, $q_j(w)>0$ for every $j\ne i$.
\end{lemma}

\begin{proof}
Let $R$ be a nonempty proper out-closed subset
of $G_w$.
For every $i\in R$, if $w_i=0$, no neighbour
of $i$ in $C^d$ lies outside $R$, since such
a neighbour would give an arc leaving $R$.
If $w_i=1$, no neighbour of $i$ in the
complement of $C^d$ lies outside $R$.
Thus, in this case, $i$ is adjacent in $C^d$
to every vertex of $N\setminus R$.

Set $T:=N\setminus R$.
Every vertex outside $T$ is therefore adjacent
in $C^d$ to none or all of $T$.
Since $R$ is nonempty and proper, we have
$1\le\card T\le d-1$.
If $\card T\ge2$, this contradicts
Lemma~\ref{sAd:lem:cycleproperty}.
Hence $\card(N\setminus R)=1$.

Contracting the strongly connected components of $G_w$
gives a finite acyclic digraph. Following outgoing arcs
in this digraph shows that every component reaches a
terminal component. The vertex set $S'$ of each terminal component is out-closed
in $G_w$. If it is a proper subset of $N$, $\card (N\setminus S')=1$, as shown above. Thus each terminal component
has at least $d-1$ vertices. Distinct components have disjoint
vertex sets, and $2(d-1)>d$, so there is exactly one terminal
component. Denote its vertex set by $S$. The component itself
is the subdigraph $G_w[S]$ induced by $S$. Since every
component reaches this terminal component, every vertex
of $G_w$ has a directed path to a vertex of $S$.

We next show that $\rank D_w=d-1$. Write $\deg^+(i)$ for the outdegree of $i$ in
$G_w$, the number of arcs leaving $i$.
We have $\deg^+(i)=2$ when $w_i=0$ and
$\deg^+(i)=d-3$ when $w_i=1$, so
$\deg^+(i)>0$ for every $i\in N$.
By the definitions of $D_w$ and $G_w$, the $i$th column of $D_w$ records the arcs in $G_w$ leaving $i$. Thus, for $h\in\nsp D_w^t$, the $i$th equation
of $D_w^th=0$ is
\[
 \deg^+(i)h_i-\sum_{i\to j}h_j=0.
\]

Let $i\in S$ satisfy $h_i=\max_{j\in S}h_j$.
Since $S$ is out-closed, every outgoing neighbour
$j$ of $i$ belongs to $S$, so $h_j\le h_i$.
The averaging equation
\[
 h_i=\frac1{\deg^+(i)}\sum_{i\to j}h_j
\]
therefore forces $h_j=h_i$ for every such $j$.
Since $G_w[S]$ is strongly connected, every vertex of $S$
is reachable from $i$ by a directed path in $G_w[S]$.
Applying the same equality along this path shows that
$h$ is constant on $S$.
Let $\alpha$ be the common value of $h$ on $S$,
and set $g:=h-\alpha\one$.
Then 
\[
 \deg^+(i)g_i-\sum_{i\to j}g_j
 =\deg^+(i)h_i-\sum_{i\to j}h_j=0.
\]
Thus $g$ satisfies the same averaging equations
and vanishes on $S$. If $\max_{i\in N}g_i>0$, choose a vertex attaining
this maximum. It lies outside $S$, and the
averaging equations force the same maximum
at every vertex along a directed path to $S$,
contradicting that $g$ vanishes on $S$.
Similarly, a negative minimum would propagate
along a directed path to $S$, giving the same
contradiction.
Hence $g=0$, so $h=\alpha\one$.
Since $D_w^t\one=0$, we obtain
$\nsp D_w^t=\lin\set{\one}$.
The nullity--rank theorem therefore gives
$\rank D_w=\rank D_w^t=d-1$.

We now construct a vector $q\ge0$ satisfying
$D_wq=0$ and $\one^tq=1$.
Let $z$ be a nonzero
vector in $\nsp D_w$. Set
\[
 B:=I_d-\frac1dD_w,
 \qquad s:=(|z_i|)_{i\in N},
\]
where $I_d$ is the identity matrix.
The diagonal entries of $B$ are
$1-\deg^+(i)/d\ge0$, and its off-diagonal
entries are either zero or $1/d$.
The entries in each column of $D_w$ sum to zero, so the
entries in each column of $B$ sum to one.
Thus $B$ has nonnegative entries and
$\one^tB=\one^t$.

Since $D_wz=0$, we have $Bz=z$.
For every $i\in N$, the triangle inequality gives
\[
 s_i=|z_i|
 =\left|\sum_{j\in N}B_{ij}z_j\right|
 \le\sum_{j\in N}|B_{ij}z_j|
 =\sum_{j\in N}B_{ij}|z_j|
 =(Bs)_i.
\]
Thus $Bs-s$ has nonnegative coordinates.
Since
\[
 \sum_{i\in N}\bigl((Bs)_i-s_i\bigr)
 =\one^tBs-\one^ts=0,
\]
each of these coordinates is zero.
Hence $Bs=s$, and the definition of $B$
gives $D_ws=0$.
Set
\[
 q:=\frac{s}{\one^ts}.
\]
The denominator is positive because
$s\ge0$ and $z\ne0$.
Consequently, $q\ge0$, $D_wq=0$, and $\one^tq=1$.

We next show that $\supp(q)=S$.
If $S=N$, then $\supp(q)\subseteq S$.
Otherwise, $S$ is a nonempty proper out-closed
subset of $G_w$, so $\card S=d-1$, as established
above. Hence $N\setminus S=\set{i}$ for some $i\in N$.
Since $S$ is out-closed, no arc enters $i$
from $S$. The $i$th equation of $D_wq=0$
therefore reduces to
\[
 \deg^+(i)q_i-\sum_{j\to i}q_j=\deg^+(i)q_i=0.
\]
Since $\deg^+(i)>0$, we obtain $q_i=0$.
Thus $\supp(q)\subseteq S$ in both cases.

Suppose that $q_i=0$ for some $i\in S$.
The $i$th equation of $D_wq=0$ gives
\[
 0=\deg^+(i)q_i=\sum_{j\to i}q_j.
\]
Every summand is nonnegative, so $q_j=0$
for every vertex $j$ with an arc $j\to i$.
For every $j\in S$, strong connectivity of $G_w[S]$ gives
a directed path from $j$ to $i$ in $G_w[S]$.
Applying the same argument successively
backwards along this path shows that $q_j=0$.
Hence every coordinate on $S$ would be zero.
Together with the zero coordinates outside $S$,
this contradicts $\one^tq=1$.
Therefore $q_i>0$ for every $i\in S$, and hence
$\supp(q)=S$.

Finally, since
$\dim\nsp D_w=1$ and $q\ne0$, every solution
of $D_wx=0$ is a scalar multiple of $q$.
The equation $\one^tx=1$ forces this scalar
to be one, proving uniqueness.

Let $i\in N$. It remains to prove that $q_i(w)=0$ if and only if
$N\setminus\set{i}$ is out-closed in $G_w$.
If $N\setminus\set{i}$ is out-closed in $G_w$,
no arc enters $i$ from another vertex.
Thus row $i$ of $D_wq=0$ gives
$\deg^+(i)q_i=0$, so $q_i=0$.
Conversely, suppose that $q_i=0$.
Since $\supp(q)$ has either $d$ or $d-1$
elements, $q_j>0$ for every $j\ne i$.
Row $i$ of $D_wq=0$ gives
\[
 0=\deg^+(i)q_i=\sum_{j\to i}q_j.
\]
Every possible summand is strictly positive,
so there can be no arc $j\to i$.
Hence no arc leaves $N\setminus\set{i}$,
and this set is out-closed in $G_w$.
\end{proof}

For each word $w\in\set{0,1}^d$, let $q(w)$
be the unique solution of
$D_wq(w)=0$ and $\one^tq(w)=1$.
Set $z(w):=(a,b)$, where
\[
 a_i:=(1-w_i)q_i(w),\qquad
 b_i:=w_iq_i(w)
 \quad(i\in N).
\]

\subsection{Indecomposability of \texorpdfstring{$\mathsf{A}_d$}{Ad} and
decomposability of all proper \texorpdfstring{$k$}{k}-faces
for \texorpdfstring{$k\ge 3$}{kge3}}

\begin{theorem}\label{thm:Ad}
For every $d\ge5$, $\mathsf{A}_d$ is an
indecomposable $d$-polytope with $2^d-d$ vertices.
Every proper face of dimension at least three
is decomposable. The $2$-faces of $\mathsf{A}_d$ are triangles and quadrilaterals.
\end{theorem}

\begin{proof}
By Proposition~\ref{sAd:prop:Ad-dimension},
$\mathsf{A}_d$ is a $d$-polytope.

Throughout, indices in $N=\set{0,\ldots,d-1}$
are read modulo $d$. For each $i\in N$, let $E_i$ be the edge
of the word cube $[0,1]^N$ specified by
\begin{equation}\label{eq:cycleedges}
 w_i\text{ free},\qquad
 w_{i-1}=w_{i+1}=1,\qquad
 w_j=0\quad
 (j\notin\set{i-1,i,i+1}).
\end{equation}
For each $i\in N$, set $p_i:=z(w)$, where $w$ is the
endpoint of $E_i$ with $w_i=0$.
\begin{claim}\label{cl:Ad1}
The vertices of $\mathsf{A}_d$ are precisely the points
$z(w)$ for $w\in\set{0,1}^d$. Furthermore, 
\begin{enumerate}[label=\textup{(\roman*)}]
    \item for every such word $w$ and every $i\in N$,
we have $q_i(w)=0$ if and only if $w$ is an
endpoint of $E_i$;
\item for distinct words $w,w'\in\set{0,1}^d$,
we have $z(w)=z(w')$ if and only if $w$ and $w'$
are the two endpoints of $E_i$ for some $i\in N$;
\item  the edges $E_i$ are pairwise vertex-disjoint in $[0,1]^d$.
Consequently, $\card\V(\mathsf{A}_d)=2^d-d$.
\end{enumerate}
\end{claim}

\begin{proof}[Proof of Claim~\ref{cl:Ad1}]
By Proposition~\ref{sAd:prop:Ad-dimension},
$\rank M=d$. Let $x$ be a vertex of $\mathsf{A}_d$, and set
$J:=\set{j:x_j>0}$. Then $\card J\le d$.  
Suppose by contradiction that $\card J>d$.
Writing $M_j$ for column $j$ of $M$, the
columns indexed by $J$ are linearly dependent,
because the column space has dimension $d$.
Thus there are coefficients $\alpha_j$,
not all zero, such that
$\sum_{j\in J}\alpha_j M_j=0$.
Set
\[
 h_j:=
 \begin{cases}
 \alpha_j,&j\in J,\\
 0,&j\notin J.
 \end{cases}
\]
Then $h\ne0$ and
$Mh=\sum_{j\in J}\alpha_j M_j=0$.
Since $x_j>0$ for every $j\in J$, a sufficiently
small $\varepsilon>0$ gives $x\pm\varepsilon h\ge0$.
Moreover, $M(x\pm\varepsilon h)=c$,
so both points belong to $\mathsf{A}_d$.
The equality
\[
 x=\frac12(x+\varepsilon h)+\frac12(x-\varepsilon h)
\]
contradicts that $x$ is a vertex.
Hence at most $d$ coordinates of $x$ are positive.

For a point $(a,b)$ in $\mathsf{A}_d$, set
$S:=\set{i\in N:a_i+b_i>0}$.
This set is nonempty because
$\one^t(a+b)=1$.
For $i\notin S$, we have $a_i=b_i=0$, so row $i$ of
$(L\mid K)(a,b)=0$ gives
\[
 0=-a_{i-1}-a_{i+1}
   -\sum_{j\notin\set{i-1,i,i+1}}b_j.
\]
Every term on the right is nonpositive,
so all the indicated coordinates are zero.
If $a_j>0$, then $j-1,j+1\in S$: if either index lay outside $S$,
the corresponding row  equation 
would force $a_j=0$, a contradiction. If $b_j>0$, then every $h\notin\set{j-1,j,j+1}$
belongs to $S$: if any such index $h$ lay
outside $S$, the relevant equation for row $h$
would force $b_j=0$, a contradiction.

We construct a matrix $D_w$ by choosing its columns as follows.
For each $j\in S$, choose $L_j$ if $a_j>0$; otherwise choose
$K_j$, since then $b_j>0$. For $j\notin S$, choose either
column. We associate a word $w\in\set{0,1}^d$ with $(a,b)$ by setting
$w_j:=0$ if the chosen $j$th column is $L_j$ and $w_j:=1$
if it is $K_j$.

Let $j\in S$. If the chosen column is $L_j$, the arcs leaving 
$j$ in $G_w$ end at its two neighbours in $C^d$, both of which
belong to $S$ since $a_j>0$. If the chosen column is $K_j$,
the arcs leaving $j$ end at its neighbours in the complement
of $C^d$, all of which belong to $S$ since $b_j>0$.
Thus no arc of $G_w$ leaves $S$, so $S$ is out-closed.
By the proof of Lemma~\ref{lem:stationary}, every nonempty
proper out-closed subset of $G_w$ has $d-1$ vertices.
Since $S$ is nonempty, either $S=N$ or
$S=N\setminus\set{i}$ for some $i\in N$.

Suppose that $(a,b)$ is a vertex of $\mathsf{A}_d$
and $S=N$.
Each pair $(a_i,b_i)$ contains at least one
positive coordinate. Since a vertex has at
most $d$ positive coordinates, each pair
contains exactly one.
Set $q_i:=a_i+b_i$.
Then
\[
 a_i=(1-w_i)q_i,\qquad b_i=w_iq_i,\quad \text{so $D_wq=La+Kb=0$ and 
 $\one^tq=\one^t(a+b)=1$}.
\]
By uniqueness in Lemma~\ref{lem:stationary},
$q=q(w)$. The definition of $z(w)$ therefore
gives $(a,b)=z(w)$. Conversely, let $w$ be a word such that
$q_j(w)>0$ for every $j\in N$.
The equations $b_j=0$ when $w_j=0$ and
$a_j=0$ when $w_j=1$ define a face $F_w$ of $\mathsf{A}_d$. Then $z(w)\in F_w$. Let $(a,b)\in F_w$, and set $q_i:=a_i+b_i$.
Then $a_i=(1-w_i)q_i$ and $b_i=w_iq_i$,
so $D_wq=La+Kb=0$ and $\one^tq=1$.
By Lemma~\ref{lem:stationary}, $q=q(w)$, and this face consists
only of $z(w)$, so $z(w)$ is a vertex.
If another word $w'$ satisfied $z(w')=z(w)$,
it would have to select the same positive
coordinate in each pair $(a_i,b_i)$.
Hence $w'_i=w_i$ for every $i\in N$, so $w'=w$. 

Suppose that $(a,b)\in\mathsf{A}_d$ satisfies
$S=N\setminus\set{i}$. We show that the words $w$ satisfying
$z(w)=(a,b)$ are precisely the two endpoints of $E_i$. 
We have $a_i=b_i=0$, and $a_{i-1}=a_{i+1}=0$ and
$b_j=0$ for $j\notin\set{i-1,i,i+1}$. Since $a_j+b_j>0$ for every $j\ne i$,
we obtain $b_{i-1},b_{i+1}>0$ and
$a_j>0$ for $j\notin\set{i-1,i,i+1}$.
Thus the two possible words associated with $(a,b)$ satisfy
\[
 w_i\in\set{0,1},\qquad
 w_{i-1}=w_{i+1}=1,\qquad
 w_j=0\quad(j\notin\set{i-1,i,i+1}),
\]
so they are precisely the endpoints of $E_i$
by \eqref{eq:cycleedges}. Set $q_j:=a_j+b_j$ for every $j\in N$.
For either word, we have
$a_j=(1-w_j)q_j$ and $b_j=w_jq_j$;
the choice of $w_i$ has no effect because $q_i=0$.
Consequently,
\[
 D_wq=La+Kb=0,\qquad \one^tq=1.
\]
Uniqueness in Lemma~\ref{lem:stationary}
gives $q=q(w)$, and hence $(a,b)=z(w)$
for both endpoint words. 

We deduce that if $q_i(w)=0$, then $w$ is an endpoint of $E_i$.
Indeed, let $w$ be a word with $q_i(w)=0$, and write
$(a,b)=z(w)$. By Lemma~\ref{lem:stationary}, $q_j(w)>0$
for every $j\ne i$. Since $a_j+b_j=q_j(w)$ for every $j\in N$,
this point satisfies $S=N\setminus\set{i}$. Hence $w$ is one
of the two endpoints of $E_i$.

Conversely, let $w$ and $w'$ be the endpoints of $E_i$, with
$w_i=0$ and $w'_i=1$. We show that $q_i(w)=q_i(w')=0$
and that $z(w)=z(w')$ is a vertex of $\mathsf{A}_d$. Set $S:=N\setminus\set{i}$. 
At $i-1$ and $i+1$, the word $w$ selects the
columns of $K$. Neither vertex has an arc to $i$
in $G_w$, since both are adjacent to $i$ in $C^d$.
At every other index $j\in S$, the word $w$
selects $L_j$, and there is no arc from $j$ to $i$
because $j$ is not adjacent to $i$ in $C^d$.
Thus $S$ is out-closed in $G_w$. Since $w_j=w'_j$ for every $j\in S$, the arcs
leaving each vertex of $S$ are the same in
$G_w$ and $G_{w'}$. Hence $S$ is out-closed
in $G_{w'}$ as well. 
By Lemma~\ref{lem:stationary}, $q_i(w)=0$
and $q_j(w)>0$ for every $j\ne i$.
The matrices $D_w$ and $D_{w'}$ differ only in
column $i$. Since $q_i(w)=0$, we have
$D_{w'}q(w)=D_wq(w)=0$.
Also, $\one^tq(w)=1$, so $q(w)$ satisfies
the system $D_{w'}q=0$, $\one^tq=1$.
By Lemma~\ref{lem:stationary}, $q(w')$ is
the unique solution of this system.
Therefore $q(w')=q(w)$.
At index $i$, both assignments give
$a_i=b_i=0$; at every other index, the words
agree. Hence $z(w')=z(w)$. 
To show that $p_i$ is a vertex, consider the equations
prescribed by $w$:
\[
 a_{i-1}=a_{i+1}=0,\qquad b_i=0,\qquad
 b_j=0\quad(j\notin\set{i-1,i,i+1}).
\]
Observe that the equations prescribed by $w'$ differ only in that $a_i=0$ replaces $b_i=0$.
The displayed equations define a face of $\mathsf{A}_d$ containing $p_i$.
For every $(a,b)$ in this face, setting
$q_j:=a_j+b_j$ gives
$a_j=(1-w_j)q_j$ and $b_j=w_jq_j$ for every $j$.
Hence $D_wq=La+Kb=0$ and $\one^tq=1$.
By Lemma~\ref{lem:stationary}, $q=q(w)$,
so $(a,b)=z(w)=p_i$.
Thus $\set{p_i}$ is a face of $\mathsf{A}_d$,
so $p_i$ is a vertex. This concludes the proofs of the vertex description and parts (i)--(ii).

\textbf{(iii):} If a word $w$ were an endpoint of both $E_i$ and $E_j$
for distinct $i,j\in N$, then $q_i(w)=q_j(w)=0$,
contrary to Lemma~\ref{lem:stationary}. Thus the edges
$E_i$ are pairwise vertex-disjoint. Since the only distinct
words giving the same vertex are the two endpoints of each
$E_i$, we obtain $\card\V(\mathsf{A}_d)=2^d-d$.
\end{proof}

\begin{claim}\label{cl:Ad-faces}
For every face $Q$ of the word cube $[0,1]^N$
of dimension at least one, the following hold.
\begin{enumerate}[label=\textup{(\roman*)}]
    \item If $\dim Q\ge 2$, then 
$\conv\set{z(w):w\in\V(Q)}$ is a face of $\mathsf{A}_d$
of the same dimension.
These faces are distinct and comprise all
faces of $\mathsf{A}_d$ of dimension at least two. In particular, all $2d$ coordinate inequalities
define facets of $\mathsf{A}_d$.
\item If $\dim Q=1$ and $Q$ is distinct from all the edges $E_i$ ($i\in N$), then 
$\conv\set{z(w):w\in\V(Q)}$ is an edge of $\mathsf{A}_d$,
and these edges are distinct and comprise
all edges of $\mathsf{A}_d$.
\end{enumerate}
\end{claim}

\begin{proof}[Proof of Claim~\ref{cl:Ad-faces}]
Let $Q$ be a nonempty face of the word cube $[0,1]^N$ with
free-coordinate set $U$, and set $k:=\card U$. Since precisely
the coordinates indexed by $U$ vary freely in $[0,1]$, we have
$\dim Q=k$. For each $i\in U$, impose no additional equation
on $a_i$ or $b_i$. For each $i\notin U$, impose $b_i=0$ if
$Q$ fixes $w_i=0$, and impose $a_i=0$ if $Q$ fixes $w_i=1$.
Set $F_Q$ equal to the set of points of $\mathsf{A}_d$ satisfying
these equations. Since all coordinates are nonnegative on
$\mathsf{A}_d$, setting the prescribed coordinates equal to zero
defines a face, which is nonempty because it contains $z(w)$
for every $w\in\V(Q)$. Set $X_Q$ equal to the affine subspace
of $\R^{2d}$ consisting of all $y=(a,b)$ satisfying $My=c$
and the same zero-coordinate equations. Thus
$F_Q=\set{y\in X_Q:y\ge0}$.

The vertices of $F_Q$ are precisely these points $z(w)$.
Let $(a,b)$ be a vertex of $F_Q$. Since $F_Q$ is a
face of $\mathsf{A}_d$, Claim~\ref{cl:Ad1} gives $(a,b)=z(w)$
for some word $w$. For every $j\in N$, we have
$a_j+b_j=q_j(w)$. By Lemma~\ref{lem:stationary},
at most one coordinate of $q(w)$ is zero, so at most
one index $i$ satisfies $a_i=b_i=0$. At each fixed index $j\notin U$ with $a_j+b_j>0$,
the word $w$ agrees with $Q$: if $Q$ fixes coordinate
$j$ at zero, then $b_j=0$ and $a_j>0$, so $w_j=0$;
if $Q$ fixes it at one, then $a_j=0$ and $b_j>0$,
so $w_j=1$.
Thus $w\in\V(Q)$ unless it disagrees with $Q$ at the
unique index $i$ where $a_i=b_i=0$.
In that case, $q_i(w)=0$, so Claim~\ref{cl:Ad1}
shows that $w$ is an endpoint of $E_i$ and that both
endpoints give $(a,b)$. Choose the endpoint whose
$i$th coordinate equals the value fixed by $Q$.
The endpoints agree at every other index, so the
chosen endpoint belongs to $\V(Q)$.
Consequently,
\[
 F_Q=\conv\set{z(w):w\in\V(Q)}.
\]

We show that $\dim X_Q=k$. The equations defining $X_Q$ set
one coordinate in each pair $(a_i,b_i)$ with $i\notin U$ equal
to zero. Deleting these $d-k$ coordinates leaves
$2d-(d-k)=d+k$ coordinates. Retain in $(L\mid K)$ the $d+k$
columns corresponding to the remaining coordinates. Let
$w\in\V(Q)$. For $i\in U$, both $L_i$ and $K_i$ are retained.
For $i\notin U$, if $w_i=0$, the equation $b_i=0$ deletes $K_i$
and leaves $L_i$; if $w_i=1$, the equation $a_i=0$ deletes
$L_i$ and leaves $K_i$. Thus the retained columns include the
$i$th column of $D_w$ for every $i\in N$. In the order of the
indices in $N$, these $d$ columns form $D_w$. Since
$\rank D_w=d-1$ by the proof of Lemma~\ref{lem:stationary},
the retained matrix has rank at least $d-1$. Each retained
column has coordinate sum zero, so all lie in the
$(d-1)$-dimensional subspace $\set{x\in\R^d:\one^tx=0}$.
Hence the retained matrix has rank $d-1$. Set $y\in\R^{d+k}$
equal to the vector obtained from $z(w)$ by deleting the
$d-k$ coordinates set equal to zero. Since $z(w)\in F_Q$,
every row of the retained matrix has dot product zero with $y$,
whereas $\one_{d+k}^t y=1$. Thus $\one_{d+k}^t$ does not
belong to the row space of the retained matrix, so appending
it increases the rank to $d$. Since $X_Q$ is nonempty, it
follows that $\dim X_Q=(d+k)-d=k$.

Suppose that $k\ge2$. We show that each of the $d+k$
remaining coordinates is positive at $z(w)$ for some
$w\in\V(Q)$. For a remaining coordinate $a_i$,
consider the words in $\V(Q)$ with $w_i=0$;
for a remaining coordinate $b_i$, consider those
with $w_i=1$.
If $i\in U$, fixing $w_i$ leaves the other $k-1$
coordinates indexed by $U$ free, so there are
$2^{k-1}$ such words.
If $i\notin U$, then $a_i$ remains precisely when
$Q$ fixes $w_i=0$, and $b_i$ remains precisely when
$Q$ fixes $w_i=1$. Thus all $2^k$ words in $\V(Q)$
have the required value of $w_i$. In either case, there are at least two such words,
whereas only one endpoint of $E_i$ has the required
value of $w_i$. Choose a word $w$ among them that
is not an endpoint of $E_i$. By Claim~\ref{cl:Ad1},
$q_i(w)>0$. At $z(w)$, we therefore have
$a_i=q_i(w)>0$ if the coordinate under consideration
is $a_i$, and $b_i=q_i(w)>0$ if it is $b_i$.

For each of the $d+k$ remaining coordinates, the word
$w\in\V(Q)$ for which that coordinate is positive
at $z(w)$ may depend on the coordinate. Set
\[
 \bar z:=\frac{1}{2^k}\sum_{w\in\V(Q)}z(w).
\]
Since $F_Q$ is convex and contains each $z(w)$,
we have $\bar z\in F_Q$.
Each of the $d+k$ remaining coordinates is
nonnegative at every $z(w)$ and positive at
some $z(w)$, so all are positive at $\bar z$. Set $\varepsilon$ equal to half the least of
these $d+k$ coordinates of $\bar z$.
Let $y\in X_Q$ satisfy $\|y-\bar z\|<\varepsilon$.
Each remaining coordinate of $y$ differs from
the corresponding coordinate of $\bar z$ by less
than $\varepsilon$ and is therefore positive.
The other coordinates are zero by the equations
defining $X_Q$. Hence $y\ge0$, so $y\in F_Q$. Thus $F_Q$ contains a neighbourhood of $\bar z$ in $X_Q$.
Since $F_Q\subseteq X_Q$, we have $\aff F_Q=X_Q$ and hence
$\dim F_Q=\dim X_Q=k$.

The coordinates set equal to zero in defining $F_Q$
are precisely those that vanish throughout $F_Q$,
since every remaining coordinate is positive at
$\bar z\in F_Q$. Thus we can recover $Q$ from $F_Q$:
if $b_i$ vanishes throughout $F_Q$, then $Q$ fixes
$w_i=0$; if $a_i$ vanishes throughout $F_Q$, then
$Q$ fixes $w_i=1$; otherwise $i\in U$.
Hence distinct cube faces of dimension at least two
give distinct faces of $\mathsf{A}_d$.

Now suppose that $Q$ is a cube edge distinct
from every $E_i$. Let $w,w'$ be its endpoints,
and let $r$ be the index at which they differ.
By Claim~\ref{cl:Ad1}, $z(w)\ne z(w')$.
Since $F_Q=\conv\set{z(w),z(w')}$, it follows
that $F_Q$ is an edge of $\mathsf{A}_d$. 

To show that distinct cube edges other than the $E_i$ give
distinct edges of $\mathsf{A}_d$, we determine which coordinates
vanish throughout $F_Q$. Let $i\ne r$. Since $w_i=w'_i$ and
the endpoints of $E_i$ differ at index $i$, at most one of
$w,w'$ is an endpoint of $E_i$. By Claim~\ref{cl:Ad1}(i),
at least one of $q_i(w)$ and $q_i(w')$ is positive.
If $w_i=w'_i=0$, then $b_i$ vanishes throughout $F_Q$,
whereas $a_i$ is positive at one or both endpoints.
If $w_i=w'_i=1$, then $a_i$ vanishes throughout $F_Q$,
whereas $b_i$ is positive at one or both endpoints.
At the free index $r$, neither $w$ nor $w'$ is an endpoint
of $E_r$: otherwise $Q$ and $E_r$ would share an endpoint
and have the same free index, so $Q=E_r$.
Thus $q_r(w)>0$ and $q_r(w')>0$ by Claim~\ref{cl:Ad1}(i).
Since $w_r\ne w'_r$, $a_r$ is positive at one endpoint of
$F_Q$ and $b_r$ is positive at the other.
The coordinates that vanish throughout $F_Q$ therefore determine
the free index of $Q$ and the value fixed at every other index.
Hence distinct cube edges other than the $E_i$ give distinct
edges of $\mathsf{A}_d$. For $Q=E_i$, both endpoints give the
point $p_i$ by Claim~\ref{cl:Ad1}(ii), so $F_{E_i}=\set{p_i}$.

It remains to show that every positive-dimensional
face of $\mathsf{A}_d$ has the form $F_Q$.
Let $F$ be such a face. Within its affine hull,
$\mathsf{A}_d$ is defined by $a_i,b_i\ge0$ for $i\in N$,
so $F$ is obtained by setting some coordinates
equal to zero. By the proof of Claim~\ref{cl:Ad1}, $p_i$ is
the only point of $\mathsf{A}_d$ satisfying $a_i=b_i=0$.
Thus these two coordinates cannot both vanish throughout $F$,
since $\dim F\ge1$. Define a cube face $Q$ by fixing $w_i=0$
where $b_i$ is set equal to zero, fixing $w_i=1$
where $a_i$ is set equal to zero, and leaving $w_i$
free where neither equation is imposed.
The equations defining $F$ are then precisely those
defining $F_Q$ within $\mathsf{A}_d$, so $F=F_Q$.
This accounts for every face of dimension at least
one of $\mathsf{A}_d$.

In particular, $\mathsf{A}_d\cap\set{a_i=0}$ corresponds
to the cube facet $w_i=1$, and
$\mathsf{A}_d\cap\set{b_i=0}$ to the cube facet $w_i=0$.
These $2d$ cube facets are distinct and have
dimension $d-1\ge2$, so the corresponding faces
of $\mathsf{A}_d$ are distinct and have dimension $d-1$.
Thus all $2d$ coordinate inequalities define
facets of $\mathsf{A}_d$.
\end{proof}

\begin{claim}\label{cl:Ad2}
The polytope $\mathsf{A}_d$ is indecomposable.
\end{claim}

\begin{proof}[Proof of Claim~\ref{cl:Ad2}]
By Claim~\ref{cl:Ad-faces}, the facets of $\mathsf{A}_d$
are precisely those defined by $a_j=0$ and $b_j=0$,
for $j\in N$.
Let $x_0=(a^0,b^0)\in\aff \mathsf{A}_d$.
We apply Lemma~\ref{lem:support} to $\mathsf{A}_d-x_0$,
which is full-dimensional in
\[
 H_0:=\set*{(u,v)\in\R^{2d}:
 Lu+Kv=0,\quad \one^t(u+v)=0}.
\]
In the translated coordinates $(u,v)=(a,b)-x_0$,
the inequalities $a_j\ge0$ and $b_j\ge0$ become
$-u_j\le a_j^0$ and $-v_j\le b_j^0$, respectively.
We use these facet inequalities without rescaling them.

Let $h=(h^a,h^b)\in\lin S_0(\mathsf{A}_d-x_0)$, where
$h^a_j$ and $h^b_j$ correspond to the translated
facets $-u_j=a_j^0$ and $-v_j=b_j^0$, respectively.
By Lemma~\ref{lem:support}(i), $h$ is compatible at every
vertex of $\mathsf{A}_d-x_0$. We show that $h\in\nsp(L\mid K)$
using only the vertices $p_i-x_0$ for $i\in N$. For each
$i\in N$, compatibility at $p_i-x_0$ gives the $i$th equation
of $Lh^a+Kh^b=0$.

Fix $i\in N$, and let $w$ be either endpoint of $E_i$.
By Claim~\ref{cl:Ad1}, $q_i(w)=0$ and
$q_j(w)>0$ for every $j\ne i$, since the edges
$E_j$ are pairwise vertex-disjoint.
By \eqref{eq:cycleedges} and the definition of $z(w)$,
the coordinates that vanish at $z(w)$ are precisely
\[
 a_i,\quad b_i,\quad a_{i-1},\quad a_{i+1},
 \quad b_j\quad(j\notin\set{i-1,i,i+1}).
\]
Thus these coordinates index exactly the facets
of $\mathsf{A}_d$ containing $z(w)$.

Set $z:=p_i-x_0=z(w)-x_0$, and let $I_z$ index the facets
of $\mathsf{A}_d-x_0$ containing $z$. Let $A_z$ be the
matrix whose rows are the transposes of the outward normals
in $H_0$ of these facets, and write $h_{I_z}$ for the
corresponding entries of $h$ in the same order.
By Lemma~\ref{lem:support}(i), compatibility at $z$ means
that there is a vector $(s,t)\in H_0$ satisfying
$A_z(s,t)=h_{I_z}$.

The facet equations $-u_j=a_j^0$ and $-v_j=b_j^0$ have
outward normals $(-e_j,0)$ and $(0,-e_j)$ in $\R^{2d}$,
respectively. Their orthogonal projections onto $H_0$ are
outward normals in $H_0$. Since $(s,t)\in H_0$, projection
does not change their dot products with $(s,t)$, which are
$-s_j$ and $-t_j$, respectively. Hence the facets containing $z(w)-x_0$
give
\[
 -s_i=h^a_i,\quad
 -s_{i-1}=h^a_{i-1},\quad
 -s_{i+1}=h^a_{i+1},\quad
 -t_i=h^b_i,\quad
 -t_j=h^b_j\quad(j\notin\set{i-1,i,i+1}).
\]
Since $(s,t)\in H_0$, row $i$ of the system
$(L\mid K)(s,t)=0$
gives
\[
 2s_i-s_{i-1}-s_{i+1}
 +(d-3)t_i
 -\sum_{j\notin\set{i-1,i,i+1}}t_j=0.
\]
Substituting the compatibility equations
and multiplying by $-1$, we obtain
\[
 2h^a_i-h^a_{i-1}-h^a_{i+1}
 +(d-3)h^b_i
 -\sum_{j\notin\set{i-1,i,i+1}}h^b_j=0.
\]
This holds for every $i\in N$, so $Lh^a+Kh^b=0$.
Thus $h\in\nsp(L\mid K)$. Since $h$ was arbitrary,
$\lin S_0(\mathsf{A}_d-x_0)\subseteq\nsp(L\mid K)$.

The proof of Proposition~\ref{sAd:prop:Ad-dimension}
gives $\rank(L\mid K)=d-1$. Hence
\[
 \dim\lin S_0(\mathsf{A}_d-x_0)
 \le \dim\nsp(L\mid K)
 =2d-(d-1)=d+1.
\]
On the other hand, since $\mathsf{A}_d-x_0$ is $d$-dimensional,
Lemma~\ref{lem:support}(ii) gives
$\dim\lin S_0(\mathsf{A}_d-x_0)\ge d+1$.
Therefore $\dim\lin S_0(\mathsf{A}_d-x_0)=d+1$, so
\eqref{eq:lambda-exp} gives $\lambda(\mathsf{A}_d-x_0)=1$.
By Lemma~\ref{lem:support}(iii), $\mathsf{A}_d-x_0$ is
indecomposable, and hence so is $\mathsf{A}_d$. 
\end{proof}

\begin{claim}\label{cl:Ad3}
Every proper $k$-face of $\mathsf{A}_d$, with $k\ge3$,
is decomposable.
\end{claim}

\begin{proof}[Proof of Claim~\ref{cl:Ad3}]
Let $F$ be a proper $k$-face of $\mathsf{A}_d$,
where $k\ge3$.
By Claim~\ref{cl:Ad-faces}, there is a face
$Q$ of the word cube with free-coordinate
set $U$, where $\card U=k$, such that
\[
 F=\conv\set{z(w):w\in\V(Q)}.
\]
Set $I:=\set{i\in U:E_i\subseteq Q}$
and $t:=\card I$.
Recall  that the vertices of $C^d$ are the indices
in $N$ of the coordinates of the word cube, and for distinct indices $i,j\in N$, adjacency in $C^d$
means that $j=i-1$ or $j=i+1$ modulo $d$.

We first show that $t\le k-2$. Fix $j\notin U$, so all words
in $\V(Q)$ have the same value of $w_j$. For every $i\in I$,
the edge $E_i$ lies in $Q$, and \eqref{eq:cycleedges} gives
$w_j=1$ on $E_i$ precisely when $j=i-1$ or $j=i+1$,
equivalently, when $i\in\set{j-1,j+1}$.
Thus, if $Q$ fixes $w_j=1$, then $I\subseteq\set{j-1,j+1}$;
if $Q$ fixes $w_j=0$, then $I\cap\set{j-1,j+1}=\varnothing$.
Since $j-1$ and $j+1$ are the two neighbours of $j$ in $C^d$,
the vertex $j$ is adjacent either to every vertex of $I$ or
to none of them.

Suppose that $t\ge k-1$. Then $\card(U\setminus I)\le1$,
so deleting $U\setminus I$ leaves $C^d$ connected.
Its remaining vertices form the two nonempty sets $I$ and
$N\setminus U$, since $t\ge k-1\ge2$ and $k<d$.
Hence some vertex $j\notin U$ is adjacent to a vertex of $I$.
As $j$ is adjacent to all or none of $I$, we have
$I\subseteq\set{j-1,j+1}$, so $t=2$.
By Lemma~\ref{sAd:lem:cycleproperty}, at least two vertices
outside $I$ are adjacent to exactly one member of $I$.
Both must lie in $U\setminus I$, contradicting
$\card(U\setminus I)\le1$. Thus $t\le k-2$.

We next determine the facets of $F$.
For each $i\in U$, fixing $w_i=1$ or $w_i=0$
gives two facets of $Q$.
Their corresponding faces of $F$ are
\[
 F\cap\set{a_i=0},
 \qquad
 F\cap\set{b_i=0},
\]
respectively, by the construction in the
proof of Claim~\ref{cl:Ad-faces}.
Since these cube facets have dimension
$k-1\ge2$, Claim~\ref{cl:Ad-faces} shows that
their corresponding faces are distinct
facets of $F$.

Let $i\notin U$. If $Q$ fixes $w_i=0$, then
$b_i=0$ throughout $F$, so imposing $a_i=0$
gives $F\cap\set{a_i=b_i=0}$.
If $Q$ fixes $w_i=1$, then $a_i=0$ throughout $F$,
so imposing $b_i=0$ gives the same intersection.
By the proof of Claim~\ref{cl:Ad1}, $p_i$ is the only point
of $\mathsf{A}_d$ satisfying $a_i=b_i=0$. Thus this intersection
is empty or a single point and cannot be a facet of $F$,
since $k\ge3$. Every facet of $F$ is obtained by setting
a coordinate that is not identically zero on $F$ equal to zero.
Thus the listed $2k$ faces are precisely the facets of $F$.

We now count the facets of $F$ containing each vertex.
Let $i\in I$, and let $w$ be the endpoint of $E_i$ with $w_i=0$,
so $p_i=z(w)$. Since $E_i\subseteq Q$, we have $w\in\V(Q)$ and hence
$p_i\in F$ by Claim~\ref{cl:Ad-faces}. As $p_i$ is a vertex
of $\mathsf{A}_d$ by Claim~\ref{cl:Ad1}, it is also a vertex
of $F$. 
By Claim~\ref{cl:Ad1}, $q_i(w)=0$ and $q_j(w)>0$
for every $j\ne i$. Thus at $p_i$ we have $a_i=b_i=0$,
and exactly one coordinate in each other pair $(a_j,b_j)$
is zero. 
Consequently, $p_i$ belongs to both facets
$F\cap\set{a_i=0}$ and $F\cap\set{b_i=0}$,
and to exactly one facet for each of the $k-1$
indices in $U\setminus\set{i}$.
Hence exactly $k+1$ facets of $F$ contain $p_i$.

Let $x$ be any other vertex of $F$. By the proof of
Claim~\ref{cl:Ad-faces}, we have $x=z(w)$ for some $w\in\V(Q)$.
If $x$ is not one of the points $p_i$, then $q_j(w)>0$ for
every $j\in N$ by Claim~\ref{cl:Ad1}(i). Hence exactly one
coordinate in each pair $(a_j,b_j)$ is zero, so exactly one
facet for each $j\in U$ contains $x$. Thus $x$ is incident
with $k$ facets of $F$. If $x=p_i$ for some $i\notin I$,
then $w$ is an endpoint of $E_i$ by Claim~\ref{cl:Ad1}(ii).
If $i\in U$, changing $w_i$ to $1-w_i$ gives the other
endpoint of $E_i$ without changing any coordinate fixed by $Q$.
Thus $E_i\subseteq Q$, contrary to $i\notin I$. Hence
$i\notin U$. At $p_i$, exactly one of $a_j,b_j$ is zero
for each $j\in U$, so again exactly $k$ facets of $F$
contain $x$.

The points $p_i$, for $i\in I$, are distinct
by Claim~\ref{cl:Ad1}.
There are consequently exactly $t$ nonsimple
vertices of $F$, each incident with $k+1$
facets, while every other vertex is incident
with $k$ facets.
Lemma~\ref{lem:support}(iv) therefore gives
\[
 \lambda(F)\ge 2k-k-t=k-t\ge2.
\]
Hence $F$ is decomposable by
Lemma~\ref{lem:support}(iii).
\end{proof}

Finally, let $F$ be a $2$-face of $\mathsf{A}_d$.
By Claim~\ref{cl:Ad-faces}(i), there is a square $Q$ of the
word cube such that $F=\conv\set{z(w):w\in\V(Q)}$.
By Claim~\ref{cl:Ad1}, each point $z(w)$ is a vertex of
$\mathsf{A}_d$, and two distinct vertices of $Q$ give the
same point precisely when they are the endpoints of some $E_i$.
If $Q$ contains no $E_i$, then $F$ has four vertices and is
a quadrilateral. If $Q$ contains some $E_i$, then $F$ has
at most three vertices. Since $\dim F=2$, it has exactly
three and is a triangle.

Both cases occur. Any square containing $E_i$ gives a triangle.
For a quadrilateral, choose a square containing the zero word.
Each vertex of this square has at most two coordinates equal
to one, whereas one endpoint of every $E_i$ has three by
\eqref{eq:cycleedges}. Thus the square contains no $E_i$
and gives a quadrilateral.
\end{proof}

\section{Acknowledgements}
\label{sec:acknowledgements}

Guillermo thanks David Yost for providing a realisation for the construction in \cite{Smi86}, which kick-started this project in early 2026.

\subsection{Declaration on the use of generative AI and AI-assisted technologies}
\label{subsec:acknowledments-ai} 

The author used OpenAI's GPT-6 Astra~\cite{OpenAIChatGPT}
to explore research strategies, assist with proofreading,
refine the presentation of proofs, and generate initial figures.
He critically reviewed and, where needed, edited all AI-assisted
material, independently verified the mathematics and figures,
and takes full responsibility for the manuscript's content
and correctness.

\bibliographystyle{plain}
\bibliography{references}
\end{document}